\documentclass[11pt]{amsart}
\usepackage{amsmath,amssymb,amsthm,mathtools,euscript,mathrsfs,bm}
\usepackage[margin=3cm]{geometry}
\usepackage[parfill,skip=3pt plus 1pt]{parskip}
\usepackage[T1]{fontenc}
\usepackage{tgpagella}
\usepackage{microtype}
\usepackage[parfill]{parskip}
\usepackage[dvipsnames,table]{xcolor}
\definecolor{tiffanygreen}{RGB}{74,148,150}
\usepackage{fvextra}
\usepackage{mdframed}
\definecolor{codebg}{RGB}{248,248,248}
\definecolor{codeframe}{RGB}{220,220,220}
\usepackage[colorlinks=true,allcolors=tiffanygreen]{hyperref}
\hypersetup{pdftitle={A classification of simple K-equivalences by roof type},pdfauthor={Marco Rampazzo and Nantao Zhang}}
\usepackage{tikz-cd,enumitem,booktabs,longtable,array,listings,needspace}
\numberwithin{equation}{section}
\newtheorem{theorem}{Theorem}[section]
\newtheorem{introtheorem}{Theorem}

\newtheorem{conjecture}[theorem]{Conjecture}
\newtheorem{proposition}[theorem]{Proposition}
\newtheorem{lemma}[theorem]{Lemma}
\newtheorem{corollary}[theorem]{Corollary}
\theoremstyle{definition}
\newtheorem{definition}[theorem]{Definition}
\theoremstyle{remark}
\newtheorem{remark}[theorem]{Remark}

\newcommand{\Ac}{\mathcal{A}}
\newcommand{\Bc}{\mathcal{B}}

\newcommand{\Dc}{\mathcal{D}}
\newcommand{\Ec}{\mathcal{E}}
\newcommand{\Fc}{\mathcal{F}}
\newcommand{\Gc}{\mathcal{G}}
\newcommand{\Hc}{\mathcal{H}}

\newcommand{\Kc}{\mathcal{K}}
\newcommand{\Lc}{\mathcal{L}}
\let\McText\Mc
\renewcommand{\Mc}{\ifmmode\mathcal{M}\else\McText\fi}
\newcommand{\Nc}{\mathcal{N}}
\newcommand{\Oc}{\mathcal{O}}
\newcommand{\Pc}{\mathcal{P}}
\newcommand{\Qc}{\mathcal{Q}}

\newcommand{\Sc}{\mathcal{S}}
\newcommand{\Uc}{\mathcal{U}}
\newcommand{\Vc}{\mathcal{V}}
\newcommand{\Wc}{\mathcal{W}}

\newcommand{\Asf}{\mathsf{A}}
\newcommand{\Bsf}{\mathsf{B}}
\newcommand{\Csf}{\mathsf{C}}
\newcommand{\Dsf}{\mathsf{D}}
\newcommand{\Esf}{\mathsf{E}}
\newcommand{\Fsf}{\mathsf{F}}
\newcommand{\Gsf}{\mathsf{G}}

\newcommand{\Jsf}{\mathsf{J}}

\newcommand{\Msf}{\mathsf{M}}

\newcommand{\Qsf}{\mathsf{Q}}
\newcommand{\Rsf}{\mathsf{R}}
\newcommand{\Ssf}{\mathsf{S}}
\newcommand{\Tsf}{\mathsf{T}}
\newcommand{\Usf}{\mathsf{U}}
\newcommand{\Vsf}{\mathsf{V}}
\newcommand{\Wsf}{\mathsf{W}}
\newcommand{\Xsf}{\mathsf{X}}
\newcommand{\Ysf}{\mathsf{Y}}
\newcommand{\Zsf}{\mathsf{Z}}

\newcommand{\Db}{\mathrm D^{\mathrm b}}
\newcommand{\Perf}{\operatorname{Perf}}
\newcommand{\Lder}{\mathbf{L}}
\newcommand{\Rder}{\mathbf{R}}
\newcommand{\RHom}{\operatorname{\Rder Hom}}
\newcommand{\RSheafHom}{\Rder\Hc\mathrm{om}}
\newcommand{\Lef}{\mathbb L}
\newcommand{\PP}{\mathbb P}
\newcommand{\CC}{\mathbb C}
\newcommand{\ZZ}{\mathbb Z}
\newcommand{\MutL}{\mathrm{L}}

\newcommand{\MutR}{\mathrm{R}}
\newcommand{\RR}{\mathbb R}
\newcommand{\Gr}{\mathsf{Gr}}
\newcommand{\Fl}{\mathsf{Fl}}
\newcommand{\Tot}{\mathsf{Tot}}
\newcommand{\Pic}{\operatorname{Pic}}
\newcommand{\Nef}{\operatorname{Nef}}
\newcommand{\Aut}{\operatorname{Aut}}
\newcommand{\rk}{\operatorname{rk}}
\newcommand{\Sym}{\operatorname{Sym}}

\newcommand{\SL}{\operatorname{SL}}
\newcommand{\GL}{\operatorname{GL}}
\newcommand{\AG}{A^G_4}

\newcommand{\br}[1]{\langle #1\rangle}

\DeclareMathOperator{\CH}{CH}
\DeclareMathOperator{\Hom}{Hom}
\DeclareMathOperator{\Ext}{Ext}
\DeclareMathOperator{\End}{End}
\DeclareMathOperator{\Spec}{Spec}
\DeclareMathOperator{\im}{im}
\title[A classification of simple K-equivalences by roof type]{A classification of simple K-equivalences by roof type}
\author[Marco Rampazzo]{Marco Rampazzo}
\address{M. Rampazzo: Yau Mathematical Sciences Center, Tsinghua University, Haidian district, Beijing, China}
\email{marcorampazzo@tsinghua.edu.cn, marco.rampazzo.90@gmail.com}
\author[Nantao Zhang]{Nantao Zhang}
\address{N. Zhang: School of Mathematics, Sun Yat-sen University, Guangzhou 510275, China}
\email{zhangnt@mail.sysu.edu.cn}
\date{}
\subjclass[2020]{14F08, 14J32, 14E30, 14M17, 14C15}
\keywords{Calabi--Yau varieties, simple K-equivalence, derived categories, Chow motives, Grothendieck ring}
\begin{document}
\begin{abstract}
    A simple $K$-equivalence is a crepant birational map between smooth projective varieties that is resolved on both sides by a blowup of a smooth connected subvariety, and that does not extend to an isomorphism.
    We prove that Kanemitsu's list of roofs is exhaustive. As a consequence, we show that the exceptional divisor of a simple $K$-equivalence is an étale locally trivial family of roofs, and classify the possible fibers. We prove that simple $K$-equivalences preserve rational Chow motives and establish the $DK$ conjecture for simple $K$-equivalences in dimension at most fifteen. Moreover, we construct new examples of non-birational, derived-equivalent and $\mathbb L$-equivalent Calabi–Yau pairs in every dimension greater than three.

\end{abstract}
\maketitle
\setcounter{tocdepth}{1}
\tableofcontents

\section{Introduction}\label{sec:introduction}
    It is well known that the derived category of coherent sheaves reconstructs the isomorphism class of Fano and canonically polarized varieties \cite{BondalOrlov95}, and that dropping the assumption on the canonical bundle leads to examples of derived equivalent varieties which are not birational. However, \emph{crepant} birational transformations are expected to preserve the derived category. This is the $K$-equivalence part of the $DK$ conjecture of Bondal--Orlov and Kawamata \cite[Conjecture~4.4]{BondalOrlovICM}, \cite[Conjecture~1.2]{KawamataDK}.\footnote{Throughout this paper we refer to this statement as the $DK$ conjecture. The inequality part fails in general by \cite[Theorems~1.3 and~1.4]{ZhangZhangDK}. There are more general versions of the conjecture, for example, including local Calabi--Yau varieties and stacks.}
	\begin{conjecture}\label{conj:DK}
		Let $\Xsf$ and $\Ysf$ be smooth projective varieties over $\CC$. Suppose that a birational map $\Xsf\dashrightarrow \Ysf$ admits a smooth projective common resolution $f:\Zsf\to \Xsf$, $g:\Zsf\to \Ysf$ with $f^*K_{\Xsf}=g^*K_{\Ysf}$. Then $\Db(\Xsf)\simeq\Db(\Ysf)$.
	\end{conjecture}
	A birational map $\Xsf\dashrightarrow \Ysf$ satisfying the hypotheses of Conjecture~\ref{conj:DK} is called a \emph{$K$-equivalence}. We say that a $K$-equivalence is \emph{simple} if it does not extend to an isomorphism and admits a common resolution in which both morphisms are blowups along smooth irreducible centers. Examples of simple $K$-equivalences are standard flops, Mukai flops and simple flops of Grassmannian type $A_{2r-2}^G$ \cite[Examples~5.1--5.3]{Kanemitsu}. One of the most useful properties of simple $K$-equivalences is that the exceptional divisors of the two blowups coincide, and the centers have the same codimension \cite[Lemma~2.1]{Li}. This divisor is therefore a variety with two projective bundle structures of the same rank: Kanemitsu's structure theorem \cite[Theorem~0.2]{Kanemitsu} describes it as a smooth family of Fano varieties called \emph{roofs} over a smooth projective base (see Definition \ref{def:roof}).

    All currently known roofs are gathered in \cite[Examples~5.1--5.7 and~5.11]{Kanemitsu}: we collect them in Table~\ref{tab:roofs}. Since all but one are rational homogeneous, they are labeled by their Dynkin type. Throughout the paper, the type of a roof is understood up to exchanging its two projections.

        \begin{table}[!htbp]
            \centering\small
            \renewcommand{\arraystretch}{1.5}
            \setlength{\tabcolsep}{8pt}
            \begin{tabular}{@{}lllcc@{}}
                \toprule
                Type & Roof $\Fsf$ & Rank $r$ & $\dim \Zsf_\pm$ & $\dim\Zsf_\pm-r$\\
                \midrule
                $A_{r-1}\times A_{r-1}$ & $\PP^{r-1}\times\PP^{r-1}$ & $r\ge2$ & $r-1$ & $-1$\\
                $A_r^M$ & $\Fl(1,r;r+1)$ & $r\ge2$ & $r$ & $0$\\
                $A_{2r-2}^G$ & $\Fl(r-1,r;2r-1)$ & $r\ge3$ & $r(r-1)$ & $r(r-2)$\\
                $C_{3r/2-1}$ & $\mathsf{IFl}(r-1,r;3r-2)$ & $r\ge2\text{ even}$ & $\frac32r(r-1)$ & $\frac12r(3r-5)$\\
                $D_r$ & $\mathsf{OGr}(r-1,2r)$ & $r\ge4$ & $\frac12r(r-1)$ & $\frac12r(r-3)$\\
                $F_4$ & $\mathsf{F_4/P_{\{2,3\}}}$ & $r=3$ & $20$ & $17$\\
                $G_2$ & $\mathsf{G_2/P_{\{1,2\}}}$ & $r=2$ & $5$ & $3$\\
                $G_2^\dagger$ & $\PP_{\Qsf^5}(\Gc^\vee)$ & $r=3$ & $5$ & $2$\\
                \bottomrule
            \end{tabular}
            \caption{Roof types in Kanemitsu's list. In type $G_2^\dagger$, the only non-rational-homogeneous entry, the vector bundle $\Gc$ is an \emph{Ottaviani bundle} \cite{OttavianiSpinor}}\label{tab:roofs}

        \end{table}

    \subsection*{Main results}
        The first main result of this paper is a complete classification of roofs, which shows that Table~\ref{tab:roofs} is exhaustive.
        \begin{introtheorem}[Theorem~\ref{thm:roof-classification}]\label{intro:roofs}
            Every roof is isomorphic to one of the varieties in Table~\ref{tab:roofs}. The unique nonhomogeneous roof is $\PP_{\Qsf^5}(\Gc^\vee)$ of type $G_2^\dagger$, where $\Gc$ is an Ottaviani bundle.
        \end{introtheorem}

        In order to prove Theorem~\ref{intro:roofs}, we project the lines in the fibers of either projection to the opposite base. By bounding the degree of the resulting curves and studying their lifts to the roof, we show that in the cases left open by \cite[Theorem~5.12]{Kanemitsu} the splitting type of the corresponding vector bundle along such a curve is independent of the choice of the line. This is precisely the mutual uniformity of the two projective bundle structures. Hence the roof and both its bases are rational homogeneous by \cite[Theorem~3.2]{ORS}, and the classification follows from \cite[\S5.1]{Kanemitsu}. In the only nonhomogeneous case both bases are isomorphic to $\Qsf^5$.

        By Theorem~\ref{intro:roofs} the dimension and rank of a roof determine its type in Table~\ref{tab:roofs}. This allows us to prove that the smooth family of roofs in Kanemitsu's structure theorem \cite[Theorem~0.2]{Kanemitsu} is \'etale locally trivial, together with its two projections and their common relative hyperplane line bundle.
        \begin{introtheorem}[Theorem~\ref{thm:simple-K-classification}]\label{intro:simple-K}
            Let $\Vsf_-\dashrightarrow\Vsf_+$ be a simple $K$-equivalence with centers $\Ssf_\pm$ of codimension $r$. Its exceptional divisor, with its two projections and their common relative hyperplane line bundle, is an \'etale locally trivial family of roofs over a smooth projective base $\Bsf$. The fiber type is determined by $r$ and $\dim\Ssf_\pm-\dim\Bsf$. Every type in Table~\ref{tab:roofs} occurs.
        \end{introtheorem}

        \begin{introtheorem}[Theorem~\ref{thm:chow-simple-K} and Theorem~\ref{thm:chow-roof-sections}]\label{intro:chow}
            Let $\Rsf\to\Bsf$ be a family of roofs of rank $r$ over a smooth quasi-projective base, with projections $p_\pm:\Rsf\to\Ssf_\pm$ and common relative hyperplane line bundle $\Lc$. Then the following holds:
            \begin{enumerate}
                \item Let $\Vsf_-\dashrightarrow\Vsf_+$ be a simple $K$-equivalence with exceptional divisor $\Rsf$. There is an isomorphism of rational Chow motives $h(\Vsf_-)\simeq h(\Vsf_+)$ given by the class of the closure of the graph plus a correspondence supported on $\Ssf_-\times_\Bsf\Ssf_+$.
                \item\label{item:intro-chow-sections} Let $s\in H^0(\Rsf,\Lc)$ have a smooth zero locus $\Msf$ of codimension one, and set $\Xsf_\pm=\operatorname{Z}(p_{\pm*}s)$. If $\Bsf$ is projective, there is an isomorphism of rational Chow motives $h(\Xsf_-)\simeq h(\Xsf_+)$ represented in both directions by correspondences on the fiber products over $\Bsf$. Over any open $\Usf\subset\Bsf$ where $\Msf$ and $\Xsf_\pm$ are smooth of the expected relative dimensions, the relative rational Chow motives of $\Xsf_{\pm,\Usf}$ are isomorphic.
            \end{enumerate}
        \end{introtheorem}
 
        At the level of derived categories, the two questions arising from Theorem~\ref{intro:chow} are closely related. Indeed, by Orlov's blowup formula \cite[Theorem~4.3]{OrlovBlowup}, the derived category of the common blowup admits two semiorthogonal decompositions containing $\Db(\Vsf_-)$ and $\Db(\Vsf_+)$, respectively. Similarly, by Orlov's Cayley trick \cite[Proposition~2.10]{OrlovLG}, we have two semiorthogonal decompositions of $\Db(\Msf)$ containing $\Db(\Xsf_-)$ and $\Db(\Xsf_+)$, respectively. In both cases the remaining components are $r-1$ copies of $\Db(\Ssf_-)$ on one side and of $\Db(\Ssf_+)$ on the other.

        Derived equivalences have been established for several types of simple $K$-equivalences and their local models \cite{Morimura,Ueda,XieD4,RampazzoXie,Segal,NamikawaMukai,HaraOttaviani,HaraDfour,DonovanHaraKapustkaRampazzo} and for pairs of zero loci \cite{KuznetsovG2,KapustkaRampazzo,XieD4,RampazzoXie}.\footnote{For related mutation arguments for Grassmannian flips, see \cite[Theorem~1.1]{LeungXieGrassmannFlips} and \cite[Theorem~1.3]{LeungXieGeneralizedFlips}.}

        Let us consider a family of roofs over a smooth connected projective base $\Bsf$ and, in the case of zero loci, assume that $\Msf$ is smooth of codimension one in $\Rsf$. We show that it suffices to perform the mutations of Definition~\ref{def:roof-mutations} on a single fiber. The difficulty is that the exceptional bundles on the two bases of this fiber need not extend to vector bundles on $\Ssf_\pm$. We prove that they nevertheless determine $\Bsf$-linear components of $\Db(\Ssf_\pm)$ and that the same sequence of mutations identifies the two complements both on the common blowup and on $\Msf$. Together with the classification of roofs, this allows us to prove the $DK$ conjecture for every simple $K$-equivalence in dimension at most $15$.

        \begin{introtheorem}[Theorem~\ref{thm:flop} and Theorem~\ref{thm:transport}]\label{intro:derived}\label{intro:derived-simple-K}\label{intro:derived-sections}
            Let $\Rsf\to\Bsf$ be a family of roofs of rank $r$ as in Theorem~\ref{intro:chow}. Suppose that the roof on each connected component of $\Bsf$ admits collections related by mutations as in Definition~\ref{def:roof-mutations}. Then the following holds:
            \begin{enumerate}
                \item Let $\Vsf_-\dashrightarrow\Vsf_+$ be a simple $K$-equivalence with exceptional divisor $\Rsf$. Then $\Db(\Vsf_-)\simeq\Db(\Vsf_+)$. In particular, this holds whenever $\dim\Vsf_\pm-\dim\Bsf\leq15$, hence for every simple $K$-equivalence in dimension at most $15$ \textup{(}Corollary~\ref{cor:classified-simple-K}\textup{)}.
                \item Let $\Xsf_\pm$ be the zero loci of Theorem~\ref{intro:chow}\textup{(\ref{item:intro-chow-sections})}, with $\Bsf$ projective. Then there is a $\Bsf$-linear equivalence $\Db(\Xsf_-)\simeq\Db(\Xsf_+)$. This holds in particular if $\dim\Ssf_\pm-\dim\Bsf-r\leq7$ on each component \textup{(}Corollary~\ref{cor:classified-simple-K}\textup{)}.
            \end{enumerate}
        \end{introtheorem}

        In \cite[Theorems~1.2 and~1.3]{Noden}, Noden constructs pairs of $\Lef$-equivalent Calabi--Yau varieties with distinct classes in $K_0(\operatorname{Var}_{\CC})$ starting from roofs of type $C_{3r/2-1}$ with $r\geq4$ even and of type $F_4$. As observed in \cite[p.~2]{Noden}, his argument does not apply to roofs of type $C_2$.

        In fact, let us consider a roof of type $C_2$ over a point and a general section $s$ of $\Lc$. By Lemma~\ref{lem:cy-general-fibers} the two zero loci $\Xsf_\pm=\operatorname{Z}(p_{\pm*}s)$ are elliptic curves. Since they are derived equivalent by Theorem~\ref{intro:derived}, they are isomorphic by \cite[Corollary~5.46]{HuybrechtsFM}. Passing to trivial families of roofs of type $C_2$ allows us to construct, in every dimension $d\geq4$, pairs of non-birational Calabi--Yau varieties whose fibers over a general point of $\Bsf$ are isomorphic.

        \begin{introtheorem}[Theorem~\ref{thm:examples}]\label{intro:examples}
            In every dimension $d\geq4$ there are non-birational, derived-equivalent, simply connected Calabi--Yau $d$-folds $\Xsf_-$ and $\Xsf_+$ of Picard rank two with isomorphic rational Chow motives. Their classes in $K_0(\operatorname{Var}_{\CC})$ are distinct. Writing $\Lef=[\mathbb A^1]$, the trivial families of types $C_2$ and $G_2$ give such pairs with $\Lef([\Xsf_-]-[\Xsf_+])=0$ for $d\geq4$ and $d\geq6$, respectively. Type $\AG$ gives such pairs with $\Lef^2([\Xsf_-]-[\Xsf_+])=0$ for $d\geq7$.
        \end{introtheorem}
        
        The present paper supersedes the unpublished preprint \cite{RampazzoFibrations} of the first-named author, in which some cases of Theorem~\ref{intro:derived} were established under stronger assumptions and the pair of Calabi--Yau eightfolds of Section~\ref{sec:eightfold} was introduced.

        \subsection*{Acknowledgments}
        MR is grateful to Ignacio Barros for valuable suggestions and conversations. NZ would like to thank Xun Lin and Shizhuo Zhang for insightful discussions.
        MR was supported by the joint postdoctoral program in algebraic geometry between YMSC, Tsinghua University, and Imperial College London.

        \subsection*{AI disclosure} Some of the arguments in this paper were developed by the authors in collaboration with large language models. These tools were also employed to check mathematical details and improve the exposition. The authors take full responsibility for the results and proofs presented in the manuscript.

\section{Roofs and their classification}\label{sec:roofs-and-their-classification}

    \subsection{Notation and conventions}\label{subsec:notation_and_conventions} 
    We shall work over the field of complex numbers. Unless otherwise specified, by a point of a variety we mean a closed point, and by a fiber of a morphism we mean the fiber over a closed point. Given a vector bundle $\Ec$ on a smooth base $\Bsf$, we denote its projectivization by $\PP(\Ec)$. Given the projective bundle morphism $f: \PP(\Ec) \longrightarrow \Bsf$ we call $\Oc_f(1)$ the relative hyperplane bundle such that the associated relative evaluation map is $f^*\Ec^\vee \longrightarrow \Oc_f(1)$.
    \subsection{Main idea}\label{subsec:roofs}

        \begin{definition}\label{def:roof}
            A \emph{roof} of rank $r\ge2$ is a smooth Fano variety $\Fsf$ of Picard rank two, whose extremal contractions are $\PP^{r-1}$-bundles
			\begin{equation*}
				p_\pm:\Fsf=\PP_{\Zsf_\pm}(\Ec_\pm^\vee)\longrightarrow \Zsf_\pm,
			\end{equation*}
			and an ample line bundle $\Lc$ which is the relative $\Oc(1)$ for both projections and satisfies $\omega_{\Fsf}=\Lc^{-r}$. We will often denote a roof by the tuple $(\Fsf,p_-,p_+,\Lc)$.
		\end{definition}
		Observe that this definition forces the bases to have Picard rank one, and that ampleness of $\Lc$ implies ampleness of $\Ec_\pm=p_{\pm*}\Lc$. Moreover, the condition on $\omega_\Fsf$ gives $\det \Ec_\pm=\omega_{\Zsf_\pm}^\vee$. Therefore, Definition \ref{def:roof} is equivalent to the one by simple Mukai pairs in \cite[Definition~0.1 and Proposition~1.5]{Kanemitsu}\footnote{Recall that a simple Mukai pair is a pair $(\Xsf, \Ec)$ where $\Xsf$ is a smooth Fano variety of Picard rank one, $\Ec$ is an ample vector bundle of rank $r$ with $\det\Ec=\omega_\Xsf^\vee$, and $\PP_{\Xsf}(\Ec^\vee)$ admits a second $\PP^{r-1}$-bundle structure}.

        By \cite[Theorem~5.12]{Kanemitsu}, a roof is isomorphic to one of the varieties in Table~\ref{tab:roofs} if $r=2$, $\dim\Zsf_\pm\leq r+2$ or $\dim\Fsf\leq7$. Hence, in order to prove Theorem~\ref{intro:roofs}, we may assume that
        \begin{equation*}
            r\geq3,\qquad \dim\Zsf_\pm\geq r+3.
        \end{equation*}
        We will prove that, under these assumptions, the two projective bundle structures are \emph{mutually uniform}. In other words, the splitting type of $p_\pm^*\Ec_\pm$ on a line in a fiber of $p_\mp$ is independent of the choice of the line. By \cite[Theorem~3.2]{ORS}, this implies that $\Fsf$ is rational homogeneous.

        Let us consider a line $\ell_+$ in a fiber of $p_+$ and call $f\colon\PP^1\longrightarrow\Zsf_-$ its projection. We will often call $f$ or its image a \emph{projected line} in $\Zsf_-$. A \emph{lift} of $f$ is a morphism $\widetilde f \colon \PP^1\longrightarrow \Fsf$ such that $ p_- \circ \widetilde f = f$ and $ \widetilde f^* \Lc \simeq \Oc(1)$. We use the same terminology for projected lines in $\Zsf_+$. The lifts of $f$ to lines in the fibers of $p_+$ correspond to the quotients $f^*\Ec_-\twoheadrightarrow\Oc(1)$. Indeed, by the universal property of the projective bundle, such a quotient gives a lift $\widetilde f$ of $f$ with $\widetilde f^*\Lc\simeq\Oc(1)$. Since $\widetilde f$ and $\ell_+$ have the same projection by $p_-$ and the same degree with respect to $\Lc$, they are numerically equivalent. Hence $\widetilde f$ maps $\PP^1$ isomorphically to a line in a fiber of $p_+$.

        We will first prove a bound on the degree of $f^*\Ec_-$, and then study how the dimension of the space of lifts varies with $f$. We will show that this dimension, which is one less than the multiplicity of $\Oc(1)$ in the splitting of $f^*\Ec_-$, is independent of the choice of the line. Together with the degree bound, this will allow us to prove mutual uniformity, except in one case with distinct indices, which we will treat by considering the variety of pointed lines in the fibers of $p_-$.

    \subsection{The cohomology of a roof}\label{subsec:cohomology-roofs}
        For later convenience, in the following lemma we allow the two projective bundles to have different relative dimensions.

        \begin{lemma}\label{lem:cohomology-roof}
            Let $\Fsf$ be a smooth projective variety of Picard rank two whose two extremal contractions $p_\pm\colon\Fsf\longrightarrow\Zsf_\pm$ are projective bundles. Then the cohomology of $\Fsf$ and $\Zsf_\pm$ is concentrated in degree $(p,p)$ for $0\leq p\leq \dim\Fsf$.
        \end{lemma}
        \begin{proof}
            By \cite[Corollary~2.5 and its proof]{Kanemitsu}, any two points of $\Fsf$ can be joined by a chain of fibers of $p_-$ and $p_+$. Fix a point $w\in\Fsf$ and let us call $e_i\colon\Tsf_i\longrightarrow\Fsf$ the evaluation at the last point of a chain of length $i$ starting at $w$. More precisely, set $\Tsf_0=\{w\}$ and consider the Cartesian squares
            \begin{equation*}
                \begin{tikzcd}[column sep=large,row sep=large]
                    \Tsf_{i+1}\ar{r}{e_{i+1}}\ar[swap]{d}{\pi_{i+1}} & \Fsf\ar{d}{p_\sigma}\\
                    \Tsf_i\ar{r}{p_\sigma\circ e_i} & \Zsf_\sigma
                \end{tikzcd}
            \end{equation*}
            where $\sigma$ alternates between $-$ and $+$. The images of the $e_i$ form an increasing sequence of closed irreducible subvarieties whose union is $\Fsf$. Hence $e_i$ is surjective for $i$ large enough. Since $\Tsf_i$ is an iterated projective bundle over a point and the pullbacks along $e_i$ and $p_\pm$ are injective by the projection formula, the claim follows.
        \end{proof}

    \subsection{A bound on the degree of a projected line}\label{subsec:degree-bound}
        Call $\iota_\pm$ the Fano indices of $\Zsf_\pm$, ordered in such a way that $\iota_-\leq\iota_+$, and call $H_\pm$ the primitive ample generator of $\Pic(\Zsf_\pm)$ and $\xi=c_1(\Lc)$. We will omit pullbacks of $H_\pm$. Given a line $\ell_\pm$ in a fiber of $p_\pm$, we have
        \begin{equation}\label{eq:degree-projected-line}
            H_-+H_+=\mu\xi,\qquad
            \mu=H_-\cdot\ell_+=H_+\cdot\ell_-.
        \end{equation}
        Indeed, both $(H_-,\xi)$ and $(H_+,\xi)$ are integral bases of $\Pic(\Fsf)$, and the two degrees are positive. Let us call $n=\dim\Zsf_\pm$ and $m=r-1$. We will denote by $k_\pm$ the degree of the relative canonical divisor of $p_\pm$ on $\ell_\mp$.
        Thus:
        \begin{equation*}
            k_\pm=K_{\Fsf/\Zsf_\pm}\cdot\ell_\mp=\mu\iota_\pm-r,\qquad
            \omega_{p_\pm}|_{p_\mp^{-1}(z)}\simeq\Oc_{\PP^m}(k_\pm)
        \end{equation*}
        for every $z\in\Zsf_\mp$. Observe that $0\leq k_-\leq k_+$.

        \begin{definition}\label{def:chern-curve}
            Let $\Dsf$ be a smooth projective variety of dimension $d\geq1$. If the topological Euler characteristic
            \begin{equation*}
                e_\Dsf=\sum_{i=0}^{2d}(-1)^i\dim H^i(\Dsf,\CC)
            \end{equation*}
            is nonzero, let us introduce the following one-cycle class with rational coefficients, which will be useful in the remainder of this section:
            \begin{equation*}
                C_\Dsf\coloneqq\frac{c_{d-1}(T_\Dsf)\cap[\Dsf]}{e_\Dsf}.
            \end{equation*}
        \end{definition}
        By Lemma~\ref{lem:cohomology-roof} the Euler characteristics of $\Fsf$ and $\Zsf_\pm$ are positive.

        \begin{lemma}\label{lem:degree-bound}
            The following inequalities hold:
            \begin{equation*}
                k_-k_+<r^2,\qquad \mu<\frac r{\iota_-}+\frac r{\iota_+},\qquad k_-\leq m.
            \end{equation*}
        \end{lemma}
        \begin{proof}
            For $r=2$ the first inequality follows from \cite[Proposition~2.9 and Corollary~2.10]{OSWW}. Indeed, the authors construct a scalar product $\langle\, ,\,\rangle$ on the real vector space of one-cycles on $\Fsf$ modulo numerical equivalence such that
            \begin{equation*}
                -k_\pm=c_1(T_{p_\pm})\cdot\ell_\mp
                =2\frac{\langle\ell_\pm,\ell_\mp\rangle}{\langle\ell_\pm,\ell_\pm\rangle}.
            \end{equation*}
            Since the classes of $\ell_-$ and $\ell_+$ are linearly independent, the Cauchy--Schwarz inequality gives $k_-k_+<4$. The second inequality is equivalent to the first one, and the third follows from $0\leq k_-\leq k_+$.

            Our approach is a direct generalization of the following interpretation of the reflections of \cite[\S2.2]{OSWW}. Let us write the Grothendieck relation of $p_-$ in terms of $H_+$. Substituting $\xi=(H_-+H_+)/\mu$ and multiplying by $\mu^r$, we get $G_-(H_+)=0$, where
            \begin{equation*}
                \begin{aligned}
                    G_-(t)&\coloneqq\sum_{i=0}^r(-\mu)^i c_i(\Ec_-)(t+H_-)^{r-i}\\
                    &=t^r-k_-H_-t^{r-1}
                    +\left[\mu^2c_2(\Ec_-)-(r-1)\left(\mu\iota_--\frac r2\right)H_-^2\right]t^{r-2}+\cdots.
                \end{aligned}
            \end{equation*}
            We define $G_+$ analogously.

            Observe that for $r=2$ the constant term cancels in the difference below, giving the following identity in $\CC[H_-,H_+,t]$
            \begin{equation*}
                G_-(t)-G_-(H_+)=(t-H_+)(t+H_+-k_-H_-).
            \end{equation*}
            In analogy with \cite[§2.2]{OSWW} for $r = 2$, we call \emph{reflection associated with }\(p_-\) the involution
            \begin{equation*}
                D \longmapsto D+(D \cdot \ell_-) K_{\Fsf / \Zsf_-}.
            \end{equation*}
            This transformation fixes the pullback of every divisor on $\Zsf_-$ and maps $K_{\Fsf / \Zsf_-}$ to its opposite. In particular, it fixes \(H_-\) and maps \(H_+\) to the following class:
            \begin{equation*}
                H_+ + (H_+ \cdot \ell_-) K_{\Fsf/\Zsf_-}
                =H_+ + \mu K_{\Fsf/\Zsf_-} = k_- H_- - H_+.
            \end{equation*}
            Thus the two roots of $G_-(t)=G_-(H_+)$ are $H_+$ and its image under this reflection. In \cite{OSWW}, the authors show that the two reflections generate a finite group, and obtain the above scalar product by averaging over its dual action on the space of numerical curve classes. Let us consider an orbit of this action and choose a class \(w\) in this orbit maximizing \(|\xi\cdot w|\). Observe that, writing
            \[
                a=H_-\cdot w,\qquad b=H_+\cdot w,
            \]
            the dual reflections act on the pair \((a,b)\) as follows
            \[
                (a,b)\longmapsto(a,k_-a-b),\qquad
                (a,b)\longmapsto(k_+b-a,b).
            \]
            Hence, by maximality of \(|\xi\cdot w|=|a+b|/\mu\), exchanging the two roots of either equation cannot increase the absolute value of the sum of the coordinates.

            In arbitrary rank, we proceed as follows. Let us first prove that $\mu \leq r / \iota_-+r / \iota_+$. Choose homogeneous presentations $S_\pm = \CC[H_\pm,\mathbf u_\pm] \twoheadrightarrow H^{2*}(\Zsf_\pm, \CC)$ with generators of positive degree, graded by codimension, using the same notation for the generators and their images. By the projective bundle formula, $H^{2*}(\Fsf,\CC)$ is generated over $H^{2*}(\Zsf_-,\CC)$ by $\xi$. Since $\mu\xi=H_-+H_+$ by Equation~\ref{eq:degree-projected-line}, the two pullbacks induce a surjection
            \begin{equation*}
                P \coloneqq S_- \otimes_\CC S_+ \longrightarrow H^{2*}(\Fsf, \CC).
            \end{equation*}
            Call $I$ its kernel and $I_\pm$ the kernels of the two presentations $S_\pm \twoheadrightarrow H^{2*}(\Zsf_\pm,\CC)$. Let us choose homogeneous lifts to $S_\pm$ of the Chern classes of $\Ec_\pm$, taking $\iota_\pm H_\pm$ for the first Chern class. We still denote by $G_\pm$ the resulting polynomials in $S_\pm[t]$. Similarly, let $q_{-,j}(H_+)$ be a homogeneous lift to $S_-[H_+]$ of the class $u_{+,j}$. Since $H^{2*}(\Fsf,\CC)\simeq H^{2*}(\Zsf_-,\CC)[t]/(G_-(t))$, we get
            \begin{equation}\label{eq:two-presentations}
                I=\bigl(I_-,G_-(H_+),\ u_{+,j}-q_{-,j}(H_+)\ \text{for all }j\bigr).
            \end{equation}
            Choose finitely many homogeneous generators of $I_-$ and call $\Sigma_-$ the resulting set of generators of $I$ in Equation~\ref{eq:two-presentations}. We define $\Sigma_+$ analogously.

            Let us consider the closed unit polydisc in $\Spec P$. For every $\varepsilon>0$, let $w$ be a point of this polydisc at which $|\xi|=|(H_-+H_+)/\mu|$ is maximal among the points satisfying
            \begin{equation*}
                |f(w)|\leq\varepsilon\qquad\text{for every }f\in\Sigma_-\cup\Sigma_+.
            \end{equation*}
            Observe that $\xi(w)\neq0$, since these inequalities hold in a neighborhood of the origin. Since $P/I$ is finite dimensional, a power of each variable belongs to $I$. Hence the origin is the only common zero of the generators and, by compactness, $w$ tends to the origin as $\varepsilon$ tends to zero.

            Keeping the $S_-$-coordinates of $w$ fixed, let us replace $H_+(w)$ by any of the roots of
            \begin{equation*}
                G_-(t)=G_-(H_+(w)),
            \end{equation*}
            where the coefficients are evaluated at $w$. By Equation~\ref{eq:two-presentations}, there is a unique choice of the remaining coordinates giving a point $w'$ such that $g(w')=g(w)$ for every $g\in\Sigma_-$. Since the equation tends to $t^r=0$ and the $q_{-,j}$ are homogeneous of positive degree, $w'$ tends to the origin as well.

            Given $f\in\Sigma_+$, write $f=\sum_{g\in\Sigma_-}a_g g$ with $a_g\in P$. Then
            \begin{equation*}
                f(w')-f(w)=\sum_{g\in\Sigma_-}\bigl(a_g(w')-a_g(w)\bigr)g(w)=o(\varepsilon).
            \end{equation*}
            Thus, for some $\delta\geq0$ tending to zero with $\varepsilon$, we have $|f(w')|\leq(1+\delta)\varepsilon$ for every $f\in\Sigma_-\cup\Sigma_+$ and every choice of the root. For $\varepsilon$ sufficiently small, $w'$ belongs to the unit polydisc. By homogeneity, if we divide each coordinate of degree $d$ by $(1+\delta)^d$, the resulting point satisfies the same inequalities as $w$. Hence, by maximality,
            \begin{equation*}
                |\xi(w')|\leq(1+\delta)|\xi(w)|.
            \end{equation*}

            By the usual Vieta's formula, the average of the $r$ values of $H_+(w')$, counted with multiplicities, is $k_-H_-(w)/r$. Hence the average of the corresponding values of $\xi(w')$ is
            \begin{equation*}
                \frac{1}{\mu}\left(H_-(w)+\frac{k_-}{r}H_-(w)\right)=\frac{\iota_-}{r}H_-(w).
            \end{equation*}
            Applying the same argument to $p_+$ at the same point $w$, we get
            \begin{equation*}
                \frac{\iota_\pm}{r}|H_\pm(w)|\leq(1+o(1))|\xi(w)|.
            \end{equation*}
            It follows that
            \begin{equation*}
                \mu|\xi(w)|\leq |H_-(w)|+|H_+(w)|
                \leq\left(\frac r{\iota_-}+\frac r{\iota_+}\right)(1+o(1))|\xi(w)|.
            \end{equation*}
            Dividing by $|\xi(w)|$ and letting $\varepsilon$ tend to zero proves the claim.

            To exclude equality, let us consider a $\PP^{s-1}$-bundle $\pi\colon\Usf\longrightarrow\Dsf$ with $s\geq2$ and $\Dsf$ as in Definition~\ref{def:chern-curve}. We claim that
            \begin{equation}\label{eq:chern-pushforward}
                \pi_*C_\Usf=C_\Dsf,\qquad c_1(T_\pi)\cdot C_\Usf=\binom{s}{2}.
            \end{equation}
            Indeed, writing $d=\dim\Dsf$, we get from the relative tangent sequence
            \begin{equation*}
                c_{d+s-2}(T_\Usf)=
                c_{s-1}(T_\pi)\pi^*c_{d-1}(T_\Dsf)
                +c_{s-2}(T_\pi)\pi^*c_d(T_\Dsf).
            \end{equation*}
            By the relative Euler sequence and the projective bundle formula we have
            \begin{equation*}
                \pi_*c_{s-1}(T_\pi)=s,\qquad
                \pi_*\bigl(c_1(T_\pi)c_{s-1}(T_\pi)\bigr)=0,\qquad
                \pi_*\bigl(c_1(T_\pi)c_{s-2}(T_\pi)\bigr)=s\binom{s}{2}.
            \end{equation*}
            The claim follows by the projection formula, recalling that $e_\Usf=se_\Dsf$.

            Let us apply Equation~\ref{eq:chern-pushforward} to $p_-$ and $p_+$. Since $c_1(T_{p_\pm})=r\xi-\iota_\pm H_\pm$, by Equation~\ref{eq:degree-projected-line} we obtain
            \begin{equation*}
                \begin{aligned}
                    \bigl(r(\iota_-+\iota_+)-\mu\iota_-\iota_+\bigr)\xi\cdot C_\Fsf
                    &=\bigl(\iota_+c_1(T_{p_-})+\iota_-c_1(T_{p_+})\bigr)\cdot C_\Fsf\\
                    &=\binom r2(\iota_-+\iota_+)>0.
                \end{aligned}
            \end{equation*}
            Hence $\mu\iota_-\iota_+<r(\iota_-+\iota_+)$, proving the first two inequalities. Since $k_-\leq k_+$, we get $k_-<r$, i.e. $k_-\leq m$.
        \end{proof}

        \begin{remark}\label{rem:roof-index}
            Notice that if $k_-=k_+=k$, then $H_-\cdot C_\Fsf=H_+\cdot C_\Fsf$ by Equation~\ref{eq:chern-pushforward}. Thus $H_\pm\cdot C_\Fsf=\frac{\mu}{2}\xi\cdot C_\Fsf$ and
            \begin{equation*}
                (r-k)H_\pm\cdot C_{\Zsf_\pm}=\mu\binom r2.
            \end{equation*}
        \end{remark}

    \subsection{Lifts of rational curves}\label{subsec:lifts}
        Throughout Sections~\ref{subsec:lifts}--\ref{subsec:distinct-indices}, in light of \cite[Theorem~5.12]{Kanemitsu}, we assume that
        \begin{equation*}
            r\geq3,\qquad n\geq r+3.
        \end{equation*}
        By means of Lemma~\ref{lem:degree-bound}, we will show that the rational curves of minimal degree on $\Zsf_-$ are precisely the projections of lines in the fibers of $p_+$. The dimension of the space of lifts of such a curve determines the multiplicity of $\Oc(1)$ in the splitting of $\Ec_-$ along the curve. We will see that the existence of two distinct lifts already forces the two bases to have the same index.

        \begin{lemma}\label{lem:minimal-projected-lines}
            The minimal $H_-$-degree of a rational curve on $\Zsf_-$ is $\mu$. The curves of minimal degree are precisely the images of lines in the fibers of $p_+$, and $p_-$ maps each such line birationally onto its image.
        \end{lemma}
        \begin{proof}
            Let $f\colon\PP^1\longrightarrow\Zsf_-$ be a nonconstant morphism of $H_-$-degree $d\leq\mu$. By ampleness of $\Ec_-$ and Lemma~\ref{lem:degree-bound} we have
            \begin{equation*}
                r\leq\deg f^*\Ec_-=d\iota_-\leq\mu\iota_-\leq2r-1.
            \end{equation*}
            Hence $f^*\Ec_-$ has at least one summand isomorphic to $\Oc(1)$. Any quotient $f^*\Ec_-\twoheadrightarrow\Oc(1)$ gives a lift $\widetilde f\colon\PP^1\longrightarrow\Fsf$ of $f$ such that $\widetilde f^*\Lc\simeq\Oc(1)$. By Equation~\ref{eq:degree-projected-line}, $p_+\circ\widetilde f$ has $H_+$-degree $\mu-d$. If this degree were positive, ampleness of $\Ec_+$ would give $\mu-d\geq r/\iota_+$. Since $d\geq r/\iota_-$, this contradicts Lemma~\ref{lem:degree-bound}.

            Thus $d=\mu$ and $p_+\circ\widetilde f$ has degree zero: that is, $\widetilde f$ maps $\PP^1$ isomorphically to a line in a fiber of $p_+$. Conversely, the restriction of $p_-$ to any such line has degree $\mu$ with respect to $H_-$. A multiple cover would give a rational curve of smaller degree on $\Zsf_-$.
        \end{proof}

        Given a line $\ell_+$ in a fiber of $p_+$, let us write $f=p_-|_{\ell_+}$. We have
        \begin{equation}\label{eq:splitting-lifts}
            f^*\Ec_-=\Oc(1)^{\oplus(j+1)}\oplus\bigoplus_{i=1}^{m-j}\Oc(1+e_i),
            \qquad e_i\geq1,\qquad\sum_i e_i=k_-,
        \end{equation}
        where $j+1$ is the multiplicity of $\Oc(1)$ in $f^*\Ec_-$. Observe that Equation~\ref{eq:splitting-lifts} holds also exchanging the signs, since the restriction of $p_+^*\Ec_+$ to a line in a fiber of $p_-$ has a quotient of degree one.

        Let us consider the space $\Pi\coloneqq\PP(\Hom(f^*\Ec_-,\Oc(1)))\simeq\PP^j$ of lifts of $f$. Let $g \colon \Pi \longrightarrow \Zsf_+$ be the morphism associating to each lift $\widetilde f$ of $f$ the point $z\in\Zsf_+$ such that the image of $\widetilde f$ is a line in $p_+^{-1}(z)$. The universal quotient map on $\PP^1\times\Pi$ induces a morphism $\gamma$ fitting in the following diagram
        \begin{equation}\label{eq:exchange-rulings}
            \begin{tikzcd}[column sep=huge]
                \PP^1\ar[swap]{d}{f} & \PP^1\times\Pi\ar[swap]{l}{\operatorname{pr}_1}\ar{r}{\operatorname{pr}_2}\ar{d}{\gamma} & \Pi\ar{d}{g}\\
                \Zsf_- & \Fsf\ar{l}{p_-}\ar{r}{p_+} & \Zsf_+.
            \end{tikzcd}
        \end{equation}
        Indeed, $\gamma^*\Lc\simeq\Oc(1,1)$ and $\gamma^*H_-=c_1(\Oc(\mu,0))$. Hence $\gamma^*H_+=c_1(\Oc(0,\mu))$ by Equation~\ref{eq:degree-projected-line}, and $p_+\circ\gamma$ factors through the second projection. For every $t\in\PP^1$, the restriction of $\gamma$ to $\{t\}\times\Pi$ is the linear embedding in $p_-^{-1}(f(t))$ given by evaluation at $t$.

        We will call a line in $\Pi$ a \emph{pencil of lifts} of $f$. Restricting Diagram~\ref{eq:exchange-rulings} to such a pencil we get a morphism $\PP^1\times\PP^1\longrightarrow\Fsf$. Exchanging the two rulings gives a pencil of lifts of a curve on $\Zsf_+$.

        \begin{lemma}\label{lem:fibers-of-lifts}
            If a projected line admits more than one lift, then $\iota_-=\iota_+$.
        \end{lemma}
        \begin{proof}
            Let us compute the class of $\gamma^*T_\Fsf$ in $K_0(\PP^1\times\Pi)$ in two ways. By the relative tangent sequences of $p_\pm$ and the corresponding Euler sequences we get
            \begin{equation*}
                \begin{aligned}
                    [\gamma^*T_\Fsf]+[\Oc]
                    &=[\operatorname{pr}_1^*f^*T_{\Zsf_-}]
                    +[\operatorname{pr}_1^*f^*\Ec_-^\vee\otimes\Oc(1,1)]\\
                    &=[\operatorname{pr}_2^*g^*T_{\Zsf_+}]
                    +[\operatorname{pr}_2^*g^*\Ec_+^\vee\otimes\Oc(1,1)].
                \end{aligned}
            \end{equation*}
            Twisting by $\Oc(-2,0)$ and applying $\Rder\operatorname{pr}_{2*}$ we obtain
            \begin{equation}\label{eq:tangent-on-lifts}
                [g^*T_{\Zsf_+}]=(n-r-k_-)[\Oc_\Pi]+(r+k_-)[\Oc_\Pi(1)].
            \end{equation}
            Indeed, $\chi(f^*T_{\Zsf_-}(-2))=r+k_--n$ and $\chi(f^*\Ec_-^\vee(-1))=-r-k_-$. If $\dim\Pi>0$, taking first Chern classes gives $\mu\iota_+=r+k_-=\mu\iota_-$.
        \end{proof}

    \subsection{Pencils of lifts}\label{subsec:pencils}
        Let us first assume that $\iota_-=\iota_+$ and write $k=k_-=k_+$. In this case Lemma~\ref{lem:minimal-projected-lines} applies to both bases.

        Call $\Ysf_-$ and $\mathfrak M_-$ the spaces of unpointed and one-pointed stable maps of genus zero and degree $\mu$ to $\Zsf_-$, respectively. Let $\pi\colon\mathfrak M_-\longrightarrow\Ysf_-$ be the forgetful morphism and $\operatorname{ev}\colon\mathfrak M_-\longrightarrow\Zsf_-$ the evaluation morphism. Projecting the lines in the fibers of $p_+$ to $\Zsf_-$ gives the fiber product:
        \begin{equation}\label{eq:universal-lines}
            \begin{tikzcd}[column sep=large,row sep=large]
                \mathfrak L_+\ar{r}\ar[swap]{d}{b} & \mathfrak M_-\ar{d}{\pi}\ar{r}{\operatorname{ev}} & \Zsf_-\\
                \Gsf_+\ar{r} & \Ysf_- &
            \end{tikzcd}
        \end{equation}
        where $\Gsf_+=\Gr_{\Zsf_+}(2,\Ec_+^\vee)$, $b$ is the universal line and $\pi$ is the universal curve. Indeed, by minimality, every map has a smooth irreducible source and is birational onto its image. In particular it has no automorphisms, and projecting a line leaves its source unchanged. We will use the same notation exchanging the signs.

        The morphism $\Gsf_+\longrightarrow\Ysf_-$ is surjective, hence $\Ysf_-$ is irreducible. Moreover, every $f$ is free. Indeed, on a lifted line $\ell$ the tangent sequence of $p_+$ is an extension of a trivial bundle by $T_{\PP^m}|_\ell$, hence it splits. Thus $f^*T_{\Zsf_-}$ is a quotient of a globally generated bundle. It follows that $\Ysf_-$ is smooth and $\operatorname{ev}$ is smooth, with fibers $\mathfrak M_z$ of dimension $\mu\iota_--2=m+k-1$ (see \cite[II.1]{Kollar}).

        Let us fix a point $z\in\Zsf_-$ and call $\Fsf_z$ the fiber of $p_-$ over $z$. A line in a fiber of $p_+$ through a given point is determined by its tangent direction at that point. Hence $\mathfrak L_+\simeq\PP_\Fsf(T_{p_+})$, and setting $\Vc_z=T_{p_+}|_{\Fsf_z}$ we obtain
        \begin{equation}\label{eq:diagram-of-lifts}
            \begin{tikzcd}[column sep=huge]
                \Fsf_z & \Bsf_z\coloneqq\PP_{\Fsf_z}(\Vc_z)\ar[swap]{l}{q}\ar{r}{\varphi} & \mathfrak M_z\\[-12pt]
                w & (\ell,w)\ar[maps to]{l}\ar[maps to]{r} & {[p_-|_\ell,w]}.
            \end{tikzcd}
        \end{equation}
        Here $[f,t]$ denotes the class of a map with marking $t$, up to a change of parametrization. The reduced fiber of $\varphi$ over $[f,t]$ is the space $\Pi$ of lifts of $f$. Indeed, the family in Diagram~\ref{eq:exchange-rulings} maps $\Pi$ onto this fiber, and its composition with $q$ is the linear embedding given by evaluation at $t$. Since $\varphi$ is surjective, $\mathfrak M_z$ is irreducible and rationally connected. The general fiber of $\varphi$ has dimension $2m-1-(m+k-1)=m-k$.

        Let us denote by $\zeta$ the relative hyperplane class of $q$ and by $\psi$ the first Chern class of $\omega_\pi|_{\mathfrak M_z}$. Since $\Oc_q(-1)$ is the tangent line at the marking, Diagram~\ref{eq:universal-lines} gives $\zeta=\varphi^*\psi$. By the relative Euler sequence of $q$, recalling that $c_1(\Vc_z)=-k\xi$, we get
        \begin{equation}\label{eq:canonical-lifts}
            -K_{\Bsf_z}=m\zeta+(r-k)\xi.
        \end{equation}

        Suppose that a curve on either base admits a pencil of lifts. Then $\Pic(\mathfrak M_z)=\ZZ\psi$ for every $z$ on both bases. Indeed, by exchanging the rulings in Diagram~\ref{eq:exchange-rulings}, on each side there exists a point $z$ such that $\varphi$ contracts a curve. Hence $b_2(\mathfrak M_z)=1$ by injectivity of pullback, since $b_2(\Bsf_z)=2$. By smoothness and properness of $\operatorname{ev}$ this holds for every $z$. Since $\mathfrak M_z$ is rationally connected, its Picard group is cyclic, and $\psi$ is the ample generator since $\varphi^*\psi$ has degree one on a line in a fiber of $q$.

        We claim that in this case
        \begin{equation}\label{eq:index-pencil}
            -K_{\mathfrak M_z}=i\psi,\qquad i<m+k.
        \end{equation}
        Indeed, $i$ is independent of $z$ on each base by smoothness of the evaluation. If $i\geq m+k$, then by \cite{KobayashiOchiai} we have $(\mathfrak M_z,\psi)\simeq(\PP^{m+k-1},\Oc(1))$. Let us choose a general $z\in\Zsf_-$. Since the family of minimal curves is unsplit and covering, by \cite[Proposition~2.2(4)]{AraujoMinimalCurves} the tangent map
        \begin{equation*}
            \mathfrak M_z\longrightarrow\PP(T_{\Zsf_-,z}),\qquad
            [f,t]\longmapsto [df_t(T_{\PP^1,t})]
        \end{equation*}
        is everywhere defined. Its pullback of the hyperplane class is $\psi$, hence its image is a linear subspace. By \cite[Theorem~1.1]{AraujoMinimalCurves}, there is a projective bundle structure on a dense open subset of $\Zsf_-$ such that every curve of our family meeting this open subset is a line in a fiber. If the base had positive dimension, the closure of the inverse image of a divisor on the base would be disjoint from a general fiber, contradicting $\rho(\Zsf_-)=1$. Thus $\Zsf_-\simeq\PP^n$ and $\mu=1$. Since $H_-\cdot C_{\PP^n}=n/2$ by the Euler sequence and $n=r+k-1$, Remark~\ref{rem:roof-index} gives
        \begin{equation*}
            (r-k)(r+k-1)=r(r-1).
        \end{equation*}
        Hence $k=0$ or $1$, contradicting $n\geq r+3$. The same argument applies to $\Zsf_+$.

        \begin{lemma}\label{lem:large-lifts}
            The space of lifts of a rational curve of minimal degree on either base has dimension at most one.
        \end{lemma}

        \begin{proof}
            Let us compute the dimension of the fiber of the evaluation morphism by computing the rank of its tangent bundle. We will do so along a pencil of curves, in order to compute its degree at the same time.

            Suppose that the space $\Pi$ of lifts of $f$ contains a plane. Let us fix a point $w$ of this plane, set $z'=g(w)$ and project the pencil of lines through $w$ to $\Zsf_+$ by means of $g$ in Diagram~\ref{eq:exchange-rulings}. We obtain a morphism $\lambda\colon\PP^1\longrightarrow\mathfrak M_{z'}$. The pullback of the universal curve is the blowup $\Ssf$ of the plane at $w$. Call $u\colon\Ssf\longrightarrow\PP^1$ the projection, $E$ the exceptional section and $H$ the pullback of the hyperplane class. We still denote by $g$ the induced morphism from $\Ssf$ to $\Zsf_+$.

            Given $[h,t]\in\mathfrak M_{z'}$, the infinitesimal deformations of $h$ fixing the image of $t$ are given by the sections of $h^*T_{\Zsf_+}(-t)$. In order to obtain the tangent space to $\mathfrak M_{z'}$ at $[h,t]$, we need to take the quotient by the infinitesimal automorphisms of $\PP^1$ fixing $t$, which are given by the sections of $T_{\PP^1}(-t)$.

            Since the marking on each fiber of $u$ is given by its intersection with $E$, by cohomology and base change we get the following exact sequence of vector bundles on $\PP^1$
            \begin{equation*}
                0\longrightarrow u_*(T_u(-E))
                \longrightarrow u_*(g^*T_{\Zsf_+}(-E))
                \longrightarrow\lambda^*T_{\mathfrak M_{z'}}
                \longrightarrow0.
            \end{equation*}
            Observe that both higher direct images vanish, since every $h$ is free.

            Let us pull back Equation~\ref{eq:tangent-on-lifts} to $\Ssf$ and twist by $\Oc_\Ssf(-E)$. Since $\Oc_\Ssf(-E)$ is fiberwise acyclic and $H-E=u^*c_1(\Oc_{\PP^1}(1))$, pushing forward to $\PP^1$ we get in $K_0(\PP^1)$
            \begin{equation*}
                [u_*(g^*T_{\Zsf_+}(-E))]
                =(r+k)[\Oc_{\PP^1}(1)].
            \end{equation*}
            Moreover, $T_u(-E)\simeq\Oc_\Ssf(H)$ and $u_*\Oc_\Ssf(H)\simeq\Oc_{\PP^1}\oplus\Oc_{\PP^1}(1)$. Hence
            \begin{equation*}
                [\lambda^*T_{\mathfrak M_{z'}}]
                =(r+k-1)[\Oc_{\PP^1}(1)]-[\Oc_{\PP^1}].
            \end{equation*}
            Taking ranks and first Chern classes we get, respectively,
            \begin{equation*}
                \dim\mathfrak M_{z'}=m+k-1,\qquad
                \deg\lambda^*(-K_{\mathfrak M_{z'}})=m+k.
            \end{equation*}
            Since $E^2=-1$, we have $\deg\lambda^*\psi=1$, contradicting Equation~\ref{eq:index-pencil}.
        \end{proof}
        If $k<m$, Equation~\ref{eq:splitting-lifts} gives $j\geq m-k\geq1$. Hence $j=1$, $k=m-1$ and all the $e_i$ are equal to one. This proves mutual uniformity in this case.

    \subsection{Jumping lines}\label{subsec:jumping-lines}
        If $\iota_-<\iota_+$, we already know by Lemma~\ref{lem:fibers-of-lifts} that every projected line admits a unique lift. We will see in Section~\ref{subsec:distinct-indices} that this suffices to prove mutual uniformity except in one case, which requires a separate argument. When the indices coincide, the only remaining obstruction to mutual uniformity is that the dimension of the space of lifts might jump from zero to one for $k=m$.

        Therefore, let us now assume that $k=m$ for the remainder of Section \ref{subsec:jumping-lines}. In light of Lemma~\ref{lem:large-lifts}, a rational curve of minimal degree on either base admits either a unique lift or a pencil of lifts. A line in a fiber of $p_+$ is called a \emph{jumping line} if its projection to $\Zsf_-$ admits a pencil of lifts, and we use the same terminology exchanging the signs.\footnote{This agrees with the usual terminology \cite[Introduction]{ElliaJumpingLines}. Indeed, for a general line $\ell_+$ in the fibers of $p_+$ we have $j=m-k=0$, hence $p_-^*\Ec_-|_{\ell_+}\simeq\Oc(1)\oplus\Oc(2)^{\oplus m}$ by Equation~\ref{eq:splitting-lifts}. Since $\sum_i e_i=m$, the splitting changes to $\Oc(1)^{\oplus2}\oplus\Oc(2)^{\oplus(m-2)}\oplus\Oc(3)$ precisely when $j=1$, i.e. when the projection of $\ell_+$ admits a pencil of lifts.}

        \begin{proposition}\label{prop:jumping-lines}
            If $k_-=k_+=m$, the two projective bundle structures are mutually uniform.
        \end{proposition}
        \begin{proof}
            By Equation~\ref{eq:splitting-lifts}, it suffices to prove that there are no jumping lines. Suppose by contradiction that there exists a jumping line.

            Let us first describe the morphism $\Gsf_+\longrightarrow\Ysf_-$ of Diagram~\ref{eq:universal-lines}. We claim that it is the blowup of the locus $\Wsf_-\subset\Ysf_-$ of curves admitting a pencil of lifts. To see this, choose, \'etale locally over $\Ysf_-$, a line bundle $\Nc$ of relative degree one on the universal curve. Consider a two-term complex of vector bundles
            \begin{equation*}
                \Ac^0\xrightarrow{\delta}\Ac^1
            \end{equation*}
            representing $\Rder\pi_*(\operatorname{ev}^*\Ec_-^\vee\otimes\Nc)$ in degrees zero and one. Then $\Gsf_+$ is locally given in $\PP(\Ac^0)$ by the vanishing of the composition
            \begin{equation*}
                \Oc(-1)\longrightarrow\Ac^0\xrightarrow{\delta}\Ac^1.
            \end{equation*}
            Indeed, every nonzero morphism $f^*\Ec_-\longrightarrow\Oc(1)$ is surjective. In families, a line subbundle of $\Ac^0$ killed by $\delta$ gives a lift whose composition with $p_+$ is constant along the fibers of the universal curve, since the pullback of a very ample line bundle has relative degree zero and descends together with its sections. Conversely, on a family of lifted lines the pullback of $\Lc$ differs from $\Nc$ by a twist from the base, giving back the line subbundle.

            Since $\rk\Ac^0-\rk\Ac^1=r-k=1$, around a point of $\Wsf_-$ we can remove an invertible block of $\delta$ and are left with a morphism $\Oc^{\oplus2}\xrightarrow{(s,t)}\Oc$. Thus $\Gsf_+$ is given locally by
            \begin{equation*}
                su+tv=0,\qquad [u:v]\in\PP^1.
            \end{equation*}
            Smoothness at every point of the fiber implies that $ds$ and $dt$ are independent along $\Wsf_-=\{s=t=0\}$. Thus $\Wsf_-$ is smooth of codimension two and the above equation describes its blowup. Pulling back to $\mathfrak M_z$ we obtain the same local description for $\Bsf_z$. Since $\Bsf_z$ is smooth of the expected dimension, $\varphi$ is the blowup of the smooth codimension two subvariety $\Wsf_z=\mathfrak M_z\times_{\Ysf_-}\Wsf_-$. Notice that $\Wsf_z$ cannot be empty, since otherwise $\varphi$ would be an isomorphism, whereas $\Bsf_z$ and $\mathfrak M_z$ have Picard numbers two and one, respectively. The exceptional divisor $\Esf_z$ of $\varphi$ is the pullback of the exceptional divisor $\Jsf_+\subset\Gsf_+$.

            Write $-K_{\mathfrak M_z}=(m+a)\psi$. By Equation~\ref{eq:canonical-lifts} and the canonical bundle formula for a blowup we get
            \begin{equation}\label{eq:exceptional-lifts}
                [\Esf_z]=a\zeta-\xi.
            \end{equation}
            Restricting to a general fiber of $q$ gives $a\geq0$. Since $-\xi$ is not effective, we conclude that $1\leq a<m$ by Equation~\ref{eq:index-pencil}.

            Call $\rho\colon\Gsf_+\longrightarrow\Zsf_+$ the projection and $H$ the Pl\"ucker class. By the relative Euler sequence, $c_1(\omega_b)=b^*H-2\xi$. Hence $b^*H$ restricts to $\zeta+2\xi$ on $\Bsf_z$, while $b^*\rho^*H_+$ restricts to $\mu\xi$. Comparing with Equation~\ref{eq:exceptional-lifts} we find
            \begin{equation}\label{eq:jumping-divisor}
                \Oc_{\Gsf_+}(\Jsf_+)\simeq\Oc_{\Gsf_+}(aH)\otimes\rho^*\Nc_+,\qquad
                c_1(\Nc_+)=-\frac{2a+1}{\mu}H_+.
            \end{equation}
            Let $a'$ be the integer obtained exchanging the signs.

            Observe that $\Wsf_z$ has another description. Indeed, evaluating a pencil at the marking gives a line in $\Fsf_z$. We claim that this identifies $\Wsf_z$ with the variety of jumping lines in $\Fsf_z$. More precisely, we have an isomorphism over $\Zsf_-$
            \begin{equation}\label{eq:opposite-center}
                \mathfrak M_-\times_{\Ysf_-}\Wsf_-\simeq\Jsf_-\subset\Gsf_-.
            \end{equation}
            To construct the inverse, fix a jumping line $\ell\subset\Fsf_z$. The lifts of $p_+|_\ell$ form a pencil with a distinguished point corresponding to $\ell$. Exchanging the two rulings in Diagram~\ref{eq:exchange-rulings} we obtain a curve on $\Zsf_-$ parametrized by this pencil, marked at the distinguished point. This gives the desired inverse, since by Lemma~\ref{lem:large-lifts} the pencil obtained exchanging the rulings is the whole space of lifts. Both constructions are morphisms. Indeed, after restricting the complex to $\Wsf_\pm$, the kernel of $\delta|_{\Wsf_\pm}$ is locally free of rank two and its formation commutes with base change. Locally trivializing this kernel and the universal curve gives Diagram~\ref{eq:exchange-rulings} in families. The constructions are independent of both trivializations, and the two morphisms are inverse since both varieties are reduced.

            Restricting Equation~\ref{eq:opposite-center} over $z$, we see that $\Wsf_z$ is a smooth hypersurface of degree $a'$ in $\Gr(2,\Ec_{-,z}^\vee)$. Moreover $q$ maps each fiber of $\Esf_z\longrightarrow\Wsf_z$ isomorphically to the corresponding line. Thus $\Esf_z$ is the universal line over $\Wsf_z$, and we get two descriptions of $\Esf_z$ as a divisor in a projective bundle over $\Fsf_z$
            \begin{equation*}
                \begin{tikzcd}[column sep=large,row sep=large]
                    \PP_{\Fsf_z}(\Vc_z)\ar[swap]{dr}{q} &
                    \Esf_z\ar[hook',swap]{l}{a\zeta-\xi}\ar{d}\ar[hook]{r}{a'H} &
                    \PP_{\Fsf_z}(T_{\Fsf_z})\ar{dl}\\
                    & \Fsf_z &
                \end{tikzcd}
            \end{equation*}
            where $H$ denotes the pullback of the Pl\"ucker class from $\Gr(2,\Ec_{-,z}^\vee)$. As above, $H-2\xi$ is the relative hyperplane class of the projective bundle on the right. Computing the canonical bundle of $\Esf_z$ by adjunction in both projective bundles we get
            \begin{equation*}
                K_{\Esf_z}=(a-m)\zeta-2\xi=(a'-m)H-2\xi.
            \end{equation*}
            Hence $\zeta=tH$ on $\Esf_z$, where $t=(m-a')/(m-a)$. Let us push forward $\zeta^{m-2}$ and $\zeta^{m-1}$ from $\Esf_z$ to $\Fsf_z$. By the projective bundle formula on the left, since $c_1(\Vc_z)=-m\xi$, we obtain $a$ and $(am-1)\xi$, respectively. On the right the pushforwards of $H^{m-1}$ and $H^m$ from the ambient bundle are $1$ and $2m\xi-c_1(T_{\Fsf_z})=(m-1)\xi$. Therefore
            \begin{equation*}
                a=a't^{m-2},\qquad am-1=a't^{m-1}(m-1).
            \end{equation*}
            Dividing the second equality by the first one gives
            \begin{equation*}
                a-a'=(m-a)(t-1)=\frac{(m-a)(a-1)}{a(m-1)}.
            \end{equation*}
            Since $1\leq a<m$, the right hand side is a nonnegative integer strictly smaller than one. It follows that $a=a'=1$.

            By Equation~\ref{eq:jumping-divisor}, $\Jsf_+$ is cut out by a section of $\wedge^2\Ec_+\otimes\Nc_+$. The corresponding skew-symmetric form on $\Ec_+^\vee$ has kernel of dimension at most one at every point, since a two-plane in the kernel would give a singular point of the hyperplane section. If $r$ were even, we would have $\Ec_+^\vee\simeq\Ec_+\otimes\Nc_+$. Taking determinants gives $2(2m+1)=3(m+1)$, contradicting $m\geq2$.

            Hence the kernel is a line bundle $\Kc_+$, giving a section $s_+$ of $p_+$. Its image consists of the points through which every line in the corresponding fiber is jumping. Away from this section the jumping directions form a hyperplane in $\PP^{m-1}$. Given $w\in\Fsf$, exchanging the two rulings with $w$ as marking identifies the varieties of jumping lines through $w$ in the two fibers. Thus $s_+(\Zsf_+)=s_-(\Zsf_-)$ and $p_-\circ s_+$ is an isomorphism.

            The induced pairing on $\Ec_+^\vee/\Kc_+$ with values in $\Nc_+$ is nondegenerate. Taking determinants and recalling that $s_+^*\Lc\simeq\Kc_+^\vee$, we obtain
            \begin{equation*}
                c_1(\Ec_+^\vee/\Kc_+)=-\frac{3m}{2\mu}H_+,\qquad
                (p_-\circ s_+)^*H_-=\mu s_+^*\xi-H_+=\frac m2H_+.
            \end{equation*}
            It follows that $m=2$, since an isomorphism preserves the ample generators. Now $\Fsf$ admits two $\PP^2$-bundle structures with a common section. By a result of Kanemitsu \cite[Proposition~3.6]{KanemitsuCorankThree} we have $\dim\Zsf_\pm\leq5$, contradicting our assumption.
        \end{proof}

    \subsection{The case of distinct indices}\label{subsec:distinct-indices}
        To deal with the case of distinct indices, we will consider a second pair of projective bundles, obtained by marking a point on a line in a fiber of $p_-$. Let us first prove the following lemma.

        \begin{lemma}\label{lem:unequal-auxiliary-base}
            Let $\Usf$ be a smooth projective variety of Picard rank two admitting two projective bundle structures
            \begin{equation}\label{eq:auxiliary-bundles}
                \begin{tikzcd}[column sep=huge]
                    \Ssf & \Usf\ar[l,"b"',"\PP^1"]\ar[r,"a","\PP^m"'] & \Tsf
                \end{tikzcd}
            \end{equation}
            with $m\geq2$. Denote by $x,y$ the pullbacks of the ample generators of $\Ssf,\Tsf$, respectively. Assume the following:
            \begin{equation}\label{eq:auxiliary-tangents}
                c_1(T_b)=2y-x,\qquad c_1(T_a)=(m+1)x-(m+2)y.
            \end{equation}
            Then $m=2$, $\Tsf\simeq\Qsf^6$ and the differential of $a$ induces an inclusion of vector bundles
            \begin{equation*}
                \Dc\coloneqq(a_*\Omega^1_b)^\vee\lhook\joinrel\longrightarrow T_\Tsf.
            \end{equation*}
        \end{lemma}
        \begin{proof}
            Restricting Equation~\ref{eq:auxiliary-tangents} to the fibers of $b$ and $a$ we see that $y$ and $x$ have relative degree one, respectively. Hence $-K_\Usf=(m+1)x+2y$ and $-K_\Tsf=(m+4)y$, where we omit the pullback by $a$. Moreover, since $T_b$ restricts to $\Oc(-1)$ on the fibers of $a$, we have
            \begin{equation*}
                \Usf=\PP_\Tsf(\Dc),\qquad T_b=\Oc_a(-1),\qquad
                c_1(\Dc)=my,
            \end{equation*}
            where the last equality follows from the relative Euler sequence of $a$.

            The composition $T_b\longrightarrow T_\Usf\xrightarrow{da}a^*T_\Tsf$ induces a morphism $\Dc\longrightarrow T_\Tsf$. Let us check that it is generically injective. The images by $a$ of the fibers of $b$ form a covering family of rational curves of $y$-degree one. In particular, an irreducible component of the space of rational curves containing this family is unsplit. By \cite[Theorem~3.3(1)]{KebekusSingularCurves}, all its members passing through a general point $t\in\Tsf$ are immersed at $t$. Thus the linear map $\Dc_t\longrightarrow T_{\Tsf,t}$ does not vanish on any of the lines parametrized by $a^{-1}(t)=\PP(\Dc_t)$, proving the claim.

            Suppose by contradiction that $\Tsf$ is neither a projective space nor a quadric. We claim that every subsheaf $\Fc\subset T_\Tsf$ of rank $k>0$ with $c_1(\Fc)=ey$ satisfies $e\leq k-1$. Indeed, taking the tensor square of the determinant of the inclusion gives a nonzero morphism
            \begin{equation*}
                \Oc_\Tsf(2ey)\longrightarrow T_\Tsf^{\otimes 2k}.
            \end{equation*}
            If $e\geq k$, applying \cite[Theorem~B]{DruelParis} to the ample vector bundle $\Oc_\Tsf(y)^{\oplus(2k-1)}\oplus\Oc_\Tsf((2e-2k+1)y)$ gives a contradiction.

            Let $\Vc\subset T_\Tsf$ be the saturation of the image of $\Dc$ and set $\Nc=T_\Tsf/\Vc$. By the above inequality and $c_1(\Dc)=my$ we have $c_1(\Vc)=my$. Computing degrees in units of $y$, every subsheaf of $\Vc$ of rank $0<k<m+1$ has slope at most $(k-1)/k<m/(m+1)$. Hence $\Vc$ is stable. Moreover, every subsheaf of $\Nc$ has slope at most one, as one sees by applying the same inequality to its inverse image in $T_\Tsf$. It follows that the morphism induced by the Lie bracket
            \begin{equation*}
                \Vc\otimes\Vc\longrightarrow\Nc
            \end{equation*}
            vanishes. Indeed, by \cite[Theorem~4.2]{GrebKebekusPeternell} the reflexive hull of $\Vc\otimes\Vc$ is semistable of slope $2m/(m+1)>1$. The same holds for $\Vc\otimes\Vc$ modulo torsion, since the two sheaves coincide in codimension one.

            Thus $\Vc$ defines a regular foliation on the open subset where $\Nc$ is locally free. Its complement has codimension at least two, hence a general fiber $C$ of $b$ avoids its inverse image by $a$, since $a$ is smooth and $b$ has relative dimension one. By construction the differential of $f=a|_C$ factors through $f^*\Vc$. Hence the Bott connection on $\Nc$ along the foliation induces a flat connection on $f^*\Nc$ by \cite[Lemma~3.2]{DruelBott}. This contradicts
            \begin{equation*}
                \deg f^*\Nc=(m+4)-m=4.
            \end{equation*}

            It remains to distinguish between $\PP^{m+3}$ and $\Qsf^{m+4}$. By Lemma~\ref{lem:cohomology-roof}, $\Usf$, $\Ssf$ and $\Tsf$ have positive Euler characteristic. Applying Equation~\ref{eq:chern-pushforward} to $b$ and $a$ we get
            \begin{equation*}
                (2y-x)\cdot C_\Usf=1,\qquad
                \bigl((m+1)x-(m+2)y\bigr)\cdot C_\Usf=\binom{m+1}{2},
            \end{equation*}
            hence
            \begin{equation*}
                2y\cdot C_\Tsf=2y\cdot C_\Usf=m+3+\frac2m.
            \end{equation*}
            On the other hand, by the Euler sequence and the normal sequence of a quadric, the left hand side is $m+3$ for $\PP^{m+3}$, $m+5$ for an odd-dimensional quadric and $m+4$ for an even-dimensional quadric. The only possibility is $m=2$ and $\Tsf\simeq\Qsf^6$. In particular, every fiber of $b$ maps isomorphically to a line in $\Qsf^6$. Thus the morphism $\Dc\longrightarrow T_\Tsf$ is injective on every fiber, concluding the proof.
        \end{proof}

        \begin{proposition}\label{th:mixed-degree-homogeneity}
            If $\iota_-<\iota_+$, the two projective bundle structures are mutually uniform.
        \end{proposition}
        \begin{proof}
            By Lemma~\ref{lem:fibers-of-lifts}, the projection of a line in a fiber of either contraction admits a unique lift. Thus $j=0$ in Equation~\ref{eq:splitting-lifts} for both choices of the sign. In particular $k_-\geq m$, hence $k_-=m$ by Lemma~\ref{lem:degree-bound}. Since $mk_+<(m+1)^2$, we have $k_+\in\{m+1,m+2\}$. Moreover $\mu$ divides both $2m+1$ and $r+k_+$, hence $\mu=1$.

            It follows that on every line $\ell_+$ in a fiber of $p_+$ we have
            \begin{equation*}
                p_-^*\Ec_-|_{\ell_+}\simeq\Oc(1)\oplus\Oc(2)^{\oplus m},\qquad
                T_{p_-}|_{\ell_+}\simeq\Oc(-1)^{\oplus m},
            \end{equation*}
            where the second isomorphism follows from the relative Euler sequence of $p_-$. If $k_+=m+1$, the $m$ positive integers $e_i$ in Equation~\ref{eq:splitting-lifts} for the opposite projection sum to $m+1$. Thus the splitting type is $(1,2,\ldots,2,3)$ and we are done.

            Suppose now that $k_+=m+2$. Since $T_{p_-}\otimes\Lc$ is trivial on every line in a fiber of $p_+$, it is trivial on every such fiber by \cite[Lemma~2.4]{Kanemitsu}. Hence it descends to a vector bundle $\Ac$ on $\Zsf_+$. Let us consider the variety of pointed lines in the fibers of $p_-$. We have
            \begin{equation*}
                \mathfrak L_-\coloneqq\PP_\Fsf(T_{p_-})\simeq
                \Fsf\times_{\Zsf_+}\PP_{\Zsf_+}(\Ac).
            \end{equation*}
            Forgetting the marking gives a $\PP^1$-bundle, while the projection to $\PP_{\Zsf_+}(\Ac)$ is a $\PP^m$-bundle. By \cite[Corollary~2.5 and its proof]{Kanemitsu}, the two rays span a face with smooth contraction. Restricting to any fiber $\Usf$ of the latter we obtain the two projective bundles of Diagram~\ref{eq:auxiliary-bundles}, where $b$ forgets the marking and $a$ is induced by the projection to $\PP_{\Zsf_+}(\Ac)$. Moreover $\rho(\Usf)=2$. Denote by $x,y$ the pullbacks of $H_-,H_+$ to $\Usf$. Their degrees on a fiber of $b$ and a line in a fiber of $a$ are $(0,1)$ and $(1,0)$, respectively. Hence $x,y$ are the pullbacks of the ample generators of $\Ssf,\Tsf$.

            The tangent line to the pointed line is the tautological subbundle of the pullback of $T_{p_-}$. Since $T_{p_-}=p_+^*\Ac\otimes\Lc^\vee$, it follows that $T_b$ restricts to $\Oc(-1)$ on every fiber of $a$. Moreover $T_a$ is the pullback of $T_{p_+}$ by base change. Thus
            \begin{equation*}
                c_1(T_b)=2y-x,\qquad c_1(T_a)=rx-(m+2)y,
            \end{equation*}
            and Lemma~\ref{lem:unequal-auxiliary-base} gives $m=2$ and $\Tsf\simeq\Qsf^6$.

            It remains to determine the splitting of $T_a$ on a fiber of $b$, which we identify with its image $\ell\subset\Qsf^6$. In the notation of Lemma~\ref{lem:unequal-auxiliary-base}, we have $\Usf=\PP_\Tsf(\Dc)$ for a rank three subbundle $\Dc\subset T_{\Qsf^6}$ with $c_1(\Dc)=2y$, and $T_b=\Oc_a(-1)$.

            Write $\Qsf^6\subset\PP(V)$ for the quadric of isotropic lines in a quadratic space of dimension eight, and let $\Lc_0=\Oc_{\Qsf^6}(-1)$. Under the identification $T_{\Qsf^6}(-1)=\Lc_0^\perp/\Lc_0$, the subbundle $\Dc(-1)$ is isotropic, since all its directions are tangent to lines on the quadric. Its inverse image $\Wc\subset\Lc_0^\perp$ is therefore maximal isotropic, of first Chern class $-2y$. If $\ell=\PP(B)$, tangency gives $B\otimes\Oc_\ell\subset\Wc|_\ell$ and
            \begin{equation*}
                \Wc|_\ell/(B\otimes\Oc_\ell)\simeq(\Dc|_\ell/T_\ell)(-1).
            \end{equation*}
            The left hand side is a maximal isotropic subbundle of the trivial bundle with fiber the quadratic four-space $B^\perp/B$. Thus it is the pullback of the tautological bundle on one of the two rulings of a quadric surface. This bundle is $\Oc_{\PP^1}(-1)^{\oplus2}$ by the Segre embedding, and the pullback has degree $-2$, so the map to the ruling has degree one. By the relative Euler sequence of $a$ we obtain
            \begin{equation*}
                T_a|_{b^{-1}(s)}\simeq(\Dc|_\ell/T_\ell)\otimes\Omega^1_\ell
                \simeq\Oc_\ell(-2)^{\oplus2}.
            \end{equation*}
            Since every $\ell_-$ occurs as a fiber of $b$ in one of the varieties $\Usf$, the relative Euler sequence gives $p_+^*\Ec_+|_{\ell_-}\simeq\Oc(1)\oplus\Oc(3)^{\oplus2}$. This proves mutual uniformity also in this case.
        \end{proof}

    \subsection{Classification of roofs}
        We are now ready to complete the classification.
        \begin{theorem}\label{thm:roof-classification}
            Every roof is isomorphic to one of the varieties in Table~\ref{tab:roofs}. The unique nonhomogeneous roof is $\PP_{\Qsf^5}(\Gc^\vee)$ of type $G_2^\dagger$, where $\Gc$ is an Ottaviani bundle. In particular, both bases of every roof are rational homogeneous.
        \end{theorem}
        \begin{proof}
            By \cite[Theorem~5.12]{Kanemitsu} we may assume $r\geq3$ and $\dim\Zsf_\pm\geq r+3$. If the indices are distinct, the two projective bundle structures are mutually uniform by Proposition~\ref{th:mixed-degree-homogeneity}. If they coincide, this follows from Lemma~\ref{lem:large-lifts} and Proposition~\ref{prop:jumping-lines}, since $k_-=k_+\leq m$ by Lemma~\ref{lem:degree-bound}. Hence $\Fsf$ is rational homogeneous by \cite[Theorem~3.2]{ORS}.

            The homogeneous roofs are precisely the first seven entries of Table~\ref{tab:roofs} by \cite[\S5.1]{Kanemitsu}. The unique non-homogeneous roof ($G_2^\dagger$ in Kanemitsu's list) has both bases isomorphic to $\Qsf^5$ by \cite[Example~5.11]{Kanemitsu}.
        \end{proof}

\section{Simple K-equivalences}\label{sec:simple-k-equivalences}
    
    \subsection{Kanemitsu's structure theorem}\label{subsec:kanemitsus-structure-theorem}
        Let us recall some general facts about simple $K$-equivalences and their exceptional divisors.
		\begin{definition}[{\cite{Li}}]\label{def:simple-K}
			A birational map $\Vsf_-\dashrightarrow \Vsf_+$ between smooth projective varieties is a \emph{simple $K$-equivalence} if it does not extend to an isomorphism and has a common resolution
			\begin{equation*}
				\begin{tikzcd}[column sep=large]
					&\widetilde{\Vsf}\arrow[dl,"g_-"']\arrow[dr,"g_+"]&\\
					\Vsf_-\arrow[rr,dashed]&&\Vsf_+
				\end{tikzcd}
			\end{equation*}
			in which $g_\pm$ are blowups along smooth irreducible centers $\Ssf_\pm$ and $g_-^*K_{\Vsf_-}=g_+^*K_{\Vsf_+}$.
		\end{definition}
		This condition is enough to ensure that the exceptional divisors coincide and the two centers have the same codimension $r$ (see \cite[Lemma~2.1]{Li}). We denote the common exceptional divisor by $i:\Rsf\hookrightarrow\widetilde{\Vsf}$, and introduce the line bundle
		\begin{equation}\label{eq:normalization}
			\Lc\coloneqq\Oc_{\widetilde{\Vsf}}(-\Rsf)|_{\Rsf}.
		\end{equation}
		The projections $p_\pm:\Rsf\to\Ssf_\pm$ are $\PP^{r-1}$-bundles with relative hyperplane line bundle $\Lc$. In particular, the two blowup descriptions immediately give:
		\begin{equation*}
			\Rsf=\PP_{\Ssf_\pm}(\Nc_{\Ssf_\pm/\Vsf_\pm}),\qquad
			p_{\pm*}\Lc=\Nc_{\Ssf_\pm/\Vsf_\pm}^\vee.
		\end{equation*}
        
		\begin{theorem}[{Structure theorem \cite[Theorem~0.2]{Kanemitsu}}]\label{thm:kanemitsu}
			For a simple $K$-equivalence there exist a smooth projective variety $\Bsf$ and smooth extremal contractions $r_\pm:\Ssf_\pm\to \Bsf$ such that
			\begin{equation*}
				\pi\coloneqq r_-\circ p_-=r_+\circ p_+:\Rsf\longrightarrow \Bsf
			\end{equation*}
			is smooth and projective. For every $b\in \Bsf$, the fiber $\Rsf_b\coloneqq \pi^{-1}(b)$, with its induced projections $p_{\pm,b}$ and line bundle $\Lc_b$, is a roof of rank $r$. More precisely, the pairs
			\begin{equation*}
				\bigl(\Ssf_{\pm,b},\Nc_{\Ssf_\pm/\Vsf_\pm}^\vee|_{\Ssf_{\pm,b}}\bigr)
			\end{equation*}
			are simple Mukai pairs and $\Lc_b$ is the relative hyperplane line bundle of both projectivizations.
		\end{theorem}
		The content of Theorem \ref{thm:kanemitsu} can be summarized by the following diagram:
		\begin{equation}\label{eq:diagram-kanemitsu}
			\begin{tikzcd}[column sep=large,row sep=large]
				&&\Rsf \arrow[ddll,"p_-"'] \arrow[d,hook,"i"] \arrow[ddrr,"p_+"] &&\\
				&&\widetilde{\Vsf} \arrow[dl,"g_-"'] \arrow[dr,"g_+"] &&\\
				\Ssf_- \arrow[r,hook] \arrow[ddrr,"r_-"'] &
				\Vsf_- \arrow[rr,dashed] && \Vsf_+ &
				\Ssf_+ \arrow[l,hook'] \arrow[ddll,"r_+"] \\
				&&&& \\
				&&\Bsf&&
			\end{tikzcd}
		\end{equation}

    \subsection{The classification of simple $K$-equivalences by roof type}\label{subsec:classification-simple-K}

        In this section we will use Theorem~\ref{intro:roofs} to classify simple $K$-equivalences according to the type of the fibers of the exceptional divisor $\Rsf\longrightarrow\Bsf$. Let us first make the following observation.
        \begin{lemma}\label{lem:roof-rank-dimension}
            The rank and dimension of a roof determine its isomorphism class up to exchanging the two projections.
        \end{lemma}
        \begin{proof}
            Let $r$ be the rank and set $n=\dim\Zsf_\pm=\dim\Fsf-r+1$. By Theorem~\ref{thm:roof-classification}, it suffices to distinguish the entries of Table~\ref{tab:roofs} at fixed $r$. For $r=2$ the four entries have $n=1,2,3,5$, and for $r=3$ the five entries have $n=2,3,5,6,20$. For $r\geq4$, the values of $n$ for the roofs of types $A_{r-1}\times A_{r-1}$, $A_r^M$, $D_r$, $A_{2r-2}^G$ and $C_{3r/2-1}$ satisfy
            \[
                r-1<r<\tfrac12r(r-1)<r(r-1)<\tfrac32r(r-1),
            \]
            where the last type occurs only for even $r$.

            Moreover, any isomorphism between two roofs identifies their extremal contractions up to exchanging the two projections. It also preserves the common hyperplane line bundle, since the latter is an $r$-th root of the anticanonical bundle and the Picard group of a smooth Fano variety is torsion-free.
        \end{proof}

        \begin{remark}
            Up to exchanging the two projections, in every dimension $d\geq2$ there are between one and three isomorphism classes of roofs. In dimension $2n$ we have the roof of type $A_n\times A_n$ and in dimension $2n-1$, for $n\geq2$, the roof of type $A_n^M$. Each of the series $D_r$, $A_{2r-2}^G$ and $C_{3r/2-1}$ contributes at most one further type. The last two series have disjoint sets of dimensions. Indeed, $d+1=r^2$ in type $A_{2r-2}^G$, whereas in type $C_{3r/2-1}$, writing $r=2k$, we have $d+1=k(6k-1)$. The factors are coprime and $6k-1\equiv2\bmod 3$, so their product cannot be a square. In the exceptional dimensions $6,7,22$, Table~\ref{tab:roofs} gives exactly two roofs apiece. The upper bound is attained in dimension $35$ by $A_{18}^M$, $A_{10}^G$ and $D_8$.
        \end{remark}

        Lemma~\ref{lem:roof-rank-dimension} also shows that any two fibers which are roofs in a smooth projective family over a smooth connected complex base are isomorphic as varieties. Indeed, on a roof $\Fsf$ of rank $r$ we have $c_1(\omega_\Fsf^\vee)=r c_1(\Lc)$, and $\Lc$ has degree one on a line in a fiber of either ruling. Hence $r$ is the divisibility of $c_1(\omega_\Fsf^\vee)$ in $H^2(\Fsf,\ZZ)$. The relative anticanonical class gives a section of the integral cohomology local system, so this divisibility is constant under parallel transport.

        \begin{definition}\label{def:family-of-roofs}
            A \emph{family of roofs} of rank $r$ over a smooth complex variety $\Bsf$ consists of two $\PP^{r-1}$-bundles $p_\pm:\Rsf\to\Ssf_\pm$, two smooth projective morphisms $r_\pm:\Ssf_\pm\to\Bsf$ with $\pi\coloneqq r_-\circ p_-=r_+\circ p_+$, and a line bundle $\Lc$ on $\Rsf$, such that $(\Rsf_b,p_{-,b},p_{+,b},\Lc_b)$ is a roof for every $b\in\Bsf$.
        \end{definition}

        We will call a family of roofs \emph{trivial} if the diagram of its two projective bundle structures is trivial over $\Bsf$, allowing the common relative hyperplane line bundle to be twisted by the pullback of a line bundle on $\Bsf$.

        \begin{proposition}\label{prop:etale-trivial}
            Let $\pi:\Rsf\to\Bsf$ be a family of roofs over a connected base. Fix $b\in\Bsf(\CC)$ and write $\Fsf=\Rsf_b,\ \Zsf_\pm=\Ssf_{\pm,b},\ \bar p_\pm=p_{\pm,b}$ and $\Lc_0=\Lc_b$. Then, \'etale locally on $\Bsf$, the family with its two projections and line bundle is isomorphic to the constant family with fiber $(\Fsf,\bar p_-,\bar p_+,\Lc_0)$.
        \end{proposition}
        \begin{proof}
            All fibers of $\pi$ have rank $r$ and the same dimension, since $\pi$ is smooth. By Lemma~\ref{lem:roof-rank-dimension} they are isomorphic as varieties. Since $\Bsf$ is reduced and $\Aut(\Fsf)$ is smooth over $\CC$, the algebraic Fischer--Grauert theorem \cite[Theorem~1.3]{PoczobutFischerGrauert} gives an \'etale local trivialization of $\Rsf$ over $\Bsf$.

            On a connected trivializing neighborhood $\Usf$, choose $u\in\Usf(\CC)$ and identify $\Rsf_\Usf$ with $\Rsf_u\times\Usf$ by an isomorphism which is the identity over $u$. Write $q_\pm=p_{\pm,u}\times\mathrm{id}_\Usf$ and choose relatively ample line bundles $\Hc_\pm$ on $\Ssf_\pm$ over $\Bsf$. On a line in a fiber of $q_\pm$, the degree of $p_\pm^*\Hc_\pm$ is constant and is zero over $u$. Thus $p_\pm$ contracts every fiber of $q_\pm$. Both are projective bundles of the same relative dimension, so their fibers coincide and the rigidity lemma identifies their targets \cite[Lemma~1.15]{DebarreHigherDimensional}.

            On each fiber, $\Lc$ and the pullback of $\Lc_u$ are $r$-th roots of the anticanonical bundle. Since $\Pic(\Rsf_u)$ is torsion-free, their quotient $\Nc$ is trivial on each fiber. By cohomology and base change, $\pi_*\Nc$ is a line bundle on $\Usf$ and the evaluation $\pi^*\pi_*\Nc\to\Nc$ is an isomorphism. Trivializing $\pi_*\Nc$ gives the trivial family with its common hyperplane bundle. The isomorphism class of the fiber with its ordered projections and line bundle is therefore locally constant and, by connectedness of $\Bsf$, agrees everywhere with that over $b$.
        \end{proof}

        \begin{theorem}\label{thm:simple-K-classification}
            Let $\Vsf_-\dashrightarrow\Vsf_+$ be a simple $K$-equivalence. Its exceptional divisor, with its two projections and the line bundle $\Lc$ of~\eqref{eq:normalization}, is an \'etale locally trivial family of roofs over a smooth projective base $\Bsf$. Its fiber type in Table~\ref{tab:roofs} is determined by the codimension $r$ of the centers and $n=\dim\Ssf_\pm-\dim\Bsf$. Every type in the table occurs.
        \end{theorem}
        \begin{proof}
            Theorem~\ref{thm:kanemitsu} gives a family of roofs of rank $r$ with fibers of dimension $n+r-1$. The base is connected as it is the image of the irreducible center $\Ssf_-$. The first two assertions follow from Proposition~\ref{prop:etale-trivial} and Lemma~\ref{lem:roof-rank-dimension}. Conversely, for any roof $\Fsf$ in the table, apply \cite[Propositions~4.3 and~4.4]{Kanemitsu} to the simple Mukai pair $(\Zsf_-,\bar p_{-*}\Lc_0)$ over a point. The resulting simple $K$-equivalence has exceptional divisor $\Fsf$.
        \end{proof}

\section{Chow motives}\label{sec:chow-motives}

    We work with rational coefficients. We write $h(\Ysf)$ for the Chow motive of a smooth projective variety and $h_\Bsf(\Ysf)$ for the relative Chow motive of a smooth projective morphism $\Ysf\to\Bsf$ over a smooth base. We use the cohomological convention with $h(\PP^1)=\mathbf 1\oplus\mathbf 1(1)$, so that
    \[
        \Hom(h(\Ysf)(a),h(\Zsf)(b))=\CH^{\dim\Ysf+a-b}(\Ysf\times\Zsf).
    \]
    We write $\mathbf 1_\Bsf=h_\Bsf(\Bsf)$ and set $h(\varnothing)=0$.

    \subsection{The motives of the two ruling bases}

        Let $\pi:\Rsf\to\Bsf$ be a family of roofs of rank $r$ over a smooth connected quasi-projective base, as in Definition~\ref{def:family-of-roofs}. We denote a fiber and its ruling bases by $\Fsf$ and $\Zsf_\pm$, respectively.

        \begin{proposition}\label{prop:relative-Tate-roofs}
            The two ruling bases have isomorphic relative Chow motives. More precisely,
            \begin{equation}\label{eq:relative-Tate-roofs}
                h_\Bsf(\Ssf_-)\simeq\bigoplus_{j=0}^{\dim\Zsf_-}\mathbf 1_\Bsf(j)^{\oplus m_j}
                \simeq h_\Bsf(\Ssf_+),\qquad m_j=\dim_{\mathbb Q}\CH^j(\Zsf_-).
            \end{equation}
        \end{proposition}
        \begin{proof}
            By Theorem~\ref{thm:roof-classification} both $\Zsf_\pm$ are rational homogeneous, including the two quadrics $\Qsf^5$ in type $G_2^\dagger$. Their Schubert cells give decompositions of their motives into Tate motives. By Proposition~\ref{prop:etale-trivial} the same holds on every geometric fiber of $r_\pm$. The theorem of Cavicchi--D\'eglise--Nagel \cite[Theorem~2.5.8]{CavicchiDegliseNagel} then decomposes $h_\Bsf(\Ssf_\pm)$ into Tate twists of Artin motives. The sum of the Artin representations in Tate degree $j$, after extension of scalars to $\mathbb Q_\ell$, is $R^{2j}(r_\pm)_*\mathbb Q_\ell(j)$.

            The transition maps of Proposition~\ref{prop:etale-trivial} preserve each ruling. For the roof of type $A_n\times A_n$ they act on the two factors by projective linear transformations. For a homogeneous roof of simple type, Demazure's description of the automorphisms of a flag variety \cite[Proposition~1 and Theorem~1]{dem77} identifies the group of components preserving both rulings with the diagram automorphisms fixing the two marked nodes individually. This group is trivial in Table~\ref{tab:roofs}. In type $A$, as in type $D_r$ for $r\geq5$, the diagram involution exchanges the marked nodes. In type $D_4$ fixing two outer nodes fixes all three. The diagrams of types $C$, $F_4$ and $G_2$ have no nontrivial automorphisms. Thus the transition maps act through a connected group and induce the identity on cohomology. In type $G_2^\dagger$ the powers of the hyperplane class span the rational cohomology of each $\Qsf^5$ and are preserved by every automorphism. By comparison with Betti cohomology, the above local systems are constant in all cases, so the Artin representations are trivial.

            It remains to compare the multiplicities. Let $P_\Ysf(t)=\sum_j\dim_{\mathbb Q}\CH^j(\Ysf)t^j$ for $\Ysf=\Zsf_\pm,\Fsf$. The two projective bundle formulas give
            \[
                P_{\Zsf_-}(t)(1+t+\cdots+t^{r-1})=P_\Fsf(t)
                =P_{\Zsf_+}(t)(1+t+\cdots+t^{r-1}).
            \]
            Hence $P_{\Zsf_-}=P_{\Zsf_+}$ and the two decompositions agree.
        \end{proof}

    \subsection{Sections of a family of roofs}

        We will use the following cancellation in both applications of Proposition~\ref{prop:relative-Tate-roofs}.

        \begin{lemma}\label{lem:chow-cancellation}
            Let $P$ be an object of an additive category with $\End(P)$ a division ring. Given an isomorphism $A\oplus P\simeq A'\oplus P$ with component $a:A\to A'$, there is an isomorphism $A\simeq A'$ which differs from $a$ by a morphism factoring through $P$.
        \end{lemma}
        \begin{proof}
            Write the isomorphism as $\left(\begin{smallmatrix}a&b\\c&d\end{smallmatrix}\right)$. If $d$ is invertible, row and column operations give the isomorphism $a-bd^{-1}c$. If $d=0$, the lower left entry $u$ of the inverse satisfies $ub=\mathrm{id}_P$. Adding $u$ times the first row to the second leaves $a$ unchanged and makes the lower right entry invertible.
        \end{proof}

        Suppose $\Bsf$ is projective. For smooth projective varieties $\Ysf,\Zsf$ mapping to $\Bsf$, consider the ordinary Chow correspondences represented by cycles on $\Ysf\times_\Bsf\Zsf$. They form an additive category after allowing sums and twists. Indeed, refined intersection along the diagonal of the middle variety and proper pushforward preserve these supports \cite[\S16.1]{FultonIntersection}. In this category $\End(h(\Bsf)(j))=\mathbb Q\cdot[\Delta_\Bsf]$, since the only cycles of dimension $\dim\Bsf$ on the diagonal are multiples of its fundamental class. For varieties smooth and projective over $\Bsf$, pushforward from the fiber product to the ordinary product defines a functor to this category \cite[Lemma~6.3]{NicaiseRelative}. In particular, \eqref{eq:relative-Tate-roofs} decomposes both $h(\Ssf_\pm)$ into the same twists of $h(\Bsf)$ with these supports.

        \begin{theorem}\label{thm:chow-roof-sections}
            Let $s\in H^0(\Rsf,\Lc)$ have a smooth zero locus $\Msf$ of codimension one, and set $\Xsf_\pm=\operatorname{Z}(p_{\pm*}s)$. If $\Bsf$ is projective, there is an isomorphism $h(\Xsf_-)\simeq h(\Xsf_+)$ represented in both directions by correspondences supported on the fiber products over $\Bsf$. Over any open $\Usf\subset\Bsf$ on which $\Msf$ and $\Xsf_\pm$ are smooth of the expected relative dimensions, one also has
            \[
                h_\Usf(\Xsf_{-,\Usf})\simeq h_\Usf(\Xsf_{+,\Usf}).
            \]
            The relative assertion holds for a smooth quasi-projective base.
        \end{theorem}
        \begin{proof}
            For either projection, write $s_i=p_{i*}s$, where $i\in\{-,+\}$. In a local trivialization of $p_{i*}\Lc$ the equation of $\Msf$ is $\sum_{\nu=1}^r y_\nu s_{i,\nu}=0$. At a zero $x$ of $s_i$, a nonzero covector $y$ annihilating $\mathrm d s_i(x)$ would give a singular point $(x,[y])$ of $\Msf$. Thus $\Xsf_i$ is empty or smooth of codimension $r$ in $\Ssf_i$. Jiang's Cayley formula \cite[Theorem~3.1 and Corollary~3.4]{JiangChow} gives
            \begin{equation}\label{eq:chow-cayley}
                h(\Msf)\simeq h(\Xsf_i)(r-1)\oplus\bigoplus_{a=0}^{r-2}h(\Ssf_i)(a).
            \end{equation}
            When $\Xsf_i$ is empty this is the projective bundle formula. The maps in both directions use pullback and pushforward along $\Msf\to\Ssf_i$ and $\Xsf_i\leftarrow p_i^{-1}(\Xsf_i)\hookrightarrow\Msf$, together with the hyperplane and Chern classes \cite[Equation~(3.4)]{JiangChow}. All these correspondences have support over $\Bsf$. Comparing the two decompositions in the category above, we cancel the common twists of $h(\Bsf)$ one at a time by Lemma~\ref{lem:chow-cancellation}. Removing the twist $(r-1)$ gives the asserted isomorphism with its supports.

            Over $\Usf$ the same maps give \eqref{eq:chow-cayley} in relative Chow motives. Indeed, after base change to any smooth projective $\Usf$-scheme, Jiang's formula gives the isomorphism on Chow groups, so the relative identity principle applies \cite[Proposition~6.9]{NicaiseRelative}. On each connected component of $\Usf$ we have $\End(\mathbf 1_\Usf(j))=\CH^0(\Usf)=\mathbb Q$. We may therefore cancel the Tate summands of \eqref{eq:relative-Tate-roofs} directly over $\Usf$.
        \end{proof}

        Taking $\Bsf$ to be the open subset of $H^0(\Fsf,\Lc_0)$ parametrizing sections with smooth zero locus of codimension one gives the relative isomorphism for the universal pair of zero loci. For a single roof, the threefold cases of types $\AG$ and $G_2$ were proved by Laterveer \cite[Theorem~4.1]{LaterveerGrassmannChow}, \cite[Theorem~3.1]{LaterveerGtwoChow}. The K3 cases $D_4$ and $G_2^\dagger$ also follow from \cite[Corollary~3.3]{KapustkaRampazzoRoofs} and \cite[Theorem~0.1]{HuybrechtsKthreeChow}.

        \begin{remark}
            Applying Theorem~\ref{thm:chow-roof-sections} with $\Bsf$ a point, we see that the two Calabi--Yau varieties in each of the pairs constructed in \cite[Theorems~1.2 and~1.3]{Noden} have isomorphic rational Chow motives, although their classes in $K_0(\operatorname{Var}_{\CC})$ are distinct.
        \end{remark}

    \subsection{Simple $K$-equivalences}

        \begin{theorem}\label{thm:chow-simple-K}
            Let $\Vsf_-\dashrightarrow\Vsf_+$ be a simple $K$-equivalence and let $\Gamma$ be the closure of its graph. Write $n=\dim\Ssf_\pm-\dim\Bsf$ and let $\iota:\Ssf_-\times_\Bsf\Ssf_+\hookrightarrow\Vsf_-\times\Vsf_+$ be the inclusion. There is an isomorphism $h(\Vsf_-)\simeq h(\Vsf_+)$ represented by
            \begin{equation}\label{eq:chow-flop-graph}
                [\Gamma]+\iota_*\delta,\qquad \delta\in\CH^{n-r}(\Ssf_-\times_\Bsf\Ssf_+).
            \end{equation}
        \end{theorem}
        \begin{proof}
            Let $\Usf$ be the common complement of the centers in $\Vsf_\pm$ and of $\Rsf$ in $\widetilde{\Vsf}$. For each of these three varieties $\Asf$ write $\Dsf_\Asf=\Asf\setminus\Usf$. Between $\Asf$ and $\Asf'$ we take correspondences supported on the closure of the diagonal of $\Usf$ together with $\Dsf_\Asf\times_\Bsf\Dsf_{\Asf'}$. Between $\Asf$ and any $\Csf\in\{\Bsf,\Ssf_-,\Ssf_+,\Rsf\}$ we use $\Dsf_\Asf\times_\Bsf\Csf$ or its transpose. Between two such $\Csf$ we use their fiber product over $\Bsf$. Refined composition preserves these supports, since each pair identifies either the same point of $\Usf$ or two points with the same image in $\Bsf$. As above, the endomorphisms of each $h(\Bsf)(j)$ with these supports are scalars.

            With $g_\pm$ and $i:\Rsf\hookrightarrow\widetilde{\Vsf}$ as in \eqref{eq:diagram-kanemitsu}, the blowup formula \cite[Lemma~5.2 and Theorem~5.3]{VialCyclesFibrations} gives
            \[
                h(\Vsf_\pm)\oplus\bigoplus_{a=1}^{r-1}h(\Ssf_\pm)(a)
                \xrightarrow{\ \sim\ }h(\widetilde{\Vsf}).
            \]
            The ambient inclusion and projection are $g_\pm^*$ and $g_{\pm*}$. The exceptional inclusions are $i_*(c_1(\Lc)^{a-1}p_\pm^*(-))$, and the inverse uses $i^*$, pushforward along $p_\pm$ and the projective bundle formula. Thus the two isomorphisms and their inverses have the indicated supports. Composing them gives the component $g_{+*}g_-^*$ from $h(\Vsf_-)$ to $h(\Vsf_+)$, represented by $(g_-,g_+)_*[\widetilde{\Vsf}]=[\Gamma]$.

            By Theorem~\ref{thm:simple-K-classification} and Proposition~\ref{prop:relative-Tate-roofs}, the exceptional summands on the two sides decompose into the same twists of $h(\Bsf)$. At each cancellation Lemma~\ref{lem:chow-cancellation} changes the ambient component by a correspondence factoring through one such twist. Its support lies in $\Ssf_-\times_\Bsf\Ssf_+$. This product has dimension $\dim\Bsf+2n$, while $\dim\Vsf_\pm=\dim\Bsf+n+r$. The correction therefore has codimension $n-r$ on the product of the centers, as claimed.
        \end{proof}

        For a standard flop $n=r-1$, hence the graph itself gives the isomorphism. For a Mukai flop $n=r$, the correction is a multiple of $[\Ssf_-\times_\Bsf\Ssf_+]$. In particular, we recover the existence of the rational motivic isomorphisms of \cite[Theorems~2.1 and~6.3]{LeeLinWangChow}. Note that Fu, Hoskins and Pepin Lehalleur prove the corresponding statements with integral coefficients in \cite[Theorems~3.2 and~3.4]{FuHoskinsPepinLehalleur}. For a Mukai flop, their correspondence is $[\Gamma]+[\Ssf_-\times_\Bsf\Ssf_+]$. See also \cite[Theorem~3.4]{LiuSemismallChow16} for semismall flops and \cite{FuWangStratifiedChow} for stratified Mukai flops.

        For example, let $\Ssf_-\to\Bsf$ be a Brauer--Severi scheme of relative dimension $n\geq2$ over a smooth projective base $\Bsf$ and $\Ssf_+$ its dual. In the projective Mukai model of \cite[Proposition~4.4 and Example~5.9]{Kanemitsu}, the two varieties $\Vsf_\pm=\PP_{\Ssf_\pm}(\Oc\oplus\Omega^1_{\Ssf_\pm/\Bsf})$ also admit maps to $\Bsf$. Indeed, letting $\Rsf\subset\Ssf_-\times_\Bsf\Ssf_+$ be the relative incidence variety, we have
        \[
            \Rsf\simeq\PP_{\Ssf_\pm}(\Omega^1_{\Ssf_\pm/\Bsf}).
        \]
        Denoting by $\Lc$ the common relative hyperplane line bundle, the blowups of $\Vsf_\pm$ along the respective zero sections are both isomorphic to
        \[
            \PP_{\Rsf}(\Oc\oplus\Lc^\vee).
        \]
        Here \eqref{eq:relative-Tate-roofs} and the projective bundle formula give the relative motives explicitly,
        \[
            h_\Bsf(\Vsf_-)\simeq\bigoplus_{a,b=0}^{n}\mathbf 1_\Bsf(a+b)\simeq h_\Bsf(\Vsf_+).
        \]

\section{Derived categories}\label{sec:derived-cats}

    Write $\Db(\Ysf)$ for the bounded derived category of coherent sheaves on $\Ysf$. Let $\Rsf\to\Bsf$ be a family of roofs over a smooth projective base. As in Theorem~\ref{thm:chow-roof-sections}, let $s\in H^0(\Rsf,\Lc)$ be a section whose zero locus $\Msf=\operatorname{Z}(s)$ is smooth of codimension one in $\Rsf$, and set $\Xsf_\pm=\operatorname{Z}(p_{\pm*}s)$. Orlov's Cayley trick realizes $\Db(\Xsf_-)$ and $\Db(\Xsf_+)$ as components of $\Db(\Msf)$. Similarly, for a simple $K$-equivalence $\Vsf_-\dashrightarrow\Vsf_+$, Orlov's blowup formula realizes $\Db(\Vsf_-)$ and $\Db(\Vsf_+)$ as components of $\Db(\widetilde{\Vsf})$. In each case we compare the complements by mutations on the same roof. We use the \'etale local description of Proposition~\ref{prop:etale-trivial} to carry out the mutations over $\Bsf$.

    \subsection{Mutations on a roof}

        Fix a roof $(\Fsf,\bar p_-,\bar p_+,\Lc_0)$ of rank $r$. For each sign and each $1\leq k\leq r-1$, choose a full exceptional collection $(F_{\pm,k,a})_a$ of vector bundles on $\Zsf_\pm$. Write $\mathscr E_\pm$ for the ordered list of the objects $\bar p_\pm^*F_{\pm,k,a}\otimes\Lc_0^k$, taking the rows in increasing order of $k$. The collection in a row may be tensored by a line bundle on its ruling base.

        \begin{definition}\label{def:roof-mutations}
            We say that the two lists $\mathscr E_\pm$ are related by mutations on $\Fsf$ if they can be brought to lists generating the same full triangulated subcategory of $\Db(\Fsf)$, closed under direct summands, by the following operations.
            \begin{enumerate}[label=\textup{(\roman*)}]
                \item For two adjacent entries $(E,F)$ satisfying
                    \begin{equation}\label{eq:dagger}
                        \RHom_{\Fsf}(E,F\otimes\Lc_0^\vee)=0,
                    \end{equation}
                    replace the pair by $(\MutL_E F,E)$ or $(F,\MutR_F E)$, where, writing $H=\RHom_{\Fsf}(E,F)$, we set
                    \[
                        \MutL_E F=\operatorname{Cone}(H\otimes E\to F),\qquad
                        \MutR_F E=\operatorname{Cone}(E\to H^\vee\otimes F)[-1].
                    \]
                \item Move the first entry to the end with twist $\Lc_0^{r-1}$, or the last entry to the beginning with twist $\Lc_0^{1-r}$.
                \item Tensor the whole list by a power of $\Lc_0$.
            \end{enumerate}
        \end{definition}
        Shifts of individual entries do not affect the subcategories they generate.

        \begin{proposition}\label{prop:types}
            The following roofs admit collections related by mutations in the sense of Definition~\ref{def:roof-mutations}.
            \[
                A_{r-1}\times A_{r-1},\quad A_r^M,\quad C_2,\quad A_4^G,\quad
                D_4,\quad D_5,\quad G_2,\quad G_2^\dagger.
            \]
        \end{proposition}
        We give the collections and verify \eqref{eq:dagger} in Section~\ref{subsec:derived-calculations}. If $\Bsf$ is a point, the derived equivalences of the threefolds of types $\AG$ and $G_2$ were obtained in \cite{KapustkaRampazzo,KuznetsovG2}. For the relative constructions in types $D_4$ and $G_2^\dagger$, Xie considers families associated with principal $\operatorname{Spin}(8)$-bundles and $G_2$-bundles, respectively \cite[Theorems~1.3,~1.4 and \S5]{XieD4}. In type $D_5$, the families in \cite[\S2.5]{RampazzoXie} are associated with principal $\operatorname{Spin}(10)$-bundles. For the derived equivalence of the zero loci, the authors of \cite[Theorem~1.3(2)]{RampazzoXie} further assume that the section is general and that the restriction map on global sections to every fiber is surjective.

    \subsection{Exceptional collections over the base}\label{sec:twisted-blocks}

        Let $\Rsf\to\Bsf$ be a family of roofs over a smooth connected base. We first show that the objects in the chosen collections on $\Zsf_\pm$ determine twisted exceptional components on $\Ssf_\pm$.

        \begin{lemma}\label{lem:derived-invariance}
            The transition maps of the ordered roof diagram preserve the isomorphism class of every exceptional vector bundle on either ruling base.
        \end{lemma}
        \begin{proof}
            Let a connected algebraic group act on a smooth projective variety $\Zsf$, and let $F$ be an exceptional vector bundle on $\Zsf$. At the identity the higher Ext groups vanish and the Euler characteristic is one. By cohomology and base change the spaces $\Hom(F,g^*F)$ form a line bundle near the identity. After trivializing this line bundle, evaluation gives a map which is an isomorphism on the identity fiber. By properness of $\Zsf$, it remains an isomorphism over a neighborhood of the identity. The stabilizer of the isomorphism class of $F$ is therefore an open subgroup and hence the whole group.

            For a homogeneous roof the automorphisms preserving both rulings form a connected group by the diagram calculation in the proof of Proposition~\ref{prop:relative-Tate-roofs}. For $G_2^\dagger$ each ruling base is $\Qsf^5$, whose automorphism group $\operatorname{SO}(7)$ is connected. The assertion follows in both cases.
        \end{proof}

        For each bundle $F$ in the chosen collections on $\Zsf_i$, $i\in\{-,+\}$, consider the stack over $\Bsf$ whose objects over $T\to\Bsf$ are vector bundles on $\Ssf_i\times_\Bsf T$ restricting to $F$ on the geometric fibers in a local trivialization. This condition is independent of the trivialization by Lemma~\ref{lem:derived-invariance}. Objects exist \'etale locally by Proposition~\ref{prop:etale-trivial}. For two such bundles $E,E'$ over $T$, the derived direct image of $\RSheafHom(E,E')$ to $T$ is a line bundle in degree zero by cohomology and base change. Evaluation becomes an isomorphism from $E$ to $E'$ after trivializing this line bundle, and the automorphisms of $E$ are the scalars. Thus the stack is a $\mathbb G_m$-gerbe. Take the fiber product $\mathfrak B$ of these gerbes over $\Bsf$, one for each chosen bundle. It is banded by a split torus, and each tautological bundle on $\Ssf_i\times_\Bsf\mathfrak B$ has weight given by the projection onto its factor. The pullback of $\Lc$ has weight zero.

        For a smooth variety $\Ysf$ proper over $\Bsf$, write $q:\mathfrak Y=\Ysf\times_\Bsf\mathfrak B\to\mathfrak B$, and denote the category of weight $\chi$ by $\Db(\mathfrak Y)_\chi$. Pullback identifies $\Db(\Ysf)$ with the weight-zero category \cite[Theorem~5.4 and Propositions~5.6--5.7]{BerghSchnurerGerbes}. A perfect complex $E$ of weight $\chi$ defines a $\Bsf$-linear functor
        \begin{equation}\label{eq:twisted-block}
            \Psi_E:\Db(\mathfrak B)_{-\chi}\longrightarrow\Db(\Ysf),\qquad
            A\longmapsto E\otimes\Lder q^*A .
        \end{equation}
        Here $\Bsf$-linearity means compatibility with tensoring by pullbacks from $\Perf(\Bsf)$. For $T\in\Db(\Ysf)$ write $T'$ for its pullback to $\mathfrak Y$. The right and left adjoints of $\Psi_E$ are respectively
        \[
            T\longmapsto\Rder q_*\RSheafHom(E,T'),\qquad
            T\longmapsto\bigl(\Rder q_*\RSheafHom(T',E)\bigr)^\vee.
        \]
        Both formulas follow from the projection formula and duality for perfect complexes. The direct images are perfect, as can be checked on a smooth atlas of $\mathfrak B$.

        For the semiorthogonal decompositions associated with twisted relative exceptional collections, see \cite[Proposition~3.3 and Corollary~3.4]{KuznetsovFanoFamilies}. In the case of families of flag varieties associated with principal bundles, see also \cite[Theorems~2.3.6 and~2.3.7]{AnanyevskiySamokhin}. In our setting it is important to work with the chosen collections on both $\Zsf_-$ and $\Zsf_+$, in order to perform the same mutations as on the fiber.

        \begin{lemma}\label{lem:associated-mutation}
            Each chosen collection on $\Zsf_i$ gives a $\Bsf$-linear semiorthogonal decomposition of $\Db(\Ssf_i)$ whose components are the images of \eqref{eq:twisted-block} for its tautological bundles.
        \end{lemma}
        \begin{proof}
            Write $E_a\;(F_a=E_a|_b)$ for the tautological bundles in one collection. Over each complex point $b$ of $\mathfrak B$, exceptionality gives $\RHom(F_a,F_a)=\CC$, and semiorthogonality gives $\RHom(F_c,F_a)=0$ for $c>a$. By base change, $\Oc_{\mathfrak B}\to\Rder q_*\RSheafHom(E_a,E_a)$ is an isomorphism and $\Rder q_*\RSheafHom(E_c,E_a)=0$ for $c>a$. The adjoint formulas give full faithfulness, admissibility and semiorthogonality. If $T$ is right orthogonal to all the images, all the right adjoints vanish on $T$. On each geometric fiber this gives $\RHom(F_a,T_b)=0$ for every $a$. Fullness on the fiber and derived Nakayama imply $T=0$.
        \end{proof}

        On $\mathfrak R=\Rsf\times_\Bsf\mathfrak B$ form the two lists by pulling back the tautological bundles and tensoring by $\Lc^k$. For entries $E,F$ of weights $\chi,\psi$, put $H=\Rder q_*\RSheafHom(E,F)$. The relative cones are
        \begin{equation}\label{eq:relative-cones}
            \MutL_E F=\operatorname{Cone}(q^*H\otimes E\to F),\qquad
            \MutR_F E=\operatorname{Cone}(E\to q^*H^\vee\otimes F)[-1].
        \end{equation}
        Since $H$ has weight $\psi-\chi$, these cones have weights $\psi$ and $\chi$, respectively. Derived base change identifies them on each geometric fiber with the two cones of Definition~\ref{def:roof-mutations}.

    \subsection{Equivalences for sections and simple \texorpdfstring{$K$}{K}-equivalences}\label{sec:roof-family-equivalences}

        \begin{theorem}\label{thm:transport}
            Let $\Rsf\to\Bsf$ be a family of roofs over a smooth projective base. Suppose that the roof on each connected component admits collections related by mutations as in Definition~\ref{def:roof-mutations}. Let $s\in H^0(\Rsf,\Lc)$ have a smooth zero locus $\Msf$ of codimension one, and set $\Xsf_\pm=\operatorname{Z}(p_{\pm*}s)$. Then there is a $\Bsf$-linear equivalence $\Db(\Xsf_-)\simeq\Db(\Xsf_+)$.
        \end{theorem}

        \begin{theorem}\label{thm:flop}
            Let $\Vsf_-\dashrightarrow\Vsf_+$ be a simple $K$-equivalence whose roof admits collections related by mutations as in Definition~\ref{def:roof-mutations}. Then $\Db(\Vsf_-)\simeq\Db(\Vsf_+)$.
        \end{theorem}

        \begin{proof}[Proof of Theorems~\ref{thm:transport} and~\ref{thm:flop}]
            Work on a connected component of the base. In the first theorem write $j:\Msf\hookrightarrow\Rsf$ for the inclusion and set $\Theta=\Lder j^*$. In the second use the exceptional family of Theorem~\ref{thm:simple-K-classification} and set $\Theta=\Rder i_*$ for $i:\Rsf\hookrightarrow\widetilde{\Vsf}$. Write $\Wsf$ for $\Msf$ or $\widetilde{\Vsf}$, respectively. For a complex $E$ of pure weight on $\mathfrak R=\Rsf\times_{\Bsf}\mathfrak B$, write $\Bc_E=\im(\Theta\Psi_E)$.

            In both cases we first obtain decompositions
            \begin{equation}\label{eq:roof-transport-decompositions}
                \Db(\Wsf)=\br{\Ac_\pm,(\Bc_E)_{E\in\mathscr E_\pm}},
            \end{equation}
            where $\Ac_\pm$ is equivalent to the category on the corresponding side of the theorem. Indeed, in the divisor case each $\Xsf_\pm$ is empty or smooth of codimension $r$ by the Jacobian calculation in the proof of Theorem~\ref{thm:chow-roof-sections}. For $q_\pm=p_\pm|_{\Msf}$, Orlov's Cayley formula \cite[Proposition~2.10]{OrlovLG} gives the components
            \[
                \Phi_\pm\Db(\Xsf_\pm),\quad
                \Lder q_\pm^*\Db(\Ssf_\pm)\otimes\Lc^k|_{\Msf}\quad(1\le k\le r-1).
            \]
            Here $\Phi_\pm$ is pullback to $p_\pm^{-1}(\Xsf_\pm)$ followed by pushforward to $\Msf$. When $\Xsf_\pm$ is empty this is the projective bundle decomposition. All these functors are $\Bsf$-linear.

            For the blowup, Orlov's formula \cite[Theorem~4.3]{OrlovBlowup} gives the components $\Rder i_*(p_\pm^*\Db(\Ssf_\pm)\otimes\Lc^k)$ for $1-r\le k\le-1$, followed by $\Lder g_\pm^*\Db(\Vsf_\pm)$. The line bundle $\omega_{\Rsf}\otimes\Lc^r$ is trivial on each fiber, so equals $\pi^*\Dc$ for some $\Dc\in\Pic(\Bsf)$ by cohomology and base change. By adjunction,
            \[
                \omega_{\widetilde{\Vsf}}|_{\Rsf}=\omega_{\Rsf}\otimes\Lc
                 =\Lc^{1-r}\otimes\pi^*\Dc,\qquad
                \omega_{\Msf}=(\Lc^{1-r}\otimes\pi^*\Dc)|_{\Msf}
            \]
            in the respective constructions. Moving the exceptional components of the blowup to the right by the inverse Serre functor raises their powers to $0,\ldots,r-2$. The shift and the line from $\Bsf$ preserve each component. Tensoring the decomposition with $\Oc_{\widetilde{\Vsf}}(-\Rsf)$ gives the powers $1,\ldots,r-1$ and residual component $\Lder g_\pm^*\Db(\Vsf_\pm)\otimes\Oc_{\widetilde{\Vsf}}(-\Rsf)$. In each construction Lemma~\ref{lem:associated-mutation} now refines the center categories to give \eqref{eq:roof-transport-decompositions} with fully faithful block functors. Here $E\in\mathscr E_\pm$ denotes the lift of the entry to $\mathfrak R$ formed using the common line bundle $\Lc$.

            We check that each adjacent mutation in Definition~\ref{def:roof-mutations} is induced by the corresponding cone on the roof. Take an adjacent pair $E,F$, of weights $\chi,\psi$, and coefficients $A,C$ of weights $-\chi,-\psi$ on $\mathfrak B$. Put $P=\Psi_E(A)$ and $Q=\Psi_F(C)$. For $q:\mathfrak R\to\mathfrak B$, the geometric fibers of $\Rder q_*\RSheafHom(E,F\otimes\Lc^\vee)$ vanish by proper base change and \eqref{eq:dagger}, so this complex is zero. Hence $\RHom_{\Rsf}(P,Q\otimes\Lc^\vee)=0$ by the projection formula. The divisor sequence and the self-intersection triangle, respectively, give
            \[
                Q\otimes\Lc^\vee\longrightarrow Q\longrightarrow\Rder j_*\Lder j^*Q,
                \qquad
                Q\longrightarrow i^!\Rder i_*Q\longrightarrow Q\otimes\Lc^\vee[-1].
            \]
            By adjunction both identify the natural map
            $\RHom_{\Rsf}(P,Q)\to\RHom_{\Wsf}(\Theta P,\Theta Q)$ as an isomorphism. Writing $H=\Rder q_*\RSheafHom(E,F)$, this common Hom complex is
            \[
                \RHom_{\mathfrak B}(A,H\otimes C)
                \simeq \RHom_{\mathfrak B}(H^\vee\otimes A,C).
            \]
            Thus the right adjoint of $\Theta\Psi_E$ on $\Theta\Psi_F(C)$ gives $H\otimes C$, and the left adjoint of $\Theta\Psi_F$ on $\Theta\Psi_E(A)$ gives $H^\vee\otimes A$. The Hom isomorphism is induced by $\Theta$, so the evaluation and coevaluation are the images of the roof maps. Their cones are precisely the images of \eqref{eq:relative-cones}, with the indicated coefficients. The comparison applies at each step since the relative cones commute with base change and each mutated embedding remains fully faithful.

            To move the first block $\Bc$ of a list to its end, right mutate the residual component through $\Bc$ and move $\Bc$ from first to last in the full decomposition by the inverse Serre functor. By the canonical bundle formulas above, the resulting block is indexed by $E\otimes\Lc^{r-1}$ if $\Bc=\Bc_E$. The inverse operation uses $\Lc^{1-r}$ and left mutation of the residual component. An overall twist by $\Lc^t$ is induced by tensoring with $\Lc^t|_{\Msf}$ or $\Oc_{\widetilde{\Vsf}}(-t\Rsf)$. Each operation thus retains a first component equivalent to $\Ac_\pm$.

            It remains to compare these first components after the prescribed operations. For any $T\in\Db(\Wsf)$, right orthogonality to $\Bc_E$ is equivalent by adjunction to
            \[
                \Rder q_*\RSheafHom\bigl(E,(\Theta^R T)_{\mathfrak R}\bigr)=0,
                \qquad
                \Theta^R=\Rder j_*\ \text{or}\ i^!.
            \]
            Here the subscript denotes pullback to the gerbe. By proper base change and derived Nakayama this is equivalent, after trivializing the roof, to $\RHom_{\Fsf}(E_b,(\Theta^R T)_b)=0$ on every geometric fiber. The two final lists generate the same subcategory of $\Db(\Fsf)$ by hypothesis, so they give the same right orthogonal in $\Db(\Wsf)$. This identifies the two mutated residual components. For $\Wsf=\Msf$ the adjoints and mutations are $\Bsf$-linear by the projection formula. Composing with the residual embeddings yields the asserted equivalences.
        \end{proof}

        \begin{corollary}\label{cor:classified-simple-K}
            Write $n=\dim\Ssf_\pm-\dim\Bsf$. The conclusion of Theorem~\ref{thm:transport} holds whenever $n-r\leq7$ on each connected component of $\Bsf$. For a simple $K$-equivalence, $\Db(\Vsf_-)\simeq\Db(\Vsf_+)$ if $n-r\leq7$ or if $\dim\Vsf_\pm-\dim\Bsf\leq15$. In particular, every simple $K$-equivalence in dimension at most $15$ has derived-equivalent endpoints.
        \end{corollary}
        \begin{proof}
            In Table~\ref{tab:roofs} the types of Proposition~\ref{prop:types} are precisely those with $n-r\leq7$. Indeed, among the remaining $A_{2r-2}^G$, $C_{3r/2-1}$ and $D_r$ roofs the first ranks are $4,4,6$, with $n-r=8,14,9$, respectively, and these values increase with $r$. For $F_4$ we have $n-r=17$. The least roof dimension among these remaining types is $15$, attained by $A_6^G$. Since $\dim\Vsf_\pm-\dim\Bsf=\dim\Fsf+1$, the assertions follow from Theorems~\ref{thm:transport} and~\ref{thm:flop}.
        \end{proof}

        In the Brauer--Severi Mukai model of Section~\ref{sec:chow-motives}, let $\alpha$ be the Brauer class of $\Ssf_-$. With the convention of \cite[Theorem~4.1]{Bernardara}, the Beilinson collections give the components $\Db(\Bsf,\alpha^{-k})$ on $\Ssf_-$ and $\Db(\Bsf,\alpha^k)$ on its dual $\Ssf_+$, for $0\le k\le n$. Here the blowups are morphisms over $\Bsf$, so the same mutations give a $\Bsf$-linear equivalence of the two projective models.

    \subsection{The mutation calculations}\label{subsec:derived-calculations}

        Throughout the calculations, $\Oc(a,b)$ denotes the tensor product of the pullbacks of the two ample generators to the model roof $\Fsf$, in the order specified in each case. Thus $\Lc_0=\Oc(1,1)$. We suppress shifts in lists of generators. In a row $p^*\Db(\Zsf)\otimes\Lc_0^k$, a twist pulled back from $\Zsf$ can be absorbed into the chosen full collection on $\Zsf$. This identifies the row with the one twisted only by the hyperplane class of the opposite base. For flops computed on the total space of $\Lc_0^\vee$, we use the following formula for orthogonal interchanges. If $i:\Fsf\hookrightarrow P=\Tot_{\Fsf}(\Lc_0^\vee)$ is the zero section, its Koszul resolution gives
        \begin{equation*}
            \RHom_P(i_*A,i_*B)\simeq
            \RHom_{\Fsf}(A,B)\oplus\RHom_{\Fsf}(A,B\otimes\Lc_0^\vee)[-1].
        \end{equation*}
        An orthogonal interchange of $i_*A$ and $i_*B$ on $P$ therefore gives an orthogonal interchange on $\Fsf$ satisfying \eqref{eq:dagger}.

        \subsubsection{Types \texorpdfstring{$A_n\times A_n$ and $A_n^M$}{An x An and AnM}}\label{app:line}
        Let $\Fsf=\PP^n\times\PP^n$ or $\Fsf=\Fl(1,n;n+1)$, and set $w=r-1$, so that $w=n$ or $n-1$, respectively. Use the Beilinson collections $\br{\Oc,\ldots,\Oc(n)}$ and $\br{\Oc(-n),\ldots,\Oc}$ on the two bases \cite{Beilinson}. The following form of Morimura's rearrangement works for both roofs \cite[\S\S4--5]{Morimura}. After an overall twist, the first list consists of the line bundles $\Oc(b+d,b)$ with $0\le b<w$ and $0\le d\le n$, ordered first by $b$ and then by $d$.

        Sort the bidegrees lexicographically. While the least first coordinate is less than $n$, move the initial group with that first coordinate to the end, adding $(w,w)$ to its bidegrees by rotation, and sort again. At an adjacent swap the difference of the bidegrees, second minus first, is $(-u,v)$ with $u,v\ge1$. In the initial sort this follows from the row order. In a later sort any inversion involves an unrotated object followed by a newly rotated one. Earlier rotated groups have smaller first coordinate, and newly rotated objects have second coordinate at least $w$. The difference of the two coordinates of each object stays in $[0,n]$, hence $u+v\le n$.

        The forward and reverse Hom bundles are $\Oc(-u,v)$ and $\Oc(u,-v)$. Each has acyclic restriction to the fibers of one projection. For \eqref{eq:dagger} we need $\Oc(-u-1,v-1)$. Its degree on a fiber of the second projection is $-u-1$. This again gives vanishing, except possibly in type $A_n^M$ for $u=n-1$, when $v=1$ and $\Oc(-n,0)$ is pulled back from an acyclic bundle on $\PP^n$. To identify the endpoint, fix $d=a-b$. The initial first coordinates $a$ run through all residues modulo $w$. Rotation preserves these residues and sends each $a<n$ to $a+w$, so the final coordinates are precisely $n\le a<n+w$. For each such $a$, the second coordinates run from $a-n$ to $a$. Twisting by $\Oc(-n,-n)$ gives the list for the other projection.

        \subsubsection{Type \texorpdfstring{$C_2$}{C2}}\label{app:C2}
        On $\Fsf=\mathsf{IFl}(1,2;4)$ take $\Oc(1,0)$ from $\PP^3$ and $\Oc(0,1)$ from $\Qsf^3$. Let $\Uc$ be the tautological rank-two bundle from the quadric. A common twist normalizes the rank-two roof lists to the untwisted collections of the bases. Starting with
        \[
          (\Oc(-2,0),\Oc(-1,0),\Oc,\Oc(1,0)),
        \]
        rotate the first entry to the end. The last pair is now $(\Oc(1,0),\Oc(-1,1))$. Its one-dimensional extension space and the tautological sequence
        \[
          0\longrightarrow\Oc(-1,1)\longrightarrow\Uc^\vee
            \longrightarrow\Oc(1,0)\longrightarrow0
        \]
        identify the right mutation with $\Uc^\vee$ \cite[\S2, Equation~(2.2) and Lemma~2.1]{Morimura}. Interchange $\Oc$ and $\Oc(-1,1)$, which have zero Hom in both directions by relative degree $-1$ along the two rulings. For the mutation and the interchange, the bundles in \eqref{eq:dagger} are $\Oc(-3,0)$ and $\Oc(-2,0)$, respectively. Both are acyclic by projection to $\PP^3$. Rotating the first two entries to the end gives the quadric collection $(\Oc,\Uc^\vee,\Oc(0,1),\Oc(0,2))$.

        \subsubsection{Type \texorpdfstring{$G_2$}{G2}}\label{app:G2}
        Use $\Oc(1,0)=\Oc(h)$ from $\Qsf^5$ and $\Oc(0,1)=\Oc(H)$ from $\mathsf{G_2/P_2}$ in the notation of \cite{KuznetsovG2}. Let $\Uc$ be the tautological bundle from the second base and $\Sc$ the spinor bundle from the first, normalized by $\det\Sc=\Oc(-2,0)$. Kuznetsov's sequence starts with the collection
        \[
          (\Oc(0,-1),\Uc,\Oc,\Uc^\vee,\Oc(0,1),\Uc^\vee(0,1))
        \]
        and gives the quadric collection by the rotations and adjacent operations of \cite[Theorem~5, Equations~(11)--(17)]{KuznetsovG2}. The nontrivial cones are given by the tautological sequence and the spinor extension
        \begin{gather*}
          0\longrightarrow\Oc(-1,1)\longrightarrow\Uc^\vee\longrightarrow\Oc(1,0)\longrightarrow0,\\
          0\longrightarrow\Uc\longrightarrow\Sc\longrightarrow\Uc^\vee(-1,0)\longrightarrow0
        \end{gather*}
        of \cite[Equation~(5), Proposition~3 and Lemma~4]{KuznetsovG2}. For the adjacent pairs, the distinct bundles whose cohomology occurs in \eqref{eq:dagger} are
        \[
          \Oc(0,-2),\quad \Uc(0,-2),\quad(\Uc\otimes\Uc)(0,-1),\quad
          \Uc(0,-1),\quad\Oc(2,-2).
        \]
        Each is acyclic by \cite[Lemma~1(ii)--(iii)]{KuznetsovG2}. The terminal list is the pullback of the quadric collection up to rotation and overall twist.

        \subsubsection{Type \texorpdfstring{$\AG$}{A4G}}\label{app:A4}
        Let $V=\CC^5$ and $\Fsf=\Fl(2,3;V)$. Write $\Uc_k,\Qc_k$ for the tautological subbundle and quotient bundle pulled back from $\Gr(k,V)\;(\Oc(1,0)=\det\Uc_2^\vee,\ \Oc(0,1)=\det\Uc_3^\vee)$. We use the sequence of mutations in \cite[\S3, Equations~(3.1)--(3.4)]{Morimura}. The initial two rows come from $\Gr(3,V)$. The two rows in his Equation~(3.4) consist of a full collection from $\Gr(2,V)$ and its diagonal translate, up to an overall twist.

        Up to a common twist, the nontrivial mutations are the following. The universal and flag sequences in \cite[Equations~(45), (49) and~(50)]{KapustkaRampazzo} and the Hom computations in \cite[Lemmas~3.5 and~3.6]{Morimura} give
        \begin{equation*}
        \begin{aligned}
        \MutR_{\Oc(1,-1)}\Qc_3 &\simeq \Qc_2,\\
        \MutR_{\Oc(0,1)}\Qc_3 &\simeq \Uc_3^\vee(0,1)[-1],\\
        \MutL_{\Oc}\Qc_2 &\simeq \Uc_2[1],\\
        \MutL_{\Oc}\bigl(\Uc_3^\vee(1,-1)\bigr) &\simeq \Uc_2^\vee(1,-1).
        \end{aligned}
        \end{equation*}

        For these four mutations, the bundles $E^\vee\otimes F\otimes\Lc_0^\vee$ in \eqref{eq:dagger} are, in the same order,
        \begin{equation*}
        \Qc_3^\vee(0,-2),\qquad \Qc_3^\vee(-1,0),\qquad \Qc_2(-1,-1),\qquad \Uc_3^\vee(0,-2).
        \end{equation*}
        The first and last are pulled back from acyclic bundles on $\Gr(3,V)$ by Borel--Weil--Bott, as in the proof of \cite[Lemma~3.6]{Morimura}. The second and third have zero derived pushforward to $\Gr(3,V)$ and $\Gr(2,V)$, respectively, since their restrictions to the corresponding fibers are sums of $\Oc_{\PP^2}(-1)$.

        For the interchange of $\Oc(0,4)$ and $\Oc(2,2)$ and its diagonal translate, the line bundles $\Oc(2,-2)$ and $\Oc(-2,2)$ are acyclic by restriction to the fibers of the projections to $\Gr(2,V)$ and $\Gr(3,V)$, respectively. Moreover, $\Oc(1,-3)$ is acyclic by relative duality over $\Gr(2,V)$. The remaining swaps are orthogonal interchanges on the total space of $\Lc_0^\vee$ by \cite[\S3, Lemmas~3.1--3.4]{Morimura}, so the zero-section calculation applies.

        \subsubsection{Type \texorpdfstring{$G_2^\dagger$}{G2 dagger}}\label{app:G2-dagger}
        Let $p:\Fsf\to\Qsf$ and $p':\Fsf\to\Qsf'$ be the projections to the two five-dimensional quadrics, with $\Oc(1,0)$ pulled back along $p$. Write $\Sc$ and $\Sc'$ for the positive spinor bundles on the two quadrics and for their pullbacks to $\Fsf$. After tensoring both Cayley decompositions by $\Lc_0^\vee$, we use the quadric collection of \cite[Proposition~4.3]{XieD4} and the mutations of \cite[\S4.4, Steps~1--5]{XieD4}. In the last step, the maps $\Oc(1,-1)\to\Sc$ and $\Oc(-1,1)\to\Sc'$ have the same rank-three quotient $\Ec$ by \cite[Equations~(4.10) and~(4.11)]{XieD4}.

        Up to a common twist and exchange of the two projections, the line bundles interchanged are $\Oc(k,-1)$ and $\Oc$ for $1\le k\le3$, or $\Oc(1,-1)$ and $\Oc(-1,1)$. For the first pair, the two orders give $\Oc(-k-1,0)$ and $\Oc(k-1,-2)$ in \eqref{eq:dagger}. The first is pulled back from an acyclic line bundle on $\Qsf$, and the second has degree $-2$ on the $\PP^2$-fibers of $p$. For the second pair the two bundles are $\Oc(-3,1)$ and $\Oc(1,-3)$. Since $\Gc\coloneqq p_*\Oc(0,1)$ is the Ottaviani bundle, the first has the cohomology of $\Gc(-3)$, which vanishes by \cite[Theorem~3.6(ii)]{OttavianiSpinor}. The other vanishing follows by exchanging the projections.

        For the spinor mutation, $\RHom_{\Fsf}(\Oc(1,-1),\Sc\otimes\Lc_0^\vee)=\Rder\Gamma(\Qsf,\Sc(-2))=0$ by \cite[Proposition~4.3]{XieD4}. The untwisted Hom complex is $\RHom_{\Qsf}(\Sc,\Gc)\simeq\CC$ by the Ottaviani sequence $0\to\Oc\to\Sc\to\Gc\to0$, and the reverse Hom vanishes by relative degree $-1$. Thus $\Ec$ is exceptional as the mutation of $\Sc$ through $\Oc(1,-1)$. The same calculation applies to $\Sc'$. In Step~5 the two four-term blocks both become $(\Oc,\Ec,\Oc(-1,1),\Oc(1,-1))$, up to an orthogonal interchange. Their translates agree as well, giving the same final span.

        \subsubsection{Types \texorpdfstring{$D_4$ and $D_5$}{D4 and D5}}\label{app:D45}
        Let $\Fsf=\mathsf{OGr}(r-1,2r)$ for $r=4,5$, with projections $\bar p_\pm:\Fsf\to\Zsf_\pm$ to the two spinor varieties. Write $\Oc(a,b)$ for the twists from $\Zsf_+$ and $\Zsf_-$, respectively, and $\Uc_{r-1}\subset\Uc_\pm$ for the tautological bundles on $\Fsf$, omitting pullbacks. Tensor both Cayley collections by $\Lc_0^\vee=\Oc(-1,-1)$ so that their twists run from $0$ to $r-2$. All orthogonal interchanges on the local flop satisfy the zero-section calculation above.

        For $D_4$ we use the collections and mutations of \cite[Proposition~2.1 and \S3]{XieD4}. Up to an overall twist, and exchange of the projections, the only non-orthogonal mutation is $\MutL_{\Oc(1,-1)}\Uc_+^\vee$. The vanishing in \eqref{eq:dagger} reads $H^\bullet(\Fsf,\Uc_+^\vee(-2,0))=0$, as proved in \cite[Lemma~2.2(5)]{XieD4}. The cokernel of $\Oc(1,-1)\hookrightarrow\Uc_+^\vee$ is $\Uc_3^\vee$ by \cite[Equation~(2.3) and Lemma~2.2(6)]{XieD4}. The other projection gives the same quotient, so the blocks in \cite[Equations~(3.3) and~(3.6)]{XieD4} agree.

        For $D_5$ we use the collection of \cite[Proposition~2.14]{RampazzoXie} and follow the steps of \cite[\S2.4.1]{RampazzoXie}. Write $\widetilde{T}_\pm$ for the affine tangent bundles on the two spinor tenfolds. In applying \cite[Lemma~2.10]{RampazzoXie}, the kernels of the maps on symmetric and exterior squares induced by $\Uc_+^\vee\to\Uc_4^\vee$ are $\Uc_+^\vee(1,-1)$ and $\Uc_4^\vee(1,-1)$, respectively. In Step~4.3 the tautological inclusion is $\Oc(1,-1)\hookrightarrow\Uc_+^\vee$. In Step~4.4 the extension and its dual are obtained from
        \begin{equation*}
        0\longrightarrow\Uc_4(1,-1)\longrightarrow\Uc_-(1,-1)\longrightarrow\Oc(2,-2)\longrightarrow0.
        \end{equation*}
        In particular, the extension class lies in $\Ext^1_{\Fsf}(\Oc(2,-2),\Uc_4(1,-1))$, and the dual mutation gives $\Uc_-^\vee$.

        For the non-orthogonal mutations in Steps~4.2--4.4, the bundles $E^\vee\otimes F\otimes\Lc_0^\vee$ in \eqref{eq:dagger} are, respectively,
        \begin{equation*}
        \widetilde{T}_+^\vee\otimes\Uc_+^\vee(-3,0),\qquad \Uc_+^\vee(-2,0),\qquad \Uc_4(-2,0).
        \end{equation*}
        For the first, tensor the dual of \cite[Equation~(2.9)]{RampazzoXie} by $\Uc_+^\vee(-3,0)$. The resulting resolution gives the vanishing since $\Uc_+^\vee(-3,0)$ is acyclic by \cite[Lemma~2.9(3)]{RampazzoXie}, and $(\Uc_+^\vee\otimes\Uc_+^\vee)(-4,0)$ is acyclic by Borel--Weil--Bott on $\Zsf_+$. The same lemma gives the second vanishing. For the third, twist $0\to\Uc_4\to\Uc_-\to\Oc(1,-1)\to0$ by $\Oc(-2,0)$. The last two terms have relative degrees $-2$ and $-1$ on the $\PP^4$-fibers of $\bar p_-$, so both have zero derived pushforward.

        For the last two steps we need the description of $\Fc$ from the other projection. By \cite[Lemma~2.13]{RampazzoXie}, $\Fc(1,1)$ is an extension of the Atiyah bundle $\operatorname{At}(\Lc_0)$ by $\Oc$. The space of extension classes is $H^1(\Fsf,\Omega^1_{\Fsf})/\CC c_1(\Lc_0)\simeq\CC$. The involution exchanging the projections preserves $\Lc_0$, hence preserves the isomorphism class of $\Fc$. Exchanging the projections in \cite[Equation~(2.8)]{RampazzoXie} therefore gives the sequence
        \begin{equation*}
        0\longrightarrow\Uc_-^\vee(0,-2)\longrightarrow\Fc\longrightarrow\widetilde{T}_-(-1,0)\longrightarrow0.
        \end{equation*}

        In Step~5.1 set $\Ac=\br{\Fc^\vee(-1,-1),\Oc(-1,1),\Oc,\Uc_-^\vee}$ and let $\Ac^\vee$ denote the reversed collection of dual bundles. Up to a common twist, the interchange in Figure~6 moves $\Ac^\vee(1,-2)$ across $\Ac$. For entries $A_i,A_j$ of $\Ac$, the ordinary and twisted Hom groups are therefore the cohomology of $(A_i\otimes A_j)(-1,2)$ and $(A_i\otimes A_j)(-2,1)$, respectively. By the dual of the preceding sequence, every entry of $\Ac$ has a filtration by twists of pullbacks from $\Zsf_-$ of relative degrees $0$ or $-1$. The two tensor products thus have factors of relative degrees $-1,-2,-3$ and $-2,-3,-4$, respectively. All have zero derived pushforward by \cite[Lemma~2.7]{RampazzoXie}.

        In Step~5.2 write $\Bc=\br{\Ac^\vee(0,-3),\Ac^\vee(0,-2),\Ac(0,-1),\Ac}$. It suffices to identify its span in $\Db(\Fsf)$. For $-3\le k\le0$, the pair at $(0,k)$ generates $\Oc(0,k)$, $\Uc_-(0,k)$ and $\Uc_-^\vee(0,k)$ by the tautological sequence. For $j=-2,-1$, these four pairs also generate $\widetilde{T}_-(0,j)$ and $\widetilde{T}_-^\vee(0,j)$ by \cite[Equation~(2.9)]{RampazzoXie} and its dual. The first sequence uses the pair of levels $j,j+1$ and the dual uses $j-1,j$. Keeping the four pairs, the sequence for $\Fc$ and its dual allow us to replace $\Fc(1,j)$ by $\Uc_-^\vee(1,j-2)$ and $\Fc^\vee(-1,j)$ by $\Uc_-(-1,j+2)$. Together with the line bundles at these twists, this gives the eight tautological pairs in \cite[Figure~7]{RampazzoXie}.

        In Step~5.3 we start from the pairs $\br{\Uc_-,\Oc}(k,k+j)$ for $0\leq k\leq3$ and $-5\leq j\leq2$, ordered first by $k$ and then by $j$ \cite[Figure~8]{RampazzoXie}. We rotate the last two pairs to the beginning, so that they are now at $(-1,0)$ and $(-1,1)$. We interchange them with the pairs at $(0,-5)$ and $(0,-4)$, which we then rotate to the end, obtaining the pairs at $(4,-1)$ and $(4,0)$.

        For the interchange, the differences of the twists are $(1,-s)$ for $s=4,5,6$. By the tautological sequence $\br{\Uc_-,\Oc}=\br{\Oc,\Uc_-^\vee}$. Since $(\bar p_-)_*\Oc(1,-1)=\Uc_-$, for the ordinary Hom groups and for \eqref{eq:dagger} it suffices to check the acyclicity on $\Zsf_-$ of
        \[
            (\Uc_-^\vee)^{\otimes t}\otimes\Uc_-(1-s),\qquad
            (\Uc_-^\vee)^{\otimes t}(-s-1),\qquad 0\leq t\leq2.
        \]
        This follows from Borel--Weil--Bott. We thus obtain the same diagonal translates of the eight pairs of Step~5.2. This identifies the two final spans on $\Fsf$.

\section{Non-birational, \texorpdfstring{$\Lef$}{L}-equivalent Calabi--Yau pairs}\label{sec:products}
    We write $\Lef=[\mathbb A^1]$ in the Grothendieck ring $K_0(\operatorname{Var}_{\CC})$. Two varieties are $\Lef$-equivalent if the difference of their classes is annihilated by a power of $\Lef$. By a Calabi--Yau variety of dimension $d>0$ we mean a smooth connected projective variety $\Xsf$ with $\omega_\Xsf\simeq\Oc_\Xsf$ and $H^q(\Xsf,\Oc_\Xsf)=0$ for $0<q<d$. We construct such pairs in every dimension $d\geq4$ by varying the base of a trivial family of roofs. In the last subsection we consider a family of roofs of type $\AG$ over $\PP^5$.

	\subsection{Trivial families of roofs}
        We first recall how the Calabi--Yau fibers arise. For a homogeneous roof over a point and a general section, the following statement was proved in \cite[Lemma~4.1.6]{RampazzoThesis}, see also \cite[Lemma~3.5]{Noden}. Let $s$ be a section of the common hyperplane line bundle of a family of roofs and suppose that its zero locus $\Msf=\operatorname{Z}(s)$ is smooth of codimension one. Put $\Xsf_\pm=\operatorname{Z}(p_{\pm*}s)$.

        \begin{lemma}\label{lem:cy-general-fibers}
            If $m=\dim(\Ssf_\pm/\Bsf)-r>0$, then $\Xsf_\pm\to\Bsf$ are surjective and their general fibers are Calabi--Yau $m$-folds.
        \end{lemma}
        \begin{proof}
            On each ruling base $\Zsf$ of a fiber, the defining bundle $\Ec$ is ample of rank $r$, with $\det\Ec=\omega_\Zsf^\vee$ by Definition~\ref{def:roof}. Since $r<\dim\Zsf$, every section of $\Ec$ has a zero by \cite[Example~7.1.4(i)]{LazarsfeldII}. This proves surjectivity on both sides.

            By generic smoothness, for a general $b\in\Bsf$ the zero locus $\Msf_b$ is smooth of codimension one in $\Rsf_b$. The Jacobian calculation in the proof of Theorem~\ref{thm:chow-roof-sections} shows that its two zero loci are smooth of codimension $r$. For either zero locus $\Ysf\subset\Zsf$, adjunction gives $\omega_\Ysf\simeq\Oc_\Ysf$. The Lefschetz theorem for zero loci of ample vector bundles \cite[Theorem~7.1.1 and Example~7.1.5]{LazarsfeldII} identifies $H^q(\Ysf,\Oc_\Ysf)$ with $H^q(\Zsf,\Oc_\Zsf)$ for $q<m$. As $\Zsf$ is Fano, this gives connectedness and the required vanishing.
        \end{proof}

		Fix a homogeneous roof $\Fsf$ with common relative hyperplane line bundle $\Lc_0$, bases $\Zsf_\pm$, and rank $r$. Assume $m\coloneqq\dim\Zsf_\pm-r>0$. Let $\Bsf$ be smooth connected projective, let $\Ac$ be ample and globally generated, and set
		\begin{equation}\label{eq:product}
			\Rsf\coloneqq\Fsf\times\Bsf,\quad \Lc\coloneqq\Lc_0\boxtimes\Ac,\quad
			\Vc_\pm=\Ec_\pm\boxtimes \Ac.
		\end{equation}
		Here $\Ec_\pm=\bar p_{\pm*}\Lc_0$ for the projections $\bar p_\pm$ of $\Fsf$, and $\Vc_\pm=p_{\pm*}\Lc$ on $\Zsf_\pm\times\Bsf$. Choose a general section $s$ of $\Lc$, with zero loci $\Xsf_\pm=\operatorname{Z}(p_{\pm*}s)\subset \Zsf_\pm\times \Bsf$. Let $f_\pm=\operatorname{pr}_{\Bsf}|_{\Xsf_\pm}$ and $g_\pm=\operatorname{pr}_{\Zsf_\pm}|_{\Xsf_\pm}$ be the projections to $\Bsf$ and $\Zsf_\pm$, respectively.

		\begin{proposition}\label{prop:product-CY}
			The zero loci are nonempty and smooth of dimension $d=\dim \Bsf+m$, and
			\begin{equation}\label{eq:product-canonical}
				\omega_{\Xsf_\pm}=f_\pm^*(\omega_{\Bsf}\otimes \Ac^r).
			\end{equation}
			If $\omega_{\Bsf}^\vee=\Ac^r$, they are Calabi--Yau varieties. If $d\ge3$, restriction gives
			\begin{equation}\label{eq:product-pic}
				\Pic(\Zsf_\pm\times \Bsf)\xrightarrow{\sim}\Pic(\Xsf_\pm).
			\end{equation}
			The two zero loci have isomorphic rational Chow motives. For a roof type in Proposition~\ref{prop:types} they are also derived equivalent.
		\end{proposition}
		\begin{proof}

            The ample homogeneous line bundle $\Lc_0$ is globally generated. Its sections restrict to a basepoint-free linear system of hyperplanes on each fiber of either projection, hence to the complete linear system. Thus $\Ec_\pm$ are globally generated. Since $\Ac$ is globally generated, so is $\Lc=\Lc_0\boxtimes\Ac$, and a general section has a smooth zero locus of codimension one by Bertini. Lemma~\ref{lem:cy-general-fibers} gives nonemptiness of $\Xsf_\pm$. The Jacobian calculation in the proof of Theorem~\ref{thm:chow-roof-sections} shows that they are smooth of codimension $r$ in $\Zsf_\pm\times\Bsf$, hence of dimension $d$. Since $\det\Ec_\pm=\omega_{\Zsf_\pm}^\vee$, adjunction for the zero loci of $\Ec_\pm\boxtimes\Ac$ gives \eqref{eq:product-canonical}.

            The bundles $\Vc_\pm$ are ample, since their common relative hyperplane line bundle $\Lc_0\boxtimes\Ac$ is ample on $\Fsf\times\Bsf$. By the Lefschetz theorem for zero loci of ample vector bundles \cite[Theorem~7.1.1 and Example~7.1.5]{LazarsfeldII}, restriction from $\Zsf_\pm\times\Bsf$ to $\Xsf_\pm$ induces isomorphisms on integral cohomology in degrees $q<d$, and hence on $H^q(\Oc)$ in the same range by Hodge decomposition. In degree zero this gives connectedness. If $\omega_{\Bsf}^\vee=\Ac^r$, then $\Zsf_\pm\times\Bsf$ is Fano, so Kodaira vanishing gives $H^q(\Xsf_\pm,\Oc_{\Xsf_\pm})=0$ for $0<q<d$. Together with Equation~\ref{eq:product-canonical}, this proves the Calabi--Yau assertion. For $d\ge3$ and arbitrary $\Bsf$ as above, the restriction isomorphisms in degrees one and two give Equation~\ref{eq:product-pic} by the exponential sequence. If $\Bsf$ is a point, see also \cite[Lemma~3.8]{Noden}.

            Theorem~\ref{thm:chow-roof-sections} gives the isomorphism of Chow motives, and Theorem~\ref{thm:transport} gives derived equivalence for the indicated types.
        \end{proof}

		\begin{lemma}\label{lem:nef}
			Assume $\Pic(\Bsf)=\ZZ \Ac$, $\omega_{\Bsf}^\vee=\Ac^r$, and $b=\dim \Bsf\ge r+1$. Let $\Hc_\pm=g_\pm^*\Oc_{\Zsf_\pm}(H_\pm)$ denote the pullback of the ample generator of $\Pic(\Zsf_\pm)$, and also write $\Ac$ for its pullback. Then
			\begin{equation}\label{eq:nef}
				\Pic(\Xsf_\pm)=\ZZ \Hc_\pm\oplus\ZZ \Ac,
				\qquad \Nef(\Xsf_\pm)=\RR_{\ge0}\Hc_\pm+\RR_{\ge0}\Ac.
			\end{equation}
			Both boundary rays define morphisms of fiber type with connected fibers, with bases $\Bsf$ and $\Zsf_\pm$.
		\end{lemma}
		\begin{proof}
			The Picard statement follows from Proposition~\ref{prop:product-CY}. Both generators are nef, and every positive linear combination is the restriction of an ample class on the product $\Zsf_\pm\times \Bsf$. A curve in a positive-dimensional general fiber of $f_\pm$ has intersection zero with $\Ac$ and positive intersection with $\Hc_\pm$. For any fixed $z\in \Zsf_\pm$, the fiber of $g_\pm$ is cut out on $\Bsf$ by $r$ sections of $\Ac$. Since \(\Ac\) is ample, this intersection is nonempty, and its dimension is at least $b-r\ge1$. A curve in it has intersection zero with $\Hc_\pm$ and positive intersection with $\Ac$. These two curves force both coefficients of any nef class to be nonnegative.

			The general $f_\pm$-fiber is connected by Lemma~\ref{lem:cy-general-fibers}. For a general $z$, evaluation of global sections of $\Ec_\pm$ at $z$ is surjective, so the general $g_\pm$-fiber is a smooth complete intersection of $r$ general members of $|\Ac|$. It is connected by Lefschetz, since its dimension is positive. Stein factorization over the normal bases then gives $f_{\pm*}\Oc=\Oc_{\Bsf}$ and $g_{\pm*}\Oc=\Oc_{\Zsf_\pm}$. Thus the two section-ring contractions have exactly these bases.
		\end{proof}

        A classical argument shows that every birational map between smooth projective Calabi--Yau varieties of Picard rank one is an isomorphism (see, for instance, \cite{KawamataFlops,BorisovCaldararu,Manivel,KapustkaRampazzo,RampazzoTorelli}). In Picard rank two, the same conclusion holds when both boundary rays of the nef cone define contractions of fiber type. The same argument was used for Calabi--Yau threefolds in \cite[Proposition~2.3]{CaldararuNonBirational}, \cite[Corollary~4.6]{SuzukiRationalPoints} and \cite[Lemma~3.7]{InoueProjectiveJoins}.
		\begin{lemma}\label{lem:no-flops}
			Under the hypotheses of Lemma~\ref{lem:nef}, every birational map between $\Xsf_-$ and $\Xsf_+$ is an isomorphism.
		\end{lemma}
		\begin{proof}
			Both varieties are smooth and projective with trivial canonical bundle. A birational map between them is a composition of flops \cite[Theorem~1]{KawamataFlops}. A nontrivial first flop requires a projective small birational contraction of $\Xsf_-$. Any supporting nef class lies on a boundary ray of Equation~\ref{eq:nef}; the interior consists of ample classes. Both boundary contractions are of fiber type, so there is no such first flop. The same argument applies to the inverse map.
		\end{proof}

		\begin{theorem}\label{thm:unequal-bases}
			Suppose the hypotheses of Lemma~\ref{lem:nef} hold and $\Zsf_-\not\simeq \Zsf_+$. Then $\Xsf_-$ and $\Xsf_+$ are not birational. In particular this applies to the $C_2$ and $G_2$ roofs.
		\end{theorem}
		\begin{proof}
			An isomorphism of the zero loci permutes the two nef rays and therefore identifies their unordered pairs of contraction bases, with multiplicities:
			\begin{equation*}
				\Bsf\sqcup\Zsf_-\simeq\Bsf\sqcup\Zsf_+.
			\end{equation*}
			Cancellation of the common entry $\Bsf$ would imply $\Zsf_-\simeq \Zsf_+$. This is impossible. Apply Lemma~\ref{lem:no-flops}.

			For $C_2$ the bases are $\PP^3$ and $\Qsf^3$, with Fano indices $4$ and $3$. For $G_2$ they are $\Qsf^5$ and $\mathsf{G_2/P_2}$, with indices $5$ and $3$. In each case the bases are not isomorphic.
		\end{proof}

	\subsection{Roofs of type \texorpdfstring{$\AG$}{A4G}}
		For $\Fsf=\Fl(2,3;5)$, both bases are abstractly $\Gr(2,5)$. The preceding argument therefore does not apply. We use the following sufficient condition.
		\begin{lemma}\label{lem:AG-isom-locus}
			Let $\Usf_\pm$ be the open subsets of $\PP(H^0(\Zsf_\pm,\Ec_\pm))\simeq\PP^{74}$ parameterizing smooth three-dimensional zero loci for the roof of type $\AG$, and let $(\Ysf_\pm,\Hc_\pm)\to \Usf_\pm$ be their families with the restricted Pl\"ucker polarizations. The locus
			\begin{equation*}
				\mathfrak I=\{(u,v)\in \Usf_-\times \Usf_+:
				(\Ysf_{-,u},\Hc_{-,u})\simeq
				(\Ysf_{+,v},\Hc_{+,v})\}
			\end{equation*}
			is constructible, and its closure is a proper subset of $\Usf_-\times \Usf_+$.
		\end{lemma}
		\begin{proof}
			Over $\Usf_-\times \Usf_+$, the algebraic space of isomorphisms of the two polarized families is of finite presentation, by \cite[Lemma~108.11.1, Tag~0DPT]{StacksProject}. Its image is $\mathfrak I$, which is constructible by Chevalley's theorem \cite[Theorem~29.23.3, Tag~054K]{StacksProject}, applied to a finite-type \'etale presentation of this algebraic space.

			Set $H\coloneqq H^0(\Fsf,\Lc_0)$. Pushforward identifies both parameter projective spaces with $\PP(H)$. Suppose that $\mathfrak I$ is dense. Since it is constructible, it contains a nonempty open subset $\Wsf\subset\Usf_-\times\Usf_+$. Choose $(u_0,v_0)\in\Wsf$. The two slices
			\begin{equation*}
				\Wsf_-\coloneqq\{u\in\Usf_-:(u,v_0)\in\Wsf\},\qquad
				\Wsf_+\coloneqq\{v\in\Usf_+:(u_0,v)\in\Wsf\}
			\end{equation*}
			are nonempty open subsets. Every minus fiber over $\Wsf_-$ is polarized-isomorphic to $\Ysf_{+,v_0}$, and every plus fiber over $\Wsf_+$ is polarized-isomorphic to $\Ysf_{-,u_0}$. The latter two fibers are also polarized-isomorphic, since $(u_0,v_0)\in\mathfrak I$. Viewed in $\PP(H)$, the two slices therefore have a nonempty open intersection on which the paired zero loci are isomorphic. This contradicts \cite[Theorem~3.6]{KapustkaRampazzo}, which proves that the two zero loci associated with a general common section are non-birational.
		\end{proof}

		\begin{proposition}\label{prop:AG-nonbirational}
			Let $r=3$, $\dim\Bsf=b\ge4$, $\Pic(\Bsf)=\ZZ \Ac$, and $\omega_{\Bsf}^\vee=\Ac^3$. Suppose $\Ac$ is very ample and $\Aut(\Bsf)$ is finite. For a general section of $\Lc$ on the trivial family of roofs of type $\AG$, $\Xsf_-$ and $\Xsf_+$ are non-birational.
		\end{proposition}
		\begin{proof}
			The two Grassmannian bases have index $5$, whereas $\Bsf$ has index $3$. Thus $\Bsf$ is not isomorphic to either Grassmannian. By Lemma~\ref{lem:nef}, an isomorphism $\Xsf_-\simeq \Xsf_+$ must preserve the contraction to $\Bsf$ up to some $\beta\in\Aut(\Bsf)$. We exclude each of these finitely many possibilities.

			Set $H\coloneqq H^0(\Fsf,\Lc_0)$, so that the space of sections of $\Lc$ on the trivial family is $H\otimes H^0(\Bsf,\Ac)$. For $\beta=\mathrm{id}$, fix $b_0\in \Bsf$. Evaluation at $b_0$ is surjective onto $H\otimes \Ac_{b_0}$. By \cite[Theorem~3.6]{KapustkaRampazzo}, the two zero loci associated with a general element of this space are not isomorphic. Hence a nonempty open subset of global sections excludes an isomorphism over $\mathrm{id}_{\Bsf}$.

			For $\beta\ne\mathrm{id}$, choose $b_0\in \Bsf$ with $b_0\ne\beta(b_0)$. Since $\Ac$ is very ample, evaluation gives a surjection
			\begin{equation*}
				H\otimes H^0(\Bsf,\Ac)\longrightarrow
				(H\otimes \Ac_{b_0})\oplus(H\otimes \Ac_{\beta(b_0)}).
			\end{equation*}
			Thus the two nonzero restrictions may be prescribed independently. After choosing bases of the one-dimensional spaces $\Ac_{b_0}$ and $\Ac_{\beta(b_0)}$, their scalar classes give a dominant map to $\Usf_-\times \Usf_+$ on the open set where the corresponding fibers are smooth; these projective classes are independent of the choices of bases. Lemma~\ref{lem:AG-isom-locus} gives a nonempty open subset on which the minus fiber over $b_0$ and the plus fiber over $\beta(b_0)$ are not polarized-isomorphic. Their Picard groups are generated by their Pl\"ucker polarizations, so any abstract isomorphism would preserve these polarizations. This open subset therefore excludes an isomorphism over $\beta$.

			The global section space is irreducible. Intersecting the finitely many nonempty open subsets just constructed with the smooth-section locus yields a nonempty open set on which $\Xsf_-$ and $\Xsf_+$ are not isomorphic. Lemma~\ref{lem:no-flops} then proves that they are not birational.
		\end{proof}

	\subsection{The Grothendieck ring and examples in every dimension}\label{sec:motives}
		For each zero locus we take the class of its underlying reduced variety in $K_0(\operatorname{Var}_{\CC})$.
		\begin{proposition}\label{prop:cayley-class}
			For a rank-$r$ bundle $\Ec$ on a variety $\Zsf$, $r\ge2$, a section with zero locus $\Xsf$, and the corresponding hypersurface $\Msf\subset\PP_{\Zsf}(\Ec^\vee)$,
			\begin{equation}\label{eq:cayley-class}
				[\Msf]=[\Zsf][\PP^{r-2}]+\Lef^{r-1}[\Xsf].
			\end{equation}
		\end{proposition}
		\begin{proof}
			Use the stratification in the proof of \cite[equation~(2.2)]{KapustkaRampazzoRoofs}. Over $\Xsf$ the map $\Msf\to\Zsf$ is a $\PP^{r-1}$-bundle, while over $\Zsf\setminus\Xsf$ it is the projectivization of the rank-$(r-1)$ kernel of the surjection $\Ec^\vee\to\Oc$ given by evaluation on the section. Both bundles are Zariski locally trivial, so additivity gives Equation~\ref{eq:cayley-class}.
		\end{proof}
		For a relative roof the exact conclusion is
		\begin{equation}\label{eq:motivic-correction}
			\Lef^{r-1}([\Xsf_-]-[\Xsf_+])
			=([\Ssf_+]-[\Ssf_-])[\PP^{r-2}].
		\end{equation}
		Consequently $[\Ssf_-]=[\Ssf_+]$ implies $\Lef$-equivalence of the two zero loci. For a roof over a point, Equation~\ref{eq:motivic-correction} appears in \cite[Equation~(2.2)]{KapustkaRampazzoRoofs}, see also \cite[Proposition~3.7]{Noden} for homogeneous roofs.

		\begin{lemma}\label{lem:base-classes}
			The two bases of any homogeneous roof have the same class in $K_0(\operatorname{Var}_{\CC})$. For trivial families of roofs, and more generally for Zariski locally trivial associated fibrations with these fibers, $[\Ssf_-]=[\Ssf_+]$.
		\end{lemma}
		\begin{proof}
            The equality $[\Zsf_-]=[\Zsf_+]$ was proved in \cite[proof of Proposition~3.3]{RampazzoTorelli}, following the argument of \cite{IMOU} in type $G_2$. For types $C_{3r/2-1}$ with $r\geq4$ and $F_4$, see also \cite[Lemmas~4.1 and~5.1]{Noden}. For Zariski locally trivial fibrations over $\Bsf$ with fibers $\Zsf_\pm$, we have $[\Ssf_\pm]=[\Bsf][\Zsf_\pm]$, hence $[\Ssf_-]=[\Ssf_+]$.
		\end{proof}

        \begin{remark}\label{rem:hodge-equivalence}
            Smooth projective $\Lef$-equivalent varieties have the same Hodge numbers \cite[\S~1.2, p.~3479]{KuznetsovShinder}. In particular, this holds for the pairs in Theorem~\ref{thm:examples}. For the smooth projective varieties $\Vsf_\pm$ related by a simple $K$-equivalence in Theorem~\ref{thm:chow-simple-K}, the Chow correspondences induce an isomorphism of rational Hodge structures $H^k(\Vsf_-,\mathbb Q)\simeq H^k(\Vsf_+,\mathbb Q)$ for every $k$. The same holds for the zero loci $\Xsf_\pm$ over a projective base in Theorem~\ref{thm:chow-roof-sections}.
        \end{remark}
        \begin{theorem}\label{thm:examples}
            Let $\Xsf_\pm\coloneqq\operatorname{Z}(p_{\pm*}s)\subset\Zsf_\pm\times\Bsf$ be the zero loci associated with a general section $s$ of $\Lc_0\boxtimes\Ac\;(\Ac=\Oc_{\Bsf}(1))$ on the trivial family of roofs $\Fsf\times\Bsf\to\Bsf$ of Equation~\ref{eq:product}. Assume that $\Bsf\subset\PP^{b+1}$ is a smooth hypersurface of degree $e=b+2-r$, where $r$ is the rank of $\Fsf$, and that the type of $\Fsf$ and the dimension $b$ of $\Bsf$ are as in the following table.
            \begin{center}
                \begin{tabular}{@{}ccccc@{}}
                    \toprule
                    Roof & $r$ & $b$ & degree $e$ & dimension of $\Xsf_\pm$\\
                    \midrule
                    $C_2$ & $2$ & $b\ge3$ & $b$ & $d=b+1\ge4$\\
                    $G_2$ & $2$ & $b\ge3$ & $b$ & $d=b+3\ge6$\\
                    $\AG$ & $3$ & $b\ge4$ & $b-1$ & $d=b+3\ge7$\\
                    \bottomrule
                \end{tabular}
            \end{center}
            Then $\Xsf_-$ and $\Xsf_+$ are non-birational, derived-equivalent, simply connected Calabi--Yau $d$-folds of Picard rank two with the following properties.
            \begin{enumerate}
                \item Their classes in $K_0(\operatorname{Var}_{\CC})$ are distinct and satisfy $\Lef^{r-1}([\Xsf_-]-[\Xsf_+])=0$.
                \item Their rational Chow motives are isomorphic. The isomorphism and its inverse are represented by cycles on $\Xsf_-\times_{\Bsf}\Xsf_+$ and $\Xsf_+\times_{\Bsf}\Xsf_-$, respectively.
            \end{enumerate}
            In particular, type $C_2$ gives such pairs in every dimension $d\ge4$.
        \end{theorem}
		\begin{proof}
			Adjunction gives $\omega_{\Bsf}^\vee=\Oc_{\Bsf}(r)$ and the ordinary Lefschetz theorem gives $\Pic(\Bsf)=\ZZ\Oc_{\Bsf}(1)$. Proposition~\ref{prop:product-CY} proves smoothness, the Calabi--Yau property, Picard rank two, and derived equivalence. Both factors of $\Zsf_\pm\times \Bsf$ are simply connected: the homogeneous factor has its Schubert cell decomposition, and the assertion for $\Bsf$ follows from the ordinary Lefschetz theorem. The defining bundle $\Ec_\pm\boxtimes \Ac$ is ample and globally generated. The homotopy Lefschetz theorem in \cite[Remark~3.2.1]{SommeseVanDeVen} gives
			\begin{equation*}
				\pi_j(\Zsf_\pm\times \Bsf,\Xsf_\pm)=0\qquad(j<d).
			\end{equation*}
			Since $d\ge4$, the long exact homotopy sequence identifies $\pi_1(\Xsf_\pm)$ with $\pi_1(\Zsf_\pm\times \Bsf)$, proving simple connectedness.

			For $C_2$ and $G_2$, apply Theorem~\ref{thm:unequal-bases}. In type $\AG$ we have $e\ge3$ and $b\ge4$. Every automorphism of $\Bsf$ preserves $\Ac$, the ample generator of its Picard group, and therefore acts through the complete linear system $|\Ac|$ on its given projective embedding. Matsumura--Monsky \cite[Theorem~1]{MatsumuraMonsky} shows that this projective automorphism group is finite. Proposition~\ref{prop:AG-nonbirational} therefore applies. Equation~\ref{eq:motivic-correction} and Lemma~\ref{lem:base-classes} give the claimed powers of $\Lef$. Since the two varieties have trivial canonical bundle and are non-birational, their classes are distinct by \cite[Corollary~5(1)]{LiuSebagGrothendieck}. Theorem~\ref{thm:chow-roof-sections} gives the asserted Chow correspondences over $\Bsf$.
		\end{proof}
		In the first case, a smooth cubic threefold $\Bsf\subset\PP^4$ gives Calabi--Yau fourfolds with genus-one general fibers.
		In each case the last nonzero multiple of $[\Xsf_-]-[\Xsf_+]$ by a power of $\Lef$ is annihilated by $\Lef$.

	\subsection{A pair of Calabi--Yau eightfolds}\label{sec:eightfold}
		Let $V$ have dimension six and let $\Bsf\coloneqq\PP(V)$ parameterize lines in $V$. The Euler sequence identifies the rank-five quotient bundle with $\Qc\simeq T_{\PP(V)}(-1)$ and gives $\det \Qc=\Oc_{\Bsf}(1)$. Its frame bundle is a Zariski locally trivial principal $\GL(5)$-bundle.

		The associated family of roofs of type $\AG$ is
		\begin{equation*}
			\Rsf\coloneqq\Fl_{\Bsf}(2,3;\Qc)\simeq\Fl(1,3,4;V),\quad
			\Ssf_-\coloneqq\Fl(1,3;V),\quad \Ssf_+\coloneqq\Fl(1,4;V).
		\end{equation*}
		Write $\Oc(a,b,c)$ on $\Rsf$ for the tensor product of the pullbacks of $\Oc(a)$, $\Oc(b)$ and $\Oc(c)$ from $\PP(V)$, $\Gr(3,V)$ and $\Gr(4,V)$, respectively. On either two-step base write $\Oc(a,b)$ for the corresponding two line bundles. Let
		\begin{equation*}
			\Lc\coloneqq\Oc(1,1,1).
		\end{equation*}
		If $\Lc_{\mathrm{rel}}$ is the product of the two relative Grassmannian Pl\"ucker line bundles, then $\Lc=\Lc_{\mathrm{rel}}\otimes\pi^*\Oc_{\Bsf}(3)$, since each of the three Pl\"ucker line bundles on $\Fl(1,3,4;V)$ contributes one copy of $\Oc_{\Bsf}(1)$.

		Let $\rho:\Ssf_-\to\Gr(3,V)$ and $\tau:\Ssf_+\to\Gr(4,V)$ be the forgetful projections. With universal subbundles $\Uc_k$ and quotient bundles $\Qc_k$, the bundles $\Vc_\pm$ are given by
		\begin{equation}\label{eq:eightfold-bundles}
			\Vc_-\simeq\rho^*\Qc_3^\vee\otimes\Oc(1,2),\qquad
			\Vc_+\simeq\Pc\otimes\Oc(1,2),\qquad
			0\to\Oc(-1,0)\to\tau^*\Uc_4\to\Pc\to0.
		\end{equation}
		Projective-bundle pushforward gives $p_{\pm*}\Lc=\Vc_\pm$. Both bundles have rank three.

		\begin{proposition}\label{prop:eightfold-geometry}\label{thm:eightfold}
			A general section of $\Lc$ gives smooth derived-equivalent Calabi--Yau eightfolds $\Xsf_\pm$ with Picard group $\ZZ^2$ and
			\begin{equation*}
				\Lef^2([\Xsf_-]-[\Xsf_+])=0.
			\end{equation*}
			Their rational Chow motives are isomorphic by correspondences supported over $\Bsf$. Their tangent cohomology is
			\begin{equation}\label{eq:tangent-eightfold}
				H^q(\Xsf_\pm,T_{\Xsf_\pm})=
				\begin{cases}
					\CC^{1014},&q=1,\\
					\CC^2,&q=7,\\
					0,&\text{otherwise}.
				\end{cases}
			\end{equation}
			Their general fibers over $\Bsf$ form non-birational Grassmannian Calabi--Yau threefold pairs.
		\end{proposition}
		\begin{proof}
			The line bundle $\Lc$ is ample and globally generated on the homogeneous flag, so a general section has a smooth zero locus of codimension one. Lemma~\ref{lem:cy-general-fibers} gives nonemptiness on both sides, and the Jacobian calculation in the proof of Theorem~\ref{thm:chow-roof-sections} shows that $\Xsf_\pm$ are smooth of codimension three in $\Ssf_\pm$. Taking determinants in \eqref{eq:eightfold-bundles} gives
			\begin{equation*}
				\det\Vc_-=\Oc(3,5)=\omega_{\Ssf_-}^\vee,\qquad
				\det\Vc_+=\Oc(4,5)=\omega_{\Ssf_+}^\vee.
			\end{equation*}
			The bundles are ample because their common relative hyperplane line bundle is $\Lc$. Ample-vector-bundle Lefschetz \cite[Theorem~7.1.1 and Example~7.1.5]{LazarsfeldII} proves the Calabi--Yau property and identifies the Picard groups with those of the two homogeneous bases.

            Fix either sign and omit it from $\Xsf_\pm$, $\Ssf_\pm$ and $\Vc_\pm$. The exterior powers of the conormal sequence give a resolution of $\Omega_{\Xsf}^p$ with terms $(\Sym^j\Vc^\vee\otimes\Omega_{\Ssf}^{p-j})|_{\Xsf}$ for $0\leq j\leq p$. The Koszul resolution of $\Oc_{\Xsf}$ and the Borel--Weil--Bott theorem on $\Ssf$ then give $\chi(\Xsf,\Omega_{\Xsf}^p)$. By the Lefschetz theorem used above and Poincar\'e duality, the Hodge numbers outside the middle degree are determined by those of $\Ssf$. Thus $\chi(\Xsf,\Omega_{\Xsf}^p)$ determines $h^{p,8-p}(\Xsf)$.

            The flags $\Ssf_-$ and $\Ssf_+$ have crossed nodes $\{1,3\}$ and $\{1,4\}$ in type $A_5$, respectively. In both cases the bundle in Equation~\ref{eq:eightfold-bundles} has highest weight $\omega_1+\omega_3+\omega_4$. The following script computes the Hodge numbers using the Python codebase \texttt{homogeneous-varieties} \cite{HomogeneousVarietiesRelease}.

            \begin{mdframed}[backgroundcolor=codebg,linecolor=codeframe,linewidth=0.8pt,innerleftmargin=12pt,innerrightmargin=12pt,innertopmargin=10pt,innerbottommargin=10pt,roundcorner=4pt]
            %
            \begingroup
\makeatletter
\def\PYG@reset{\let\PYG@it=\relax \let\PYG@bf=\relax%
    \let\PYG@ul=\relax \let\PYG@tc=\relax%
    \let\PYG@bc=\relax \let\PYG@ff=\relax}
\def\PYG@tok#1{\csname PYG@tok@#1\endcsname}
\def\PYG@toks#1+{\ifx\relax#1\empty\else%
    \PYG@tok{#1}\expandafter\PYG@toks\fi}
\def\PYG@do#1{\PYG@bc{\PYG@tc{\PYG@ul{%
    \PYG@it{\PYG@bf{\PYG@ff{#1}}}}}}}
\def\PYG#1#2{\PYG@reset\PYG@toks#1+\relax+\PYG@do{#2}}

\@namedef{PYG@tok@w}{\def\PYG@tc##1{\textcolor[rgb]{0.73,0.73,0.73}{##1}}}
\@namedef{PYG@tok@c}{\let\PYG@it=\textit\def\PYG@tc##1{\textcolor[rgb]{0.38,0.63,0.69}{##1}}}
\@namedef{PYG@tok@cp}{\def\PYG@tc##1{\textcolor[rgb]{0.00,0.44,0.13}{##1}}}
\@namedef{PYG@tok@cs}{\def\PYG@tc##1{\textcolor[rgb]{0.38,0.63,0.69}{##1}}\def\PYG@bc##1{{\setlength{\fboxsep}{0pt}\colorbox[rgb]{1.00,0.94,0.94}{\strut ##1}}}}
\@namedef{PYG@tok@k}{\let\PYG@bf=\textbf\def\PYG@tc##1{\textcolor[rgb]{0.00,0.44,0.13}{##1}}}
\@namedef{PYG@tok@kp}{\def\PYG@tc##1{\textcolor[rgb]{0.00,0.44,0.13}{##1}}}
\@namedef{PYG@tok@kt}{\def\PYG@tc##1{\textcolor[rgb]{0.56,0.13,0.00}{##1}}}
\@namedef{PYG@tok@o}{\def\PYG@tc##1{\textcolor[rgb]{0.40,0.40,0.40}{##1}}}
\@namedef{PYG@tok@ow}{\let\PYG@bf=\textbf\def\PYG@tc##1{\textcolor[rgb]{0.00,0.44,0.13}{##1}}}
\@namedef{PYG@tok@nb}{\def\PYG@tc##1{\textcolor[rgb]{0.00,0.44,0.13}{##1}}}
\@namedef{PYG@tok@nf}{\def\PYG@tc##1{\textcolor[rgb]{0.02,0.16,0.49}{##1}}}
\@namedef{PYG@tok@nc}{\let\PYG@bf=\textbf\def\PYG@tc##1{\textcolor[rgb]{0.05,0.52,0.71}{##1}}}
\@namedef{PYG@tok@nn}{\let\PYG@bf=\textbf\def\PYG@tc##1{\textcolor[rgb]{0.05,0.52,0.71}{##1}}}
\@namedef{PYG@tok@ne}{\def\PYG@tc##1{\textcolor[rgb]{0.00,0.44,0.13}{##1}}}
\@namedef{PYG@tok@nv}{\def\PYG@tc##1{\textcolor[rgb]{0.73,0.38,0.84}{##1}}}
\@namedef{PYG@tok@no}{\def\PYG@tc##1{\textcolor[rgb]{0.38,0.68,0.84}{##1}}}
\@namedef{PYG@tok@nl}{\let\PYG@bf=\textbf\def\PYG@tc##1{\textcolor[rgb]{0.00,0.13,0.44}{##1}}}
\@namedef{PYG@tok@ni}{\let\PYG@bf=\textbf\def\PYG@tc##1{\textcolor[rgb]{0.84,0.33,0.22}{##1}}}
\@namedef{PYG@tok@na}{\def\PYG@tc##1{\textcolor[rgb]{0.25,0.44,0.63}{##1}}}
\@namedef{PYG@tok@nt}{\let\PYG@bf=\textbf\def\PYG@tc##1{\textcolor[rgb]{0.02,0.16,0.45}{##1}}}
\@namedef{PYG@tok@nd}{\let\PYG@bf=\textbf\def\PYG@tc##1{\textcolor[rgb]{0.33,0.33,0.33}{##1}}}
\@namedef{PYG@tok@s}{\def\PYG@tc##1{\textcolor[rgb]{0.25,0.44,0.63}{##1}}}
\@namedef{PYG@tok@sd}{\let\PYG@it=\textit\def\PYG@tc##1{\textcolor[rgb]{0.25,0.44,0.63}{##1}}}
\@namedef{PYG@tok@si}{\let\PYG@it=\textit\def\PYG@tc##1{\textcolor[rgb]{0.44,0.63,0.82}{##1}}}
\@namedef{PYG@tok@se}{\let\PYG@bf=\textbf\def\PYG@tc##1{\textcolor[rgb]{0.25,0.44,0.63}{##1}}}
\@namedef{PYG@tok@sr}{\def\PYG@tc##1{\textcolor[rgb]{0.14,0.33,0.53}{##1}}}
\@namedef{PYG@tok@ss}{\def\PYG@tc##1{\textcolor[rgb]{0.32,0.47,0.09}{##1}}}
\@namedef{PYG@tok@sx}{\def\PYG@tc##1{\textcolor[rgb]{0.78,0.36,0.04}{##1}}}
\@namedef{PYG@tok@m}{\def\PYG@tc##1{\textcolor[rgb]{0.25,0.63,0.44}{##1}}}
\@namedef{PYG@tok@gh}{\let\PYG@bf=\textbf\def\PYG@tc##1{\textcolor[rgb]{0.00,0.00,0.50}{##1}}}
\@namedef{PYG@tok@gu}{\let\PYG@bf=\textbf\def\PYG@tc##1{\textcolor[rgb]{0.50,0.00,0.50}{##1}}}
\@namedef{PYG@tok@gd}{\def\PYG@tc##1{\textcolor[rgb]{0.63,0.00,0.00}{##1}}}
\@namedef{PYG@tok@gi}{\def\PYG@tc##1{\textcolor[rgb]{0.00,0.63,0.00}{##1}}}
\@namedef{PYG@tok@gr}{\def\PYG@tc##1{\textcolor[rgb]{1.00,0.00,0.00}{##1}}}
\@namedef{PYG@tok@ge}{\let\PYG@it=\textit}
\@namedef{PYG@tok@gs}{\let\PYG@bf=\textbf}
\@namedef{PYG@tok@ges}{\let\PYG@bf=\textbf\let\PYG@it=\textit}
\@namedef{PYG@tok@gp}{\let\PYG@bf=\textbf\def\PYG@tc##1{\textcolor[rgb]{0.78,0.36,0.04}{##1}}}
\@namedef{PYG@tok@go}{\def\PYG@tc##1{\textcolor[rgb]{0.53,0.53,0.53}{##1}}}
\@namedef{PYG@tok@gt}{\def\PYG@tc##1{\textcolor[rgb]{0.00,0.27,0.87}{##1}}}
\@namedef{PYG@tok@err}{\def\PYG@bc##1{{\setlength{\fboxsep}{\string -\fboxrule}\fcolorbox[rgb]{1.00,0.00,0.00}{1,1,1}{\strut ##1}}}}
\@namedef{PYG@tok@kc}{\let\PYG@bf=\textbf\def\PYG@tc##1{\textcolor[rgb]{0.00,0.44,0.13}{##1}}}
\@namedef{PYG@tok@kd}{\let\PYG@bf=\textbf\def\PYG@tc##1{\textcolor[rgb]{0.00,0.44,0.13}{##1}}}
\@namedef{PYG@tok@kn}{\let\PYG@bf=\textbf\def\PYG@tc##1{\textcolor[rgb]{0.00,0.44,0.13}{##1}}}
\@namedef{PYG@tok@kr}{\let\PYG@bf=\textbf\def\PYG@tc##1{\textcolor[rgb]{0.00,0.44,0.13}{##1}}}
\@namedef{PYG@tok@bp}{\def\PYG@tc##1{\textcolor[rgb]{0.00,0.44,0.13}{##1}}}
\@namedef{PYG@tok@fm}{\def\PYG@tc##1{\textcolor[rgb]{0.02,0.16,0.49}{##1}}}
\@namedef{PYG@tok@vc}{\def\PYG@tc##1{\textcolor[rgb]{0.73,0.38,0.84}{##1}}}
\@namedef{PYG@tok@vg}{\def\PYG@tc##1{\textcolor[rgb]{0.73,0.38,0.84}{##1}}}
\@namedef{PYG@tok@vi}{\def\PYG@tc##1{\textcolor[rgb]{0.73,0.38,0.84}{##1}}}
\@namedef{PYG@tok@vm}{\def\PYG@tc##1{\textcolor[rgb]{0.73,0.38,0.84}{##1}}}
\@namedef{PYG@tok@sa}{\def\PYG@tc##1{\textcolor[rgb]{0.25,0.44,0.63}{##1}}}
\@namedef{PYG@tok@sb}{\def\PYG@tc##1{\textcolor[rgb]{0.25,0.44,0.63}{##1}}}
\@namedef{PYG@tok@sc}{\def\PYG@tc##1{\textcolor[rgb]{0.25,0.44,0.63}{##1}}}
\@namedef{PYG@tok@dl}{\def\PYG@tc##1{\textcolor[rgb]{0.25,0.44,0.63}{##1}}}
\@namedef{PYG@tok@s2}{\def\PYG@tc##1{\textcolor[rgb]{0.25,0.44,0.63}{##1}}}
\@namedef{PYG@tok@sh}{\def\PYG@tc##1{\textcolor[rgb]{0.25,0.44,0.63}{##1}}}
\@namedef{PYG@tok@s1}{\def\PYG@tc##1{\textcolor[rgb]{0.25,0.44,0.63}{##1}}}
\@namedef{PYG@tok@mb}{\def\PYG@tc##1{\textcolor[rgb]{0.25,0.63,0.44}{##1}}}
\@namedef{PYG@tok@mf}{\def\PYG@tc##1{\textcolor[rgb]{0.25,0.63,0.44}{##1}}}
\@namedef{PYG@tok@mh}{\def\PYG@tc##1{\textcolor[rgb]{0.25,0.63,0.44}{##1}}}
\@namedef{PYG@tok@mi}{\def\PYG@tc##1{\textcolor[rgb]{0.25,0.63,0.44}{##1}}}
\@namedef{PYG@tok@il}{\def\PYG@tc##1{\textcolor[rgb]{0.25,0.63,0.44}{##1}}}
\@namedef{PYG@tok@mo}{\def\PYG@tc##1{\textcolor[rgb]{0.25,0.63,0.44}{##1}}}
\@namedef{PYG@tok@ch}{\let\PYG@it=\textit\def\PYG@tc##1{\textcolor[rgb]{0.38,0.63,0.69}{##1}}}
\@namedef{PYG@tok@cm}{\let\PYG@it=\textit\def\PYG@tc##1{\textcolor[rgb]{0.38,0.63,0.69}{##1}}}
\@namedef{PYG@tok@cpf}{\let\PYG@it=\textit\def\PYG@tc##1{\textcolor[rgb]{0.38,0.63,0.69}{##1}}}
\@namedef{PYG@tok@c1}{\let\PYG@it=\textit\def\PYG@tc##1{\textcolor[rgb]{0.38,0.63,0.69}{##1}}}

\def\PYGZbs{\char`\\}
\def\PYGZus{\char`\_}
\def\PYGZob{\char`\{}
\def\PYGZcb{\char`\}}
\def\PYGZca{\char`\^}
\def\PYGZam{\char`\&}
\def\PYGZlt{\char`\<}
\def\PYGZgt{\char`\>}
\def\PYGZsh{\char`\#}
\def\PYGZpc{\char`\%}
\def\PYGZdl{\char`\$}
\def\PYGZhy{\char`\-}
\def\PYGZsq{\char`\'}
\def\PYGZdq{\char`\"}
\def\PYGZti{\char`\~}
\def\PYGZat{@}
\def\PYGZlb{[}
\def\PYGZrb{]}
\makeatother
\begin{Verbatim}[fontfamily=qcr,fontsize=\footnotesize,breaklines,numbersep=10pt,xleftmargin=15pt,commandchars=\\\{\}]
\PYG{k+kn}{from}\PYG{+w}{ }\PYG{n+nn}{grassmannians}\PYG{+w}{ }\PYG{k+kn}{import} \PYG{n}{FlagVariety}
\PYG{k+kn}{from}\PYG{+w}{ }\PYG{n+nn}{hodge}\PYG{+w}{ }\PYG{k+kn}{import} \PYG{n}{hodge\PYGZus{}diamond}
\PYG{k+kn}{from}\PYG{+w}{ }\PYG{n+nn}{varieties}\PYG{+w}{ }\PYG{k+kn}{import} \PYG{n}{ZeroLocus}

\PYG{k}{for} \PYG{n}{nodes} \PYG{o+ow}{in} \PYG{p}{([}\PYG{l+m+mi}{1}\PYG{p}{,} \PYG{l+m+mi}{3}\PYG{p}{],} \PYG{p}{[}\PYG{l+m+mi}{1}\PYG{p}{,} \PYG{l+m+mi}{4}\PYG{p}{]):}
    \PYG{n}{flag} \PYG{o}{=} \PYG{n}{FlagVariety}\PYG{p}{(}\PYG{l+s+s2}{\PYGZdq{}A5\PYGZdq{}}\PYG{p}{,} \PYG{n}{crossed\PYGZus{}nodes}\PYG{o}{=}\PYG{n}{nodes}\PYG{p}{)}
    \PYG{n}{bundle} \PYG{o}{=} \PYG{n}{flag}\PYG{o}{.}\PYG{n}{bundle}\PYG{p}{([}\PYG{l+m+mi}{1}\PYG{p}{,} \PYG{l+m+mi}{0}\PYG{p}{,} \PYG{l+m+mi}{1}\PYG{p}{,} \PYG{l+m+mi}{1}\PYG{p}{,} \PYG{l+m+mi}{0}\PYG{p}{])}
    \PYG{n}{eightfold} \PYG{o}{=} \PYG{n}{ZeroLocus}\PYG{p}{(}\PYG{n}{flag}\PYG{p}{,} \PYG{n}{bundle}\PYG{p}{)}
    \PYG{n+nb}{print}\PYG{p}{(}\PYG{l+s+sa}{f}\PYG{l+s+s2}{\PYGZdq{}Fl(1,}\PYG{l+s+si}{\PYGZob{}}\PYG{n}{nodes}\PYG{p}{[}\PYG{l+m+mi}{1}\PYG{p}{]}\PYG{l+s+si}{\PYGZcb{}}\PYG{l+s+s2}{;6)\PYGZdq{}}\PYG{p}{)}
    \PYG{n}{hodge\PYGZus{}diamond}\PYG{p}{(}\PYG{n}{eightfold}\PYG{p}{,} \PYG{n}{assume\PYGZus{}lefschetz}\PYG{o}{=}\PYG{k+kc}{True}\PYG{p}{)}
\end{Verbatim}
\endgroup

            \end{mdframed}

            For both eightfolds this gives $h^{7,1}=1014$, $h^{7,7}=2$ and $h^{7,q}=0$ for all other $q$. Since $\omega_{\Xsf}\simeq\Oc_{\Xsf}$, contraction with a volume form gives $T_{\Xsf}\simeq\Omega_{\Xsf}^7$. This proves Equation~\ref{eq:tangent-eightfold}.

			The restrictions of global sections to any fiber of $\Rsf\to \Bsf$ are surjective in this example. Indeed the restriction map is equivariant for the derived subgroup \(\SL(5)\) of a Levi subgroup of the stabilizer of a point of $\Bsf$, its target $H^0(\Fl(2,3;5),\Oc(1,1))$ is irreducible, and the map is nonzero by global generation. Hence a general global section restricts generally at a fixed general point. The non-birationality theorem \cite[Theorem~3.6]{KapustkaRampazzo} applies to the paired general fibers.

			The exceptional collections for type $\AG$ in Proposition~\ref{prop:types} and Theorem~\ref{thm:transport} give the derived equivalence. The two flag bases are Zariski locally trivial Grassmann bundles over $\PP^5$, with isomorphic fibers $\Gr(2,5)$ and $\Gr(3,5)$; their classes are equal. Equation~\ref{eq:motivic-correction} therefore gives $\Lef^2$-equivalence. Theorem~\ref{thm:chow-roof-sections} gives the isomorphism of the motives of the two total eightfolds.
		\end{proof}

\raggedbottom
\bibliographystyle{alpha}
\begingroup \raggedright
\bibliography{classification-simple-k-equivalences}

\begin{thebibliography}{OSCWW17}

\bibitem[Ara06]{AraujoMinimalCurves}
Carolina Araujo.
\newblock Rational curves of minimal degree and characterizations of projective spaces.
\newblock {\em Mathematische Annalen}, 335(4):937--951, 2006.
\newblock arXiv:math/0410584.

\bibitem[AS26]{AnanyevskiySamokhin}
Alexey Ananyevskiy and Alexander Samokhin.
\newblock Semiorthogonal decompositions for families of twisted flag varieties.
\newblock arXiv:2609.05203, 2026.

\bibitem[BC09]{BorisovCaldararu}
Lev Borisov and Andrei C{\u{a}}ld{\u{a}}raru.
\newblock The {Pfaffian--Grassmannian} derived equivalence.
\newblock {\em Journal of Algebraic Geometry}, 18(2):201--222, 2009.
\newblock arXiv:math/0608404v3.

\bibitem[Be{\u\i}78]{Beilinson}
Alexander~A. Be{\u\i}linson.
\newblock Coherent sheaves on {$\mathbb P^n$} and problems in linear algebra.
\newblock {\em Funct. Anal. Appl.}, 12(3):214--216, 1978.

\bibitem[Ber09]{Bernardara}
Marcello Bernardara.
\newblock A semiorthogonal decomposition for {Brauer--Severi} schemes.
\newblock {\em Math. Nachr.}, 282(10):1406--1413, 2009.

\bibitem[BO95]{BondalOrlov95}
Alexei Bondal and Dmitri Orlov.
\newblock Semiorthogonal decomposition for algebraic varieties.
\newblock arXiv:alg-geom/9506012, 1995.

\bibitem[BO02]{BondalOrlovICM}
Alexei Bondal and Dmitri Orlov.
\newblock Derived categories of coherent sheaves.
\newblock In {\em Proceedings of the International Congress of Mathematicians, Vol. II (Beijing, 2002)}, pages 47--56. Higher Education Press, Beijing, 2002.

\bibitem[BS21]{BerghSchnurerGerbes}
Daniel Bergh and Olaf~M. Schn{\"u}rer.
\newblock Decompositions of derived categories of gerbes and of families of {Brauer--Severi} varieties.
\newblock {\em Documenta Mathematica}, 26:1465--1500, 2021.

\bibitem[C{\u{a}}l07]{CaldararuNonBirational}
Andrei C{\u{a}}ld{\u{a}}raru.
\newblock Non-birational {Calabi--Yau} threefolds that are derived equivalent.
\newblock {\em Internat. J. Math.}, 18(5):491--504, 2007.

\bibitem[CDN23]{CavicchiDegliseNagel}
Mattia Cavicchi, Fr{\'e}d{\'e}ric D{\'e}glise, and Jan Nagel.
\newblock Motivic decompositions of families with {Tate} fibers: smooth and singular cases.
\newblock {\em Int. Math. Res. Not. IMRN}, 2023(16):14239--14289, 2023.

\bibitem[Deb01]{DebarreHigherDimensional}
Olivier Debarre.
\newblock {\em Higher-Dimensional Algebraic Geometry}.
\newblock Universitext. Springer-Verlag, New York, 2001.

\bibitem[Dem77]{dem77}
Michel Demazure.
\newblock Automorphismes et d{\'e}formations des vari{\'e}t{\'e}s de {Borel}.
\newblock {\em Inventiones Mathematicae}, 39(2):179--186, 1977.

\bibitem[DHKR25]{DonovanHaraKapustkaRampazzo}
Will Donovan, Wahei Hara, Micha{\l} Kapustka, and Marco Rampazzo.
\newblock Window categories for a simple {$9$}-fold flop of {Grassmannian} type.
\newblock arXiv:2510.06184, 2025.

\bibitem[DP13]{DruelParis}
St{\'e}phane Druel and Matthieu Paris.
\newblock Characterizations of projective spaces and hyperquadrics.
\newblock {\em Asian Journal of Mathematics}, 17:583--596, 2013.
\newblock arXiv:1012.5238.

\bibitem[Dru17]{DruelBott}
St{\'e}phane Druel.
\newblock Some remarks on regular foliations with numerically trivial canonical class.
\newblock {\em {\'E}pijournal de G{\'e}om{\'e}trie Alg{\'e}brique}, 1, 2017.
\newblock arXiv:1610.00754.

\bibitem[Ell17]{ElliaJumpingLines}
Philippe Ellia.
\newblock On jumping lines of vector bundles on {$\mathbb{P}^n$}.
\newblock {\em Annali dell'Universit{\`a} di Ferrara}, 63:103--112, 2017.

\bibitem[FHPL23]{FuHoskinsPepinLehalleur}
Lie Fu, Victoria Hoskins, and Simon Pepin~Lehalleur.
\newblock Motives of moduli spaces of bundles on curves via variation of stability and flips.
\newblock {\em J. Lond. Math. Soc. (2)}, 108(1):1--53, 2023.

\bibitem[Ful98]{FultonIntersection}
William Fulton.
\newblock {\em Intersection Theory}, volume~2 of {\em Ergebnisse der Mathematik und ihrer Grenzgebiete. 3. Folge}.
\newblock Springer-Verlag, Berlin, 2 edition, 1998.

\bibitem[FW08]{FuWangStratifiedChow}
Baohua Fu and Chin-Lung Wang.
\newblock Motivic and quantum invariance under stratified {Mukai} flops.
\newblock {\em J. Differential Geom.}, 80(2):261--280, 2008.

\bibitem[GKP16]{GrebKebekusPeternell}
Daniel Greb, Stefan Kebekus, and Thomas Peternell.
\newblock Movable curves and semistable sheaves.
\newblock {\em International Mathematics Research Notices}, 2016(2):536--570, 2016.
\newblock arXiv:1408.4308.

\bibitem[Har25]{HaraDfour}
Wahei Hara.
\newblock Derived equivalence for the simple flop of type {$D_4$} via tilting bundles.
\newblock arXiv:2508.04579, 2025.

\bibitem[Har26]{HaraOttaviani}
Wahei Hara.
\newblock Derived equivalence for the simple flop of type {$G_2^{\dagger}$} via tilting bundles.
\newblock {\em Journal of Algebra}, 701:137--153, 2026.

\bibitem[Huy06]{HuybrechtsFM}
Daniel Huybrechts.
\newblock {\em {Fourier--Mukai} transforms in algebraic geometry}.
\newblock Oxford Mathematical Monographs. Oxford University Press, Oxford, 2006.

\bibitem[Huy18]{HuybrechtsKthreeChow}
Daniel Huybrechts.
\newblock Motives of derived equivalent {K3} surfaces.
\newblock {\em Abh. Math. Semin. Univ. Hambg.}, 88(1):201--207, 2018.
\newblock Numbered reference is to arXiv:1702.03178v1.

\bibitem[IMOU19]{IMOU}
Atsushi Ito, Makoto Miura, Shinnosuke Okawa, and Kazushi Ueda.
\newblock The class of the affine line is a zero divisor in the {Grothendieck} ring: via {$G_2$}-{Grassmannians}.
\newblock {\em J. Algebraic Geom.}, 28(2):245--250, 2019.

\bibitem[Ino22]{InoueProjectiveJoins}
Daisuke Inoue.
\newblock {Calabi--Yau} 3-folds from projective joins of {del Pezzo} manifolds.
\newblock {\em Adv. Math.}, 400:108243, 2022.

\bibitem[Jia23]{JiangChow}
Qingyuan Jiang.
\newblock On the {Chow} theory of projectivizations.
\newblock {\em J. Inst. Math. Jussieu}, 22(3):1465--1508, 2023.

\bibitem[Kan19]{KanemitsuCorankThree}
Akihiro Kanemitsu.
\newblock Classification of {Mukai} pairs with corank {$3$}.
\newblock {\em Ann. Inst. Fourier (Grenoble)}, 69(1):231--282, 2019.

\bibitem[Kan22]{Kanemitsu}
Akihiro Kanemitsu.
\newblock Mukai pairs and simple {$K$}-equivalence.
\newblock {\em Mathematische Zeitschrift}, 302(4):2037--2057, 2022.
\newblock arXiv:1812.05392v1.

\bibitem[Kaw02]{KawamataDK}
Yujiro Kawamata.
\newblock {{$D$}-equivalence} and {$K$}-equivalence.
\newblock {\em J. Differential Geom.}, 61(1):147--171, 2002.

\bibitem[Kaw08]{KawamataFlops}
Yujiro Kawamata.
\newblock Flops connect minimal models.
\newblock {\em Publ. Res. Inst. Math. Sci.}, 44(2):419--423, 2008.

\bibitem[Keb02]{KebekusSingularCurves}
Stefan Kebekus.
\newblock Families of singular rational curves.
\newblock {\em Journal of Algebraic Geometry}, 11:245--256, 2002.
\newblock arXiv:math/0004023.

\bibitem[KO73]{KobayashiOchiai}
Shoshichi Kobayashi and Takushiro Ochiai.
\newblock Characterizations of complex projective spaces and hyperquadrics.
\newblock {\em Journal of Mathematics of Kyoto University}, 13(1):31--47, 1973.

\bibitem[Kol96]{Kollar}
J{\'a}nos Koll{\'a}r.
\newblock {\em Rational Curves on Algebraic Varieties}, volume~32 of {\em Ergeb. Math. Grenzgeb. (3)}.
\newblock Springer, Berlin, 1996.

\bibitem[KR19]{KapustkaRampazzo}
Micha{\l} Kapustka and Marco Rampazzo.
\newblock Torelli problem for {Calabi--Yau} threefolds with {GLSM} description.
\newblock {\em Commun. Number Theory Phys.}, 13(4):725--761, 2019.

\bibitem[KR22]{KapustkaRampazzoRoofs}
Micha{\l} Kapustka and Marco Rampazzo.
\newblock Mukai duality via roofs of projective bundles.
\newblock {\em Bull. Lond. Math. Soc.}, 54(2):694--717, 2022.

\bibitem[KRS26]{HomogeneousVarietiesRelease}
Micha{\l} Kapustka, Marco Rampazzo, and Prajwal Samal.
\newblock Homogeneous varieties and vector bundles.
\newblock Software, version 0.1.0, revision \texttt{40a0b8f}, 2026.
\newblock \url{https://github.com/marcorampazzo/homogeneous-varieties}.

\bibitem[KS18]{KuznetsovShinder}
Alexander Kuznetsov and Evgeny Shinder.
\newblock Grothendieck ring of varieties, {$D$}- and {$L$}-equivalence, and families of quadrics.
\newblock {\em Selecta Math. (N.S.)}, 24(4):3475--3500, 2018.

\bibitem[Kuz18]{KuznetsovG2}
Alexander Kuznetsov.
\newblock Derived equivalence of {Ito--Miura--Okawa--Ueda Calabi--Yau} 3-folds.
\newblock {\em J. Math. Soc. Japan}, 70(3):1007--1013, 2018.

\bibitem[Kuz25]{KuznetsovFanoFamilies}
Alexander Kuznetsov.
\newblock Derived categories of families of {Fano} threefolds.
\newblock {\em Algebr. Geom.}, 12(4):519--574, 2025.

\bibitem[Lat19]{LaterveerGtwoChow}
Robert Laterveer.
\newblock On the motive of {Ito--Miura--Okawa--Ueda Calabi--Yau} threefolds.
\newblock {\em Tokyo J. Math.}, 42(2):399--404, 2019.

\bibitem[Lat20]{LaterveerGrassmannChow}
Robert Laterveer.
\newblock On the motive of {Kapustka--Rampazzo}'s {Calabi--Yau} threefolds.
\newblock {\em Hokkaido Math. J.}, 49(2):227--245, 2020.

\bibitem[Laz04]{LazarsfeldII}
Robert Lazarsfeld.
\newblock {\em Positivity in Algebraic Geometry {II}: Positivity for Vector Bundles, and Multiplier Ideals}, volume~49 of {\em Ergebnisse der Mathematik und ihrer Grenzgebiete. 3. Folge}.
\newblock Springer-Verlag, Berlin, 2004.

\bibitem[Li19]{Li}
Duo Li.
\newblock On certain {$K$}-equivalent birational maps.
\newblock {\em Mathematische Zeitschrift}, 291(3-4):959--969, 2019.

\bibitem[Liu16]{LiuSemismallChow16}
Wille Liu.
\newblock Motivic equivalence under semismall flops.
\newblock arXiv:1603.06152, 2016.

\bibitem[LLW10]{LeeLinWangChow}
Yuan-Pin Lee, Hui-Wen Lin, and Chin-Lung Wang.
\newblock Flops, motives, and invariance of quantum rings.
\newblock {\em Ann. of Math. (2)}, 172(1):243--290, 2010.

\bibitem[LS10]{LiuSebagGrothendieck}
Qing Liu and Julien Sebag.
\newblock The {Grothendieck} ring of varieties and piecewise isomorphisms.
\newblock {\em Mathematische Zeitschrift}, 265(2):321--342, 2010.

\bibitem[LX24]{LeungXieGeneralizedFlips}
Naichung~Conan Leung and Ying Xie.
\newblock On derived categories of generalized {Grassmannian} flips.
\newblock {\em Mathematical Research Letters}, 31(3):833--859, 2024.
\newblock arXiv:2309.11136v1.

\bibitem[LX25]{LeungXieGrassmannFlips}
Naichung~Conan Leung and Ying Xie.
\newblock {DK} conjecture for some {$K$}-inequivalences from {Grassmannians}.
\newblock {\em Journal of Pure and Applied Algebra}, 229(1):107831, 2025.

\bibitem[Man19]{Manivel}
Laurent Manivel.
\newblock Double spinor {Calabi--Yau} varieties.
\newblock {\em \'Epijournal G\'eom. Alg\'ebrique}, 3, 2019.
\newblock Article 2, 14 pp.

\bibitem[MM64]{MatsumuraMonsky}
Hideyuki Matsumura and Paul Monsky.
\newblock On the automorphisms of hypersurfaces.
\newblock {\em J. Math. Kyoto Univ.}, 3(3):347--361, 1964.

\bibitem[Mor22]{Morimura}
Hayato Morimura.
\newblock Derived equivalences for the flops of type {$C_2$} and {$A^G_4$} via mutation of semiorthogonal decomposition.
\newblock {\em Algebr. Represent. Theory}, 25:581--594, 2022.

\bibitem[Nam03]{NamikawaMukai}
Yoshinori Namikawa.
\newblock Mukai flops and derived categories.
\newblock {\em J. Reine Angew. Math.}, 560:65--76, 2003.
\newblock Numbering follows arXiv:math/0203287v2.

\bibitem[Nic07]{NicaiseRelative}
Johannes Nicaise.
\newblock Relative motives and the theory of pseudo-finite fields.
\newblock {\em Int. Math. Res. Pap. IMRP}, 2007:rpm001, 2007.
\newblock 70 pp. Numbered references are to the published version.

\bibitem[Nod25]{Noden}
Ivan Noden.
\newblock {{$L$}-equivalences} via symplectic and {$F_4$} {Grassmannians}.
\newblock arXiv:2512.16507, 2025.

\bibitem[Orl93]{OrlovBlowup}
Dmitri Orlov.
\newblock Projective bundles, monoidal transformations, and derived categories of coherent sheaves.
\newblock {\em Russian Acad. Sci. Izv. Math.}, 41(1):133--141, 1993.

\bibitem[Orl06]{OrlovLG}
Dmitri Orlov.
\newblock Triangulated categories of singularities and equivalences between {Landau--Ginzburg} models.
\newblock {\em Sbornik: Mathematics}, 197(12):1827--1840, 2006.

\bibitem[ORSC22]{ORS}
Gianluca Occhetta, Eleonora~A. Romano, and Luis~E. Sol{\'a}~Conde.
\newblock Manifolds with two projective bundle structures.
\newblock {\em Proceedings of the American Mathematical Society}, 150:1381--1395, 2022.
\newblock arXiv:2001.06215.

\bibitem[OSCWW17]{OSWW}
Gianluca Occhetta, Luis~E. Sol{\'a}~Conde, Kiwamu Watanabe, and Jaros{\l}aw~A. Wi{\'s}niewski.
\newblock {Fano} manifolds whose elementary contractions are smooth {$\mathbb{P}^1$}-fibrations: a geometric characterization of flag varieties.
\newblock {\em Annali della Scuola Normale Superiore di Pisa, Classe di Scienze (5)}, 17(2):573--607, 2017.
\newblock arXiv:1407.3658.

\bibitem[Ott88]{OttavianiSpinor}
Giorgio Ottaviani.
\newblock Spinor bundles on quadrics.
\newblock {\em Trans. Amer. Math. Soc.}, 307(1):301--316, 1988.

\bibitem[Poc25]{PoczobutFischerGrauert}
Pawe{\l} Poczobut.
\newblock An algebraic variant of the {Fischer--Grauert} theorem.
\newblock {\em Mathematische Zeitschrift}, 310, 2025.
\newblock Article 33.

\bibitem[Ram20]{RampazzoFibrations}
Marco Rampazzo.
\newblock {Calabi--Yau} fibrations, simple {$K$}-equivalence and mutations.
\newblock arXiv:2006.06330, 2020.

\bibitem[Ram21]{RampazzoThesis}
Marco Rampazzo.
\newblock {\em Equivalences between {Calabi--Yau} manifolds and roofs of projective bundles}.
\newblock PhD thesis, University of Stavanger, 2021.
\newblock Thesis UiS no.~585.

\bibitem[Ram24]{RampazzoTorelli}
Marco Rampazzo.
\newblock New counterexamples to the birational {Torelli} theorem for {Calabi--Yau} manifolds.
\newblock {\em Proc. Amer. Math. Soc.}, 152(6):2317--2331, 2024.

\bibitem[RX24]{RampazzoXie}
Marco Rampazzo and Ying Xie.
\newblock Derived equivalence for the simple flop of type {$D_5$}.
\newblock arXiv:2410.20446, 2024.
\newblock Version 2, 2025.

\bibitem[Seg16]{Segal}
Ed~Segal.
\newblock A new 5-fold flop and derived equivalence.
\newblock {\em Bull. Lond. Math. Soc.}, 48(3):533--538, 2016.

\bibitem[Suz22]{SuzukiRationalPoints}
Fumiaki Suzuki.
\newblock Higher-dimensional {Calabi--Yau} varieties with dense sets of rational points.
\newblock {\em Eur. J. Math.}, 8(1):193--204, 2022.

\bibitem[SVdV86]{SommeseVanDeVen}
Andrew~John Sommese and Antonius Van~de Ven.
\newblock Homotopy groups of pullbacks of varieties.
\newblock {\em Nagoya Math. J.}, 102:79--90, 1986.

\bibitem[{The}26]{StacksProject}
{The Stacks Project Authors}.
\newblock The stacks project, 2026.

\bibitem[Ued19]{Ueda}
Kazushi Ueda.
\newblock {{$G_2$}-Grassmannians} and derived equivalences.
\newblock {\em Manuscripta Mathematica}, 159:549--559, 2019.

\bibitem[Via13]{VialCyclesFibrations}
Charles Vial.
\newblock Algebraic cycles and fibrations.
\newblock {\em Doc. Math.}, 18:1521--1553, 2013.

\bibitem[Xie24]{XieD4}
Ying Xie.
\newblock Derived equivalences of generalized {Grassmannian} flops: {$D_4$} and {$G_2^\dagger$} cases.
\newblock arXiv:2412.17130, 2024.

\bibitem[ZZ26]{ZhangZhangDK}
Nantao Zhang and Shizhuo Zhang.
\newblock Counterexamples to the inequality part of the {DK} conjecture in every dimension at least three.
\newblock arXiv:2612.01502, 2026.

\end{thebibliography}
\endgroup
\end{document}